\documentclass[12pt]{article}
\usepackage{amscd, amsmath}
\usepackage{amsthm, amssymb, mathrsfs}
\usepackage{mathtools}
\usepackage{sectsty}
\usepackage{slashed}
\usepackage{scalerel}
\usepackage[bottom,flushmargin]{footmisc}
\usepackage{mathrsfs}
\usepackage{float}
\usepackage{array}
\usepackage{accents}
\usepackage{empheq}
\usepackage[dvipsnames]{xcolor}
\usepackage[most]{tcolorbox}
\usepackage[british]{babel}
\usepackage{tikz-cd} 
\usepackage{hyperref}
\usepackage{tocloft}
\usepackage{titlesec}
\usepackage{cite} 
\usepackage{lmodern}
\usepackage{setspace}
\usepackage{enumitem}
\usepackage{appendix}
\usepackage{doi}
\usepackage{titlesec}
\usepackage{multirow}

\titlelabel{\thetitle.\quad}
\titleformat*{\section}{\fontsize{16}{19}\bfseries\selectfont}
\titleformat*{\subsection}{\fontsize{13}{17}\bfseries\selectfont}
\subsubsectionfont{\normalfont\itshape}

\renewcommand{\baselinestretch}{1.2}
\newcommand{\linebr}{\\[0.2em]}

\DeclareMathAlphabet{\mathpzc}{OT1}{pzc}{m}{it}

\definecolor{myblue1}{RGB}{0, 0, 139}

\hypersetup{
    linktocpage,
    colorlinks,
    citecolor=myblue1,
    filecolor=black,
    linkcolor=myblue1,
    urlcolor=myblue1
}

\newtheorem{theorem}{Theorem}[section]
\newtheorem{lemma}[theorem]{Lemma}
\newtheorem{proposition}[theorem]{Proposition}
\newtheorem*{proposition*}{Proposition}
\newtheorem{definition}{Definition}[section]

\newtheorem{corollary}[theorem]{Corollary}

\newtheorem*{assumption(A)}{Condition (A)}

\theoremstyle{remark}
\newtheorem{remark}{{\bf Remark}}[section]

\numberwithin{equation}{section}

\newcommand{\cL}{\mathscr{L}}

\newcommand{\SU}{\mathrm{SU}}
\newcommand{\su}{\mathfrak{su}}

\newcommand{\CC}{\mathbb{C}}

\newcommand{\dd}{{\mathrm d}}

\newcommand{\divergence}{\mathrm{div}}

\newcommand{\mm}{\mathrm{m}}

\newcommand{\sD}{\slashed{D}}
\newcommand{\cD}{\mathcal{D}}
\newcommand{\sQ}{\slashed{Q}}
\newcommand{\cQ}{\mathcal{Q}}
\newcommand{\sB}{\slashed{B}}

\newcommand{\wf}{\omega}
\newcommand{\swf}{\tilde{\omega}}

\newcommand{\beq}{\begin{equation}}
\newcommand{\eeq}{\end{equation}}
\newcommand{\bal}{\begin{align}}
\newcommand{\eal}{\end{align}}
\newcommand{\bmatr}{\begin{bmatrix}}
\newcommand{\ematr}{\end{bmatrix}}

\newcommand{\ok}{\mathbin{\ast}}

 \newtcolorbox{empheqboxed}{ 
 opacityback=0,
 enhanced jigsaw,
 width=\textwidth,
 boxrule=.5pt,
 sharpish corners,
 left=0pt,
 right=2pt,
 top=-9pt, 
 bottom=3pt
}

\newcommand{\LL}{{\text{\scalebox{.9}{$L$}}}}
\newcommand{\RR}{{\text{\scalebox{.9}{$R$}}}}

\DeclareSymbolFont{TOneChars}{T1}{\familydefault}{m}{it}
\SetSymbolFont{TOneChars}{bold}{T1}{\familydefault}{bx}{it} 
\DeclareMathSymbol{\mathdh}{\mathord}{TOneChars}{"F0}

\titleformat{\part}[display]
  {\normalfont\Large\bfseries}   
  {\partname\ \thepart}
  {15pt}
  {\Large}                        

\makeatletter
\def\blfootnote{\xdef\@thefnmark{}\@footnotetext}
\makeatother

\begin{document}

\begin{titlepage}

\title{{\Large\bf Dirac operators of non-metric connections on SU(3)} \vspace{.3cm}}

\vspace{.3cm}

\author{João Baptista}
\date{\vspace{-.3cm}December 2026}

\maketitle

\thispagestyle{empty}
\vspace{1cm}
\vskip 10pt
{\centerline{{\large \bf{Abstract}}}}
\noindent
Consider the manifold $K= \mathrm{SU}(3)$ equipped with an arbitrary Riemannian metric. Using the exceptional triality isometries $TK \simeq S^+ \simeq S^-$ constructed in previous work, we show that every affine connection $\nabla$ on $TK$ has three natural lifts to the spinor bundles $S^\pm$. In two of these lifts, spinors only see the Weyl form of $\nabla$. The third lift is the most interesting, as the whole non-metricity tensor acts on spinors. Each spinorial lift of a non-metric $\nabla$ also comes in two variants: as a real connection on $S$, or as a unitary connection on the complexified bundle $S_\mathbb{C}$. We study in detail the real and complex self-adjoint Dirac-type operators induced by the distinct spinorial lifts of $\nabla$. Unlike the real Dirac operators induced by metric connections, the complex operators do not commute with spinor conjugations. Instead, conjugation intertwines them with the operators of the dual connection $\nabla^\ast$ of information geometry. The last part of the paper focuses on explicit results in the bi-invariant case. There is a two-parameter family of bi-invariant affine connections on $TK$, extending the Cartan-Schouten line of metric connections. We describe explicitly the full spectra of the two-parameter family of induced Dirac operators. We study the symmetries of the spectra, identify the parameter values that admit zero modes, and show that non-metricity can generically be ``heard'' from the spectrum. Finally, as a physically motivated application, we find how the connected isometry group of the bi-invariant metric, $(\mathrm{SU}(3) \times \mathrm{SU}(3)  ) / \mathbb{Z}_3$, as well as its subgroup $(\mathrm{SU}(3) \times \mathrm{SU}(2) \times \mathrm{U}(1) ) / \mathbb{Z}_6 $, act on the eigenspaces of the new Dirac operators, and identify the quark and lepton representations of the Standard Model.

\vspace{-1.0cm}
\let\thefootnote\relax\footnote{ 
\noindent
{\small {\sl \bf  Keywords:} Dirac operators; triality; Okubo product; $\SU(3)$; non-metricity. \vspace{0.15cm}
}
}

\addtocounter{footnote}{-1}

\end{titlepage}

\pagenumbering{roman}

\renewcommand{\baselinestretch}{1.1}\normalsize
\tableofcontents
\renewcommand{\baselinestretch}{1.19}\normalsize

\newpage

\pagenumbering{arabic}

\section{Introduction and overview of results}
\label{Introduction}

\subsection*{Introduction}

An affine connection $\nabla$ on the tangent bundle of a Riemannian manifold $(K, g)$ need not be compatible with the metric. Besides its torsion, a general connection has a non-metricity tensor $Q = \nabla g$, which measures how inner products of vectors change under parallel transport. Non-metricity has a long history in physics. It first appeared in Weyl's 1918 attempt to unify gravity and electromagnetism, where parallel transport preserves the metric only up to scale, and the Weyl 1-form plays the role of the electromagnetic potential \cite{Weyl1918}. The theory was abandoned, but the idea survived as the first gauge theory when the real scale factor was replaced by a $\mathrm{U}(1)$ phase \cite{London1927, Weyl1929, ORS}. Non-metric connections are also central in metric-affine theories of gravity \cite{Hehl}, and in the symmetric teleparallel formulations of general relativity, where gravity is attributed entirely to non-metricity \cite{NesterYo, BJHK}. In a different direction, pairs of mutually dual non-metric connections $(\nabla, \nabla^\ast)$ are the basic objects of information geometry \cite{AmariNagaoka}.

Spinors, however, do not couple easily to non-metricity. For metric connections with torsion there is a well-developed theory of the associated Dirac operators, especially when the torsion is totally skew-symmetric, with applications to mathematical physics and representation theory \cite{Bismut, FI, AgricolaF, Agricola, Kostant}. Non-metricity is different. The spinor bundle is built from orthonormal frames, and the double cover of $\mathrm{GL}(n, \mathbb{R})$ has no faithful finite-dimensional representations \cite{Hehl}. So the standard procedures to lift a connection to spinors only use its metric part $\nabla^\mm$, possibly together with the Weyl 1-form when spinors are assigned a conformal weight \cite{Folland, Moroianu}. In dimension eight, for example, this means that spinors perceive at most 8 of the 288 independent components of $Q$.

The purpose of this paper is to show how the situation is different when triality isometries come into play, such as on the manifold $K = \SU(3)$. In previous work, we described an explicit model of the spinor bundle of $\SU(3)$ equipped with an arbitrary metric $g$. It reveals natural isometries $TK \simeq S^+ \simeq S^-$ which, combined with spinorial lifts, realize the triality symmetry of $\mathrm{Spin}(8)$ at the level of metric connections \cite{Bap5}. The main observation now is that these same isometries can also be used to transport the non-metric part of any affine connection $\nabla$ to the spinor bundle. The resulting Dirac operators then perceive up to 64 of the 288 components of non-metricity: the Weyl form and a new 3-form $H^Q$ on $K$ determined by $Q$. Non-metricity also leads naturally to complex unitary connections on the spinor bundle $S_\CC$, much in the same way that Weyl's real scale factor can be turned into a $\mathrm{U}(1)$ phase.

When both the metric and the connection are bi-invariant, the new operators can be studied very explicitly. The Dirac spectra of compact Lie groups with bi-invariant metrics are classical \cite{Slebarski, Fegan}. Kostant's cubic Dirac operator \cite{Kostant} can also be regarded as the Dirac operator of a bi-invariant connection with skew torsion \cite{Agricola}. Lai and Teh computed the spectra of the one-parameter family of Dirac operators on $\SU(2)$ and $\SU(3)$ induced by the Cartan-Schouten line of metric connections \cite{LaiTeh}. Here we compute the spectra of a two-parameter family of formally self-adjoint operators $\sD^{p, q}$ on $\SU(3)$, where the new parameter $q$ is non-zero for the complex operators of non-metric connections. The resulting spectra have a simple geometric description.

Part of the motivation for this work comes from Kaluza-Klein theory. In a series of papers, the author has studied Kaluza-Klein models in which the 4D gauge fields are linked both to Killing and non-Killing vector fields on the internal space \cite{Bap1, Bap2, Bap3, Bap4}. The gauge fields linked to non-Killing vector fields are the massive ones. In these models, the masses and gauge representations of four-dimensional fermions are determined by the internal Dirac operator. Moreover, the internal space $K= \SU(3)$ has a special standing, since an instability tends to deform its bi-invariant metric and break the isometry group to precisely the Standard Model gauge group \cite{Bap1, Jensen}. So it is natural to ask which Dirac-type operators are available on $\SU(3)$, beyond the Levi-Civita one. For example, the new complex operators induced by non-metric connections are not invariant under spinor conjugations, which could be useful to construct models that break CP symmetry \cite{Bap4}. They also have zero modes when the standard Dirac operators do not. So the paper ends with a short application in this spirit, examining how the quark and lepton representations of the Standard Model \cite{BaezHuerta} appear in the eigenspaces of the bi-invariant operators $\sD^{p,q}$. 

The main results of the paper are described in more detail in the overview below. We end the introduction by noting that, as in \cite{Bap5}, we expect that Dirac operators of non-metric connections can also be constructed on other 8-manifolds, besides $\SU(3)$, such as all manifolds with a $\mathrm{PSU}(3)$ structure group \cite{Hitchin, Witt, Witt2}.

\subsection*{Overview of the main results}

\subsubsection*{New Dirac operators for general affine connections on $TK$}

Let $K=\SU(3)$ be equipped with an arbitrary Riemannian metric $g$. Section \ref{SectionPreliminaries} recalls the explicit model of the spinor bundle described in \cite{Bap5}. The tangent bundle $TK$ and the real chiral spinor bundles $S^\pm$ are all identified with $K \times \su(3)$. Clifford multiplication of vectors and spinors then becomes a deformed version of the Okubo product $\su(3) \times \su(3) \rightarrow \su(3)$, in which the deformation depends on how far $g$ is from being bi-invariant. The notation for the non-metricity tensor $Q$ and its traces is also established here.

Sections \ref{ThreeRealConnectionsS+} and \ref{ThreeRealDiracOperators} show how every affine connection $\nabla$ on $TK$ induces three distinct connections $\nabla^r$ on $S^+$, which in turn determine three half-Dirac operators $\cD_r : \Gamma (S^+) \rightarrow \Gamma (S^-)$, which in turn determine three self-adjoint Dirac-type operators $\sD_r$ on the spinor bundle $S$. These constructions extend those of \cite{Bap5}, in order to deal with non-metric connections. In terms of results, it turns out that two of the derived Dirac operators, namely $\sD_0$ and $\sD_1$, depend on the non-metricity $Q^\nabla$ only through one of its traces, the Weyl 1-form $\wf$. This corresponds to the classical understanding of how spinors couple to non-metricity, and is valid on more general spin manifolds \cite{Folland, Moroianu}. The trademark of the triality isometries in our special setting is the appearance of a third Dirac-type operator, $\sD_2$, which now perceives much more of the non-metricity tensor $Q^\nabla$, namely the Weyl form and the new 3-form $H^Q$ described below.

A particularly nice feature of the non-metric setting is the natural appearance of complex connections and complex Dirac operators. In essence, this is due to the maps between spaces of matrices $\mathfrak{gl}(n) \simeq \mathfrak{o}(n) \oplus \mathrm{Sym} (n) \simeq \mathfrak{o}(n) \oplus i \, \mathrm{Sym} (n) \simeq \mathfrak{u}(n)$, in which the anti-symmetric and symmetric components of an arbitrary matrix are mapped to the real and imaginary parts of an anti-Hermitian complex matrix. Applied to connections, these maps allow us to take the metric and non-metric parts of an affine connection, $\nabla = \nabla^\mm - \tfrac{1}{2}\, Q$, and map them to the real and complex components of a unitary connection on the complexified bundle, in our case the complexified spinor bundle $S_\CC$. This means that, besides the real Dirac operators $\sD_r$ mentioned previously, we can also construct three self-adjoint Dirac operators $\sD^\CC_r$ on $S_\CC$, which can be genuinely complex for a non-metric $\nabla$. The complex Hermitian constructions are the object of section \ref{SectionComplexTheory}.

Throughout sections \ref{ThreeRealDiracOperators} and \ref{SectionComplexTheory}, considerable effort is dedicated to deriving the explicit decomposition of the new Dirac-type operators as sums of products of gamma matrices. For example, for the complex operator $\sD_2^\CC$, we essentially obtain 
\begin{equation*}
\sD_2^\CC \psi \: = \:  \sum_j  \gamma_j \, \big( \partial_{V_j}  \,  -  \, \tfrac{i}{2}\, \wf_j    \,  -  \, \tfrac{1}{2}\,  \tau^{\mm, 2}_j   \, \Gamma_S   \big)\psi \: +\: \sum_{j < k < l}   \gamma_{j} \gamma_{k} \gamma_{l}\,  \big(H^{\mm, 2}_{jkl}   +  i\,  H^Q_{jkl}  \, \Gamma_S \big) \psi     \ .
\end{equation*}
Here $\wf$ is the Weyl 1-form of $\nabla$, and $\tau^{\mm, 2}$ is the trace torsion of $(\nabla^{\mm})^2$, one of the triality rotations of the metric part of $\nabla$.
 The coefficients $H^{\mm, 2}_{jkl}$ also come from $(\nabla^{\mm})^2$, while $H^Q$ is a new 3-form on $K$ determined canonically by the non-metricity tensor $Q^\nabla$. Observe how the non-metric contributions appear with imaginary coefficients. Finally, $\Gamma_S$ is the chiral operator on $S$. Writing it as a product of eight gamma matrices, we recognize that the new self-adjoint Dirac operators, unlike the traditional one, can have components in gamma-degrees one, three, five and seven. So in all degrees that anticommute with $\Gamma_S$. 

The 3-form $H^Q$ is an interesting new object. We show that any 3-form on $K$ is the $H^Q$ of an appropriate affine connection $\nabla$. In particular, imposing conditions on $H^Q$, such as closedness or co-closedness, cuts out natural families of non-metric connections.

In section \ref{SectionSpinorConjugations}, we study in detail how the new Dirac operators behave under the two conjugation automorphisms $j_\pm$ of the spinor bundle. We establish that the real operators $\sD_r$ always commute with $j_+$, as expected, while the complex operators satisfy
\begin{align*}
j_+ \circ (\sD^\CC)^\nabla \circ j_+^{-1} \; = \; (\sD^\CC)^{\nabla^\ast}  \ ,
\end{align*}
where $\nabla^\ast$ is the connection dual to $\nabla$ from information geometry. So $\nabla^\ast$ has the same metric part as $\nabla$ and a non-metric part with the opposite sign. Non-invariance under spinor conjugations is one of the main novel properties of these Dirac operators. It was one of the author's motivations to study them, since it could be useful to construct Kaluza-Klein models that break CP symmetry \cite{Bap4}.

\subsubsection*{Bi-invariant Dirac operators and their spectra}

Now assume that $g$ is a bi-invariant metric on $K=\SU(3)$. For every vector $v$ in $\su(3)$, denote by $v^\LL$ its extension as a left-invariant vector field on $K$. There is a two-parameter family of bi-invariant affine connections on $TK$ determined by
\begin{equation*}
\nabla^{s,t}_{u^\LL} \, v^\LL \ =\  \big( s[u, v]  \; + \; t \, i\{ u, v\}_0  \big)^\LL  \ ,
\end{equation*}
where the parameters are $s, t \in \mathbb{R}$, and $\{ u, v\}_0$ denotes the traceless part of the anti-commutator \cite{Laquer, Bap5}. The case $t=0$ is the Cartan-Schouten line of metric connections \cite{CartanSchouten}.

After appropriate parameter changes indicated in section \ref{SubsectionBiInvariantConnections}, the three real and the three complex self-adjoint Dirac operators associated to  $\nabla^{s,t}$ can all be cast in the form
\begin{equation*}
\sD^{p, q} \, \psi  \ = \  \sum\nolimits _j \gamma_j \,  \partial_{v_j^\LL} \psi  \: + \: p \, H_0 \cdot  \psi \: + \: i\, q \, H_0 \cdot \Gamma_S\, \psi \ ,
\end{equation*}
for some $p, q \in  \mathbb{R}$. Here $H_0$ denotes the bi-invariant Cartan 3-form on $K$ and, again, $\Gamma_S$ is the chiral operator. The Dirac operators coming from metric connections on $TK$ always have $q=0$. 

Section \ref{SectionBiInvariantConnections} gives an explicit description of the full spectrum of the operators $\sD^{p, q}$. It generalizes the results of Lai and Teh in \cite{LaiTeh} for the case $q=0$. It starts by using a Peter-Weyl decomposition to write the spaces of Weyl spinors as sums $\Gamma (S^\pm) = \bigoplus_{\pi, \mu} E^\pm_{\pi, \mu}$, where the isometry group of the metric acts on each subspace $E^\pm_{\pi, \mu}$ through (one or more copies of) a single irreducible $\SU(3) \times \SU(3)$-representation. These are labelled by pairs $(\pi, \mu)$ of $\SU(3)$-irreps. Each such pair also has two associated real constants $p_{\pi, \mu}$ and $q_{\pi, \mu}$, coming from the Casimirs of the two representations. Then the operator $\sD^{p, q}$ preserves the subspaces of spinors $E^+_{\pi, \mu} \oplus E^-_{\pi, \mu}$ and its eigenvalues there are of the form
\begin{equation*}
\lambda_{\pi, \mu}^{\pm, \varepsilon} (p,q) \; = \; \pm \, \tfrac{2}{a} \,\sqrt{(p - p_{\pi, \mu})^2 + (q + \varepsilon\, q_{\pi, \mu})^2 } \ ,
\end{equation*}
where $\varepsilon = \pm $ and $a$ is the fixed constant of the bi-invariant metric on $K$. Thus, the eigenvalues of $\sD^{p, q}$ are essentially determined by the distance in the plane from the parameter point $(p, q)$ to the various representation points $(p_{\pi, \mu}, \pm q_{\pi, \mu})$. There is an infinite number of such representation points in the plane, coming from different pairs $(\pi, \mu)$ of $\SU(3)$-irreps. In particular, $\sD^{p, q}$ has zero modes precisely when the parameter point $(p, q)$ coincides with one of the representation points. All this is described rigorously and in detail in theorem \ref{TheorDecompositionEpimu} and corollary \ref{SpectrumBiinvariantDirac}, including the eigenvalue multiplicities.

Section \ref{SectionBiInvariantConnections} then establishes certain symmetries of the spectra, such as $\mathrm{Spec}\: \sD^{p, q}  = \mathrm{Spec}\: \sD^{p, -q}$, which corresponds to $\nabla \rightarrow \nabla^\ast$, and $\mathrm{Spec}\: \sD^{p, q} =  \mathrm{Spec}\: \sD^{\frac{3}{2}-p \, , \, q}$, which corresponds to changing the sign of torsion in $\nabla$ while keeping the same non-metricity. It also proves that the eigenvalues of $\sD^{p, q}$ always have even multiplicities when $q=0$, whereas in the generic $q\neq 0$ case some of the eigenvalues coming from the simplest representations have multiplicity 9. Thus, one can generically detect the connection non-metricity by inspecting the spectrum of the induced operator $\sD^\CC_2$.

Finally, section \ref{ApplicationSM} studies a physically motivated question about the operators $\sD^{p, q}$. It considers the $\SU(3) \times \SU(3)$-representations on the $\sD^{p, q}$-eigenspaces inside the Peter-Weyl summands $E^+_{\pi, \mu} \oplus E^-_{\pi, \mu}$. Then it investigates how they restrict and descend to representations of $G_{\mathrm{SM}} = (\SU(3) \times \SU(2) \times \mathrm{U}(1))/ \mathbb{Z}_6 $, which is the gauge group of the Standard Model. This group appears naturally in the context of Kaluza-Klein models, because the bi-invariant metric on $K$ is unstable under $TT$-deformations with respect to the Einstein-Hilbert functional. The known direction of instability corresponds to a TT-deformation of the metric that breaks its isometry group precisely to $G_{\mathrm{SM}}$ \cite{Bap1, Jensen}. 

In any case, in section \ref{ApplicationSM} we find that the $\SU(3) \times \SU(3)$-representations always restrict and descend to $G_{\mathrm{SM}}$, and all the fermionic representations in the Standard Model show up in the $\sD^{p, q}$-eigenspaces, except the representations corresponding to the right-handed electron and its antiparticle. Other exotic representations also appear, which would hypothetically correspond to heavier, not yet observed fermions. We also note that when the spinor bundle is substituted by the twisted version $S\otimes TK$ and the operator $\sD^{p, q}$ is twisted accordingly, then all the quark and lepton representations in the Standard Model do show up in the eigenspaces, including the right-handed electron.

\section{Preliminaries}
\label{SectionPreliminaries}

\subsection{The Okubo model of the spinor bundle of $\SU(3)$}
\label{FibrewiseOkubo}

The Lie algebra $\su (3)$ has a two-dimensional space of ${\mathrm{Ad}}_{\,\SU (3)}$-equivariant, bilinear, algebraic products. All such products are linear combinations of the commutator $[ u, v  ]$ and of the traceless part of the anticommutator, 
\begin{align}
i \{ u, v  \}_0 \; := \;  i \big( uv \, + \,  vu  \,-  \, \tfrac{2}{3} \,  {\mathrm {Tr}} (u v) \, I_3  \big) \ ,
\end{align}
where $u, v \in \su(3)$. The non-associative Okubo product is the combination
\begin{equation}
\label{DefinitionOkuboProduct}
u \ok v \; := \;  a \, \big( [u, v] +  \sqrt{3}\, i  \{ u, v  \}_0  \big)
\end{equation}
for a fixed constant $a \in \mathbb{R}^+$. With respect to the ${\mathrm{Ad}}_{\SU (3)}$-invariant inner product
\begin{equation}
\label{AdInvariantProduct}
\langle u ,  v \rangle \; := \; 2 \, a^2 \, {\mathrm {Tr}} (u^\dag v) \ ,
\end{equation}
the Okubo product satisfies the notable identities
\begin{align}
[u, v \ok w]  \; &= \;  [u, v] \ok w \: + \: v \ok [u, w]  & \qquad \qquad & \text{(Ad-equivariance)}   \label{AdInvariantOkubo}  \linebr
\langle u \ok v,  u \ok w \rangle  \; &= \;  \langle u ,  u \rangle \,  \langle v ,  w \rangle & \qquad \qquad & \text{(orthogonality)}   \label{OrthogonalityOkubo}  \linebr
\langle u \ok v, w \rangle \;& = \; \langle u ,  v \ok w \rangle \; = \; \langle v,  w \ok u \rangle   & \qquad \qquad & \text{(adjunction)} \ ,  \label{AdjunctionOkubo}
\end{align}
and the Clifford-like relations
\begin{equation}
\label{CliffordOkubo}
( u \ok v) \ok w  +  ( w \ok v) \ok u   \; = \; 2\, \langle u , w \rangle  \, v   \; = \;  u \ok ( v \ok w ) +   w \ok ( v \ok u )   
\end{equation}
for all $u, v, w \in \su(3)$. See for instance the book by Okubo \cite{OkuboBook}, sections 4.2 and 4.3. Several additional identities of $\ok$ are given in appendix \ref{AppendixOkuboIdentities}.

Now let $g$ be a fixed Riemannian metric on the tangent bundle $TK$. The derivative of left multiplication on the group can be used to identify $TK$ with the product $K \times \su(3)$. Then a vector field is viewed as a map $K \rightarrow \su(3)$. The metric $g$ is a map from $K$ to the space of inner products on $\su(3)$. Define two additional trivial vector bundles: 
\begin{align}
\label{DefinitionSpinorBundles}
S^+ &:= K \times \su(3)  \linebr
S^- &:= K \times \su(3) \ . \nonumber
\end{align} 
Sections of $S^\pm$ can also be viewed as maps $K \rightarrow \su(3)$. The inner product on the real fibres of $S^\pm$ is taken to be the Ad-invariant product $\langle , \rangle$ on $\su(3)$. 

It is possible to lift the Okubo product on $\su(3)$ to bilinear bundle maps $TK \times S^\pm \rightarrow S^\mp$ representing Clifford multiplication \cite{Bap5}. For this, fix the Riemannian metric $g$ on $TK$. Let $\alpha: TK \rightarrow TK$ be the unique automorphism that projects to the identity on $K$, is positive-definite, and satisfies 
\begin{equation}
\label{DefinitionAlpha}
 g(u, v) \; = \; \langle \alpha^{-1} (u), \, \alpha^{-1} (v) \rangle   \qquad  \qquad  \langle \alpha (u),  v \rangle \; = \; \langle u, \alpha (v) \rangle 
\end{equation}
for all vectors $u, v \in TK$ \cite{Wang, BG}. Identifying $TK$ and $S^\pm$ with $K \times \su (3)$, the traditional Clifford multiplication $\cdot$ of vectors and spinors is written in  \cite{Bap5} as 
\begin{equation}
\label{TraditionalCliffordMultiplication}
v \cdot  \begin{bmatrix} \psi^+ \\ \psi^- \end{bmatrix} \ := \  \begin{bmatrix}  - \,  \psi^- \ok  ( \alpha^{-1} v)  \\  ( \alpha^{-1} v) \ok \psi^+ \end{bmatrix} \ .
\end{equation}
On the right-hand side, the elements $v$ and $\psi^\pm$ should all be regarded as having values in $\su(3)$, so they can be multiplied with the Okubo product and transformed with the automorphisms $\alpha$. Using \eqref{DefinitionAlpha} and the properties of $\ok$, one checks that indeed
\begin{align}
\label{CliffordProperties}
v \cdot v \cdot  \psi  \; &= \; -\, g(v, v) \,  \psi   \qquad \qquad \ \  v \cdot (\Gamma_S\, \psi)  \; = \; -\, \Gamma_S\,   ( v \cdot \psi) \linebr
\langle v \cdot \psi , \phi \rangle   \; &= \;  - \; \langle \psi ,  v \cdot \phi \rangle        \ ,  \nonumber
\end{align}
where $ \Gamma_S$ denotes the chiral operator acting on Weyl spinors as $\Gamma_S\, \psi^\pm = \pm \, \psi^\pm$.

\subsection{Non-metric connections on $TK$}
\label{NonMetricity}

Any affine connection $\nabla$ on $TK$ has a natural decomposition as a sum of a $g$-compatible (metric) connection $\nabla^\mm$ and a non-metricity tensor $Q^\nabla$. More precisely,
\begin{equation}
\label{MetricDecompositionConnection}
\nabla_X Y \: =\:  \nabla^\mm_X \,Y \: - \:  \frac{1}{2}\, \sum\nolimits_k \, Q(X, Y, V_k)\, V_k \ ,
\end{equation}
where $\{V_j\}$ is any $g$-orthonormal trivialization of $TK$. Then $Q(X, Y, Z)  =  (\nabla_X g) (Y, Z)$ is symmetric in the last two entries. The tensor $Q$ has two independent $g$-traces. These are the 1-forms on $K$ defined by 
\begin{equation}
\label{WeylFormsDefinition}
\wf(X) \; := \; \frac{1}{8} \, \sum\nolimits_j Q(X, V_j, V_j)  \qquad\qquad \ \swf(X) \; := \; \frac{1}{8} \, \sum\nolimits_j Q(V_j, V_j, X)  \ . 
\end{equation}
So $\wf$ is the Weyl form while $\swf$ is often called the second trace of $\nabla$. The non-metricity tensor can then be decomposed as a sum of pure traces and a traceless part $\mathring{Q}$:
\begin{multline}
\label{QDecompositionFormula}
Q(X, Y, Z) \; = \; \frac{4}{35}\, \big[\,  (9\,\wf - 2 \,\swf)(X) \: g(Y, Z) \: + \: (8 \,\swf - \wf)(Y) \: g(X, Z) \: \\ + \: (8 \,\swf - \wf)(Z) \: g(X, Y) \,  \big] \: + \: \mathring{Q}(X, Y, Z)  \ .
\end{multline}
This formula defines $\mathring{Q}$. It implies that $\mathring{Q}$ is symmetric in the last two entries and that both its traces vanish, as one can check directly. 

The torsions of $\nabla$ and $\nabla^\mm$ are related by 
\begin{equation}
\label{RelationTorsionNonMetricity}
T^{\nabla}(X,Y) \: =\: T^{\nabla^\mm}(X,Y) \: - \:  \frac{1}{2}\, \sum\nolimits_k \, [\, Q(X, Y, V_k) -  Q(Y, X, V_k)  \, ]  \, V_k \ .
\end{equation}
So the trace of torsion $\tau^{\nabla}(X) :=  \sum\nolimits_j g(T^{\nabla}(X, V_j), V_j) $  satisfies the relation
\begin{equation}
\tau^{\nabla} \: = \:  \tau^{\nabla^{\mm}} - 4 \,\wf  + 4 \,\swf \ .
\end{equation}

\section{Three real connections induced by $\nabla$ on $S^+$}
\label{ThreeRealConnectionsS+}

Let $\nabla$ be an affine connection on $TK$, not assumed compatible with the metric $g$. Let $\{ v_j\}$ be an oriented basis of $\su (3)$ that is $\langle , \rangle$-orthonormal. Let $v_j^\LL$ denote the extension of $v_j$ as a left-invariant vector field on $K$. Then \eqref{DefinitionAlpha} implies that the vector fields 
\begin{equation}
\label{DefinitionVj}
V_j \; := \;  \alpha (v_j^\LL)  
\end{equation}
form a $g$-orthonormal trivialization of $TK$. Given a vector field $Y$ on $K$, consider the map $A_Y : K \rightarrow  \mathrm{End}( \su(3))$ defined by
\begin{align}
\label{EndomorphismConnection}
 (A_Y)(v_j)  \: &:=\:  \sum\nolimits_k \, g(\nabla_{Y} V_j , V_k) \, v_k   \nonumber  \linebr
 &=\:  \sum\nolimits_k \big[ \,g(\nabla^\mm_{Y} V_j , V_k) \: -\: \frac{1}{2}\, Q(Y, V_j, V_k)  \, \big]  \, v_k \nonumber   \linebr
 &=\: (A^\mm_Y)(v_j) \: -\: \frac{1}{2}\, \sum\nolimits_k Q(Y, V_j, V_k) \, v_k \ . 
\end{align}
Since $\nabla^\mm$ is metric, $A_Y^\mm$ is the skew-adjoint component of $A_Y$ with respect to $\langle ,  \rangle$, while the non-metricity $Q$ determines the self-adjoint part.
\begin{definition}
\label{DefinitionThreeRealConnections}
Regarding vector fields and Weyl spinors as maps $K \rightarrow \su(3)$, define three connections $\nabla^r$ on $S^\pm$ by the expressions 
\begin{align}
\label{CondensedConnections}
\nabla^r_Y \, \psi^+  \; &:= \;  \partial_Y \psi^+ \; +\;  \rho^{r+1}_{A_Y} (\psi^+)    \linebr
\nabla^r_Y \, \psi^-  \; &:= \;  \partial_Y \psi^- \; +\;  \rho^{r+2}_{A_Y} (\psi^-)   \nonumber   \ ,
\end{align}
where the $\rho^r$ come from \eqref{rho3}-\eqref{rho2} and the indices $r=0, 1, 2$ are taken modulo 3.
\end{definition}
For a general endomorphism $A \in \mathrm{End}( \su(3))$, the three maps $\rho_A^r:  \su(3) \rightarrow  \su(3)$ are
\begin{align}
\rho^0_A \, (\psi)  \: &= \:   \sum\nolimits_j  \, \langle v_j, \psi \rangle \,  A\, v_j  \: = \: A \, \psi    \label{rho3} \linebr
\rho^1_A \, (\psi)  \: &= \:  - \frac{1}{4} \,  \sum\nolimits_j  \, [ ( A\, v_j) \ok \psi ] \ok v_j    \label{rho1} \linebr
\rho^2_A \, (\psi ) \: &= \:  - \frac{1}{4} \, \sum\nolimits_j  \, v_j \ok [\psi \ok ( A\, v_j) ]  \ ,    \label{rho2}
\end{align}
These expressions are direct extensions of the formulas presented in \cite{Bap5} for the case of metric connections, where $A_Y$ and $A$ are endomorphisms in $\mathfrak{so}(\su (3)) \subset  \mathrm{End}( \su(3))$.  

The correspondences $A \mapsto \rho^r_A$ define three maps  $\rho^r: \mathrm{End}( \su(3)) \rightarrow  \mathrm{End}( \su(3))$. As described in \cite{Bap5}, when $A$ is traceless and anti-symmetric with respect to $\langle, \rangle$, so are the endomorphisms $\rho^r_A$, and the restrictions $\rho^r: \mathfrak{so}(\su (3)) \rightarrow   \mathfrak{so}(\su (3))$ are just the three inequivalent 8-dimensional representations of $\mathfrak{so}(8) \simeq \mathfrak{so}(\su (3))$. Namely, $\rho^1$ and $\rho^2$ are the two spin representations, while $\rho^0$ is the vector one. Moreover, when $\nabla$ is metric, the connections $\nabla^0$ on $S^\pm$ are the usual spinorial lifts of $\nabla$, while $\nabla^1$ and $\nabla^2$ are the spinorial lifts of the triality rotations of $\nabla$.

Given an endomorphism $A \in \mathrm{End}( \su(3))$, decompose it as $A = A^\mm + A^{\mathrm{s}}$, the sum of its anti-symmetric and symmetric parts with respect to $\langle , \rangle$. The next lemma shows that the maps $\rho^1$ and $\rho^2$ treat $A^{\mathrm{s}}$ in a completely different way from $\rho^0$.
\begin{lemma}
Given an endomorphism $A = A^\mm + A^{\mathrm{s}}$, the maps $\rho^r_A : \su(3) \rightarrow \su(3)$ defined in \eqref{rho1} decompose as 
\begin{align}
\rho^r_A \; &= \; \rho^r_{A^\mm} \:- \:  \tfrac{1}{4}\, \mathrm{Tr}(A^{\mathrm{s}})\, \, \mathrm{Id}  \qquad \text{for } \ \  r=1, 2     \label{rhosimplified}  \linebr
\rho^0_A \; &= \; A^\mm \: + \:  A^{\mathrm{s}}  \ . \nonumber
\end{align}
\end{lemma}
\begin{proof}
The statement for $\rho^0$ follows from the definition \eqref{rho3}. For $\rho^1$, substitute $u = A^{\mathrm{s}} v_j$, $v = \psi$ and $w = v_j$ in the first Clifford-like relation \eqref{CliffordOkubo} and sum over $j$:
\[
\sum\nolimits_j \big[ (A^{\mathrm{s}} v_j) \ok \psi \big] \ok v_j \; + \; \sum\nolimits_j (v_j \ok \psi) \ok (A^{\mathrm{s}} v_j) \; = \; 2 \sum\nolimits_j \langle A^{\mathrm{s}} v_j , v_j \rangle \, \psi \; = \; 2\, \mathrm{Tr}(A^{\mathrm{s}}) \, \psi \ .
\]
The first sum on the left is proportional to $\rho^1_{A^{\mathrm{s}}}$. Using that $\{v_j\}$ is $\langle , \rangle$-orthonormal and that $A^{\mathrm{s}}$ is symmetric, the second sum  can be rewritten as
\[
\sum\nolimits_{j,k} \langle A^{\mathrm{s}} v_j , v_k \rangle \, ( v_j \ok \psi ) \ok v_k \; = \; \sum\nolimits_{j,k} \langle v_j , A^{\mathrm{s}} v_k \rangle \, ( v_j \ok \psi ) \ok v_k \; = \; \sum\nolimits_k \big[ (A^{\mathrm{s}} v_k) \ok \psi \big] \ok v_k \ .
\]
So the two sums on the left coincide. Comparing with \eqref{rho1} gives $\rho^1_{A^{\mathrm{s}}}(\psi) = - \tfrac14 \mathrm{Tr}(A^{\mathrm{s}}) \psi$. The proof for $\rho^2$ is the same, starting from the second Clifford-like relation in \eqref{CliffordOkubo}.
\end{proof}
As mentioned before, on the metric part the correspondences $A^\mm \mapsto \rho^r_{A^\mm}$ are automorphisms of the Lie algebra $\mathfrak{so}(\su (3))$. Hence they satisfy $\rho^r_{[A^\mm, B^\mm]} =  [\rho^r_{A^\mm } , \rho^r_{B^\mm} ]$. Moreover, under the decompositions $A= A^\mm + A^s$, the anti-symmetric part of the commutator is $[A, B]^\mm = [A^\mm, B^\mm] + [A^s, B^s]$, while its symmetric part is $[A, B]^s = [A^\mm, B^s] + [A^s, B^\mm]$. Then it follows from expressions \eqref{rhosimplified} for $\rho^r_A$ that
\begin{align}
\rho^r_{[A, B]} \; &= \; [\,\rho^r_{A }\, ,\, \rho^r_{B} \,] \; + \;  \rho^r_{[A^s, B^s]}   \qquad \text{for}\ \ r= 1, 2    \nonumber \linebr
\rho^0_{[A, B]} \; &= \; [\,\rho^0_{A }\, ,\, \rho^0_{B} \,]
\end{align}
for general endomorphisms $A, B \in \mathrm{End}( \su(3))$. So only $\rho^0$ defines a Lie algebra automorphism of $\mathrm{End}( \su(3))$. 

Now, the connections $\nabla^r$ on $S^+$ are defined through $\rho^r_{A_Y}$, and expression $\eqref{EndomorphismConnection}$ gives a decomposition of $A_Y$ into anti-symmetric and symmetric parts. So \eqref{rhosimplified} also implies:
\begin{corollary}
Under the decomposition \eqref{MetricDecompositionConnection} of $\nabla$, the three connections $\nabla^r $ induced on $S^+$ defined in \eqref{CondensedConnections} decompose as
\begin{align}
\nabla^r_Y \psi^+  \; &= \; (\nabla^\mm)^r_Y \, \psi^+ \: + \: \wf (Y) \, \psi^+  \qquad \quad \  \text{for } \ \  r=0, 1    \label{ExplicitSpinorConnection1}  \linebr
\nabla^2_Y \psi^+  \; &= \; (\nabla^\mm)^2_Y \, \psi^+ \: -\: \frac{1}{2}\, \sum\nolimits_{j,k}  \langle v_j, \psi^+ \rangle \, Q(Y, V_j, V_k) \, v_k \ ,    \label{ExplicitSpinorConnection2}
\end{align}
where $\wf$ is the Weyl 1-form in \eqref{WeylFormsDefinition}.
\end{corollary}
Thus, the induced connections $\nabla^0$ and $\nabla^1$ on $S^+$ only perceive the non-metricity of $\nabla$ through one of its traces, the Weyl form $\wf$. In contrast, the connection $\nabla^2$ gets contributions from the whole non-metricity tensor $Q^\nabla$.
\begin{remark}
\label{ClarificationThreeMetricConnections1}
The connection $(\nabla^\mm)^0$ on $S^+$, as defined here, coincides with the usual spinorial lift of the metric connection $\nabla^\mm$ on $TK$ appearing in the decomposition \eqref{MetricDecompositionConnection} of $\nabla$. The connections $(\nabla^\mm)^1$ and $(\nabla^\mm)^2$ on $S^+$, as defined here, coincide with the spinorial lifts of the two metric connections on $TK$ obtained by triality rotation of $\nabla^\mm$ (see \cite[sec. 4]{Bap5}). One can also describe $(\nabla^\mm)^2$ as being the transport of $\nabla^\mm$ under the triality isometry ${\mathcal I}^+: TK \rightarrow S^+$ constructed in \cite{Bap5}. In this other picture, $(\nabla^\mm)^1$ is the transport of $(\nabla^\mm)^-$ (the spinorial lift of $\nabla^\mm$ to $S^-$) under the composition of isometries ${\mathcal I}^+ \circ ({\mathcal I}^-)^{-1} : S^- \rightarrow S^+$.
\end{remark}

The connections $\nabla^r$ on $S^+$ are not compatible with the inner product $\langle, \rangle$ of spinors, in general. More precisely, we have:
\begin{proposition}
\label{PropMetricNonCompatibility}
For all spinors $\psi_1, \psi_2 \in \Gamma(S^+)$, the connections $\nabla^r$ satisfy
\begin{align}
\label{MetricNonCompatibility}
 \langle \nabla^r_X \psi_1 , \psi_2 \rangle \; + \; \langle \psi_1 , \nabla^r_X \psi_2 \rangle \; &= \; \partial_X \langle \psi_1 , \psi_2 \rangle \; + \;  2  \, \wf(X) \, \langle \psi_1 , \psi_2 \rangle \qquad \text{for}\ \  r=0,1 \ ,  \nonumber \linebr
  \langle \nabla^2_X \psi_1 , \psi_2 \rangle \; + \; \langle \psi_1 , \nabla^2_X \psi_2 \rangle \; &= \;  \partial_X \langle \psi_1 , \psi_2 \rangle \; -\:  \sum\nolimits_{j,k}  \langle v_j, \psi_1 \rangle \,  \langle v_k, \psi_2 \rangle \,  Q(X, V_j, V_k) \, ,
\end{align}
\end{proposition}
So $\nabla^0$ and $\nabla^1$ are always Weyl connections on $S^+$, in the classical sense of preserving the spinor inner product up to scale \cite{Folland}. Only $\nabla^2$ can be strongly non-metric on $S^+$.

\section{Three real Dirac operators on $S$}
\label{ThreeRealDiracOperators}

\subsection{The half-Dirac operators}

We have established that the data $(g,\nabla)$ determines three natural connections $\nabla^r$ on the chiral spinor bundle $S^+$. 
After contraction through Clifford multiplication, these connections determine three linear, first-order differential operators: 
\begin{equation}
\label{DefinitionDr}
\cD_r: \Gamma(S^+) \rightarrow \Gamma(S^-) \qquad \qquad  \cD_r \, \psi^+ \: := \: \sum\nolimits_j \, V_j \cdot \nabla^r_{V_j} \psi^+ \ ,
\end{equation}
where $\{ V_j\}$ denotes any $g$-orthonormal trivialization of $TK$. The three operators share the same principal symbol, given by Clifford multiplication, hence all three are elliptic.
\begin{proposition}
\label{PropDecompositionsDr}
The Dirac-type operators $\cD_r$ can be decomposed as
\begin{align}
\label{DecompositionsDr}
\cD_r \,\psi^+ \; = \; (\cD_r^{\mm}\: + \:   {\mathcal Q}_r) \, \psi^+    \qquad \qquad  
\cD_r^\dag \, \psi^- \; = \;  \big[ (\cD_r^{\mm})^\dag \: + \:   {\mathcal Q}_r^\ast \big]\, \psi^-  \ ,
\end{align}
where $\cD_r^{\mm}$ is the Dirac operator of the metric connection $(\nabla^\mm)^r$ and the algebraic operators $\cQ_r: \Gamma(S^+) \rightarrow \Gamma(S^-)$ are determined by the non-metricity tensor $Q$. Regarding vector fields and Weyl spinors as maps $K \rightarrow \su(3)$, the $\cQ_r$ can be further decomposed as 
\begin{align}
\cQ_0\, \psi^+ \; &= \; \cQ_1 \, \psi^+ \;  = \;    \wf^\sharp \ok \psi^+     \label{ExplicitcQ}  \linebr 
\cQ_2 \,\psi^+ \: &= \; \frac{2}{35} \, \left[ (2 \,\swf^\sharp - 9\, \wf^\sharp) \ok \psi^+ \: + \:   \psi^+ \ok ( \wf^\sharp - 8 \, \swf^\sharp ) \right] \: - \: \frac{1}{2} \, \sum_{j,k,l} \, \mathring{Q}_{jkl} \: \langle v_k , \psi^+ \rangle \; v_j \ok v_l   \nonumber  \ ,
\end{align}
where $\wf$, $\swf$ and $\mathring{Q}$ are the two traces and the traceless part of non-metricity, as in \eqref{WeylFormsDefinition} and \eqref{QDecompositionFormula}, and we have denoted by $\wf^\sharp = \sum_j \wf(V_j)\,  v_j$ the map $K \rightarrow \su(3)$ representing the vector field $g$-dual to the 1-form $\wf$.
\end{proposition}
\begin{proof}
Start with the case  $r=0, 1$. Regarding vector fields and Weyl spinors as maps $K \rightarrow \su(3)$, formula \eqref{ExplicitSpinorConnection1} for $\nabla^r$ and formula \eqref{TraditionalCliffordMultiplication} for Clifford multiplication imply that
\begin{align}
 \sum\nolimits_j \, V_j \cdot \nabla^r_{V_j} \psi^+ \; &= \;  \sum\nolimits_j \, V_j \cdot (\nabla^\mm)^r_{V_j} \psi^+ +  \wf (V_j) \, V_j \cdot \psi^+  \nonumber \linebr
 &= \; \cD_r^{\mm} \, \psi^+ \:  + \:  \sum\nolimits_j \wf (V_j)\,  v_j \ok  \psi^+ \; = \; \cD_r^{\mm} \, \psi^+ \:  + \: \wf^\sharp \ok \psi^+  \ .
\end{align}
For $r=2$, similar calculations using expression \eqref{ExplicitSpinorConnection2} for $\nabla^2$ imply that
\begin{equation}
\label{IntermediateExplicitQ3}
 \sum\nolimits_j \, V_j \cdot \nabla^2_{V_j} \psi^+ \; = \;  \cD_2^{\mm} \, \psi^+ \:  -\: \frac{1}{2}\, \sum\nolimits_{j,k, l}  \langle v_k, \psi^+ \rangle \, Q(V_j , V_k, V_l) \,  v_j \ok v_l  \ .
\end{equation}
The sum on the right-hand side produces expression \eqref{ExplicitcQ} for $\cQ_2 \,\psi^+$ after decomposing the components $Q(V_j , V_k, V_l)$ of non-metricity according to \eqref{QDecompositionFormula}.
\end{proof}
For the record, the adjoint operators $\cQ^\ast_r: \Gamma(S^-) \rightarrow \Gamma(S^+)$ satisfy the pointwise relation $\langle \cQ_r \,\psi^+ , \psi^- \rangle = \langle \psi^+ , \cQ_r^\ast \, \psi^- \rangle $ and are given by
\begin{align}
\cQ_0^\ast \, \psi^- \; &= \; \cQ_1^\ast \, \psi^- \;  = \;   \psi^- \ok \wf^\sharp      \label{ExplicitcQConj}    \linebr 
\cQ_2^\ast \,\psi^- \: &= \; \frac{2}{35} \, \left[  \psi^- \ok (2 \,\swf^\sharp - 9\, \wf^\sharp)  \: + \:    ( \wf^\sharp - 8 \, \swf^\sharp ) \ok \psi^- \right] \: - \: \frac{1}{2} \, \sum_{j,k,l} \, \mathring{Q}_{jkl} \:  \langle v_j \ok v_l , \psi^- \rangle \; v_k \nonumber \ ,
\end{align}
when we regard Weyl spinors as maps $K \rightarrow \su(3)$. These expressions follow from formulas \eqref{ExplicitcQ} for the $\cQ_r$ and the adjunction relations \eqref{AdjunctionOkubo} of the Okubo product on $\su(3)$.

\subsection{Self-adjoint Dirac operators on $S$}

Now we want to define self-adjoint Dirac-type operators on the full spinor bundle $S = S^+ \oplus S^-$ associated with the connections $\nabla^r$ on $S^+$. For $r=0,1,2$, write
\begin{equation}
\label{DefinitionSelfAdjointOperators}
\sD_r \; := \; \begin{bmatrix} 0 & \cD^\dag_r \\ \cD_r & 0 \end{bmatrix}  \qquad \quad \sD^\mm_r \; := \; \begin{bmatrix} 0 & (\cD^\mm)^\dag_r \\ \cD^\mm_r & 0 \end{bmatrix}  \qquad \quad   \sQ_r \; := \; \begin{bmatrix} 0 & \cQ^\ast_r \\ \cQ_r & 0 \end{bmatrix} \ .
\end{equation}
These are real, formally self-adjoint operators on $S$ that anticommute with the chiral operator $\Gamma_S$. The decompositions \eqref{DecompositionsDr} of $\cD_r$ and $\cD^\dag_r$ imply that 
\begin{equation}
\label{TwoPartssD}
\sD_r \; = \; \sD_r^\mm  \; +  \; \sQ_r  \ .
\end{equation}
So the Dirac-type operator $\sD_r$ on $S$ defined by $\nabla$ is the sum of the Dirac-type operator $\sD^\mm_r$ defined by the metric part $(\nabla^\mm)^r$ of the connection, plus an algebraic contribution $\sQ_r$ coming from the non-metricity of $\nabla$. Reference \cite{Bap5} gives explicit expressions for the three self-adjoint operators $\sD^\mm_r$ defined by a metric connection. Here we will give more explicit expressions for the contributions $\sQ_r$ of non-metricity. 

As usual, let $\{v_j \}$ be a $\langle , \rangle$-orthonormal basis of $\su(3)$ and let $\{V_j \}$ be the associated $g$-orthonormal trivialization of $TK$, as in \eqref{DefinitionVj}. Then:
\begin{proposition}
\label{DecompositionssQ}
The endomorphisms $\sQ_r: S \rightarrow S$ can be written as the combinations of products of gamma matrices 
\begin{align}
{\sQ}_0\, \psi \; &= \; {\sQ}_1 \,\psi \; = \;  \sum\nolimits_{j} \,\wf_j  \, \gamma_j \, \Gamma_S \, \psi     \label{ExplicitsQ}     \linebr
{\sQ}_2 \, \psi \; &= \; \sum\nolimits_{i < j < k}  \, H^Q_{ijk} \, \gamma_{i} \gamma_{j} \gamma_{k}\,  \psi \: - \: \frac{1}{2}\, \sum\nolimits_{j} \,\wf_j  \, \gamma_j \, \Gamma_S \, \psi \ . \label{ExplicitsQ2}
\end{align}
Here $\Gamma_S$ is the chiral operator satisfying $\Gamma_S \psi^\pm = \pm \psi^\pm$, the $\wf_j = \wf(V_j)$ are the components of the Weyl 1-form in \eqref{WeylFormsDefinition}, and the coefficients $H^Q_{ijk}$ are 
\begin{equation}
\label{ExplicitHQ3Form}
H^Q_{ijk}\:  = \:   \frac{1}{16} \,  \sum\nolimits_{l,m, n}  \big\langle     (v_k \ok v_l) \ok v_j  \,  , \,    (v_m \ok v_n ) \ok v_i  \big\rangle \; Q(V_m, V_l, V_n)  \ .
\end{equation}
\end{proposition}
\begin{proof}
Start with the case  $r=0, 1$. Using the definition of ${\sQ}_r$, formulas \eqref{ExplicitcQ} and \eqref{ExplicitcQConj} for $\cQ_r$ and $\cQ_r^\ast$, and then formula \eqref{TraditionalCliffordMultiplication} for Clifford multiplication, we get 
\[
{\sQ}_r\,  \begin{bmatrix}  \psi^+  \\  \psi^- \end{bmatrix} \; =\;  \begin{bmatrix} \cQ_r^\ast \, \psi^-  \\  \cQ_r\, \psi^+ \end{bmatrix} \; =\;  \sum_j\,  \wf(V_j) \begin{bmatrix}  \psi^- \ok v_j  \\  v_j \ok \psi^+ \end{bmatrix} \; =\;  \sum_j\,  \wf(V_j) \; V_j \, \cdot\,   \begin{bmatrix}  \psi^+  \\  - \psi^- \end{bmatrix} \ .
\]
This can be written as ${\sQ}_r\, \psi = \sum_j\,  \wf_j \gamma_j \,  \Gamma_S\, \psi$, since $\{V_j\}$ is a $g$-orthonormal frame of $TK$. 

In the case $r=2$, decomposition \eqref{ExplicitsQ2}  can be obtained by applying proposition \ref{PropositionDecompositionB} with $\sB = \sQ_2$. Indeed, from \eqref{IntermediateExplicitQ3} we know that
\begin{equation}
\label{ExplicitcQ3}
\cQ_2\, \psi^+ \; = \;  -\: \frac{1}{2}\, \sum\nolimits_{j,k, l}  \langle v_k, \psi^+ \rangle \, Q(V_j , V_k, V_l) \:  v_j \ok v_l  \ .
\end{equation}
Applying this expression to \eqref{ExpressionTau} and \eqref{ExpressionHQ} with $B = \cQ_2$, we get for example that
\begin{align}
H^Q_{ijk} \: &= \:  -\, \tfrac{1}{8} \,  \sum\nolimits_l \,  \langle  \, v_i \ok [ (v_k \ok v_l) \ok v_j ] , \,   \cQ_2\, v_l \,  \rangle    \nonumber \linebr
 &= \:   \tfrac{1}{16} \,   \sum\nolimits_{l, m, s, n} \,    \langle  \, v_i \ok [ (v_k \ok v_l) \ok v_j ] , \,   v_m \ok v_n \,  \rangle \:   \langle v_s, v_l \rangle \, Q(V_m , V_s, V_n)     \nonumber \linebr
 &= \:   \tfrac{1}{16} \,   \sum\nolimits_{l, m, n} \,    \langle  \, (v_k \ok v_l) \ok v_j  , \,  ( v_m \ok v_n)  \ok v_i  \,  \rangle \:    Q(V_m , V_l, V_n)   \ .  \nonumber  \qedhere
\end{align}
\end{proof}
The proof of formula \eqref{ExplicitHQ3Form} gives alternative expressions for the coefficients $H^Q_{ijk}$, written in terms of products of gamma matrices acting on spinor space $\Delta$, instead of Okubo products on $\su(3)$. For example, from \eqref{DecompositionBGammaAux3} and \eqref{CoefficientsBeta3} in the proof of proposition \ref{PropositionDecompositionB}, with $\sB = \sQ_2$, we get that for indices $i < j< k$:
\begin{equation}
\label{AlternativeExplicitHQ3Form}
H^Q_{ijk}\; = \; \tfrac{1}{16} \, \mathrm{Tr}(\gamma_{i} \gamma_{j} \gamma_{k} \, \sQ_2 ) \; = \; \tfrac{1}{8} \, \sum\nolimits_{v_l \in \Delta^+}\, \langle v_l , \, \gamma_{i}  \gamma_{j} \gamma_{k} \,  \cQ_2 v_l \rangle  \ .
\end{equation}

Combining the decomposition of $\sQ_r$ with the results of \cite{Bap5} for the three self-adjoint Dirac operators $\sD_r^\mm$ induced by the metric connection $\nabla^\mm$ on $TK$, we get the gamma matrix structure of the full operators $\sD_r$ induced by the affine connection $\nabla$.
\begin{theorem}
\label{TheorDecompositionssD}
The three self-adjoint Dirac-type operators on the spinor bundle $S$ induced by the affine connection $\nabla$ on $TK$ can be written as
\begin{align}
\sD_r \psi \: &= \: \sum_j  \gamma_j \, \big( \partial_{V_j}  \, +  \, \tfrac{1}{2}\, (\divergence_g V_j)\,  \big)\psi \: + \: \sum_{j < k < l}   H^{\mm, r}_{jkl}  \, \gamma_{j} \gamma_{k} \gamma_{l}\,  \psi \: + \:  \sum_{j} \, ( \wf_j - \tfrac{1}{2} \, \tau^{\mm, r}_j )  \, \gamma_j \, \Gamma_S \, \psi   \nonumber \linebr
\sD_2 \psi \: &= \:  \sum_j  \gamma_j \, \big( \partial_{V_j}  \, +  \, \tfrac{1}{2}\, (\divergence_g V_j)\,  \big)\psi \: +\: \sum_{j < k < l}   (H^{\mm, 2}_{jkl} +  H^Q_{jkl}) \, \gamma_{j} \gamma_{k} \gamma_{l}\,  \psi  \nonumber \\  
&\quad \ - \: \tfrac{1}{2}\, \sum\nolimits_{j} \, (\wf_j + \tau^{\mm, 2}_j )  \, \gamma_j \, \Gamma_S \, \psi  \ .   \label{DecompositionssD}
\end{align} 
for $r=0,1$. The coefficients $\wf_j$ and $H^Q_{jkl}$ come from the non-metricity of $\nabla$ and are given in proposition \ref{DecompositionssQ}. The coefficients $\tau^{\mm, r}_j$ and $H^{\mm, r}_{jkl}$ come from the metric part of $\nabla$, denoted $\nabla^\mm$, and are given by \cite{Bap5}:
\begin{align}
H^{\mm, r}_{jkl} \; &:= \; \tfrac{1}{2} \,  \sum\nolimits_{\mathrm{cyc}(jkl)} \, g\big(\, (\nabla^\mm)^r_{V_j} V_k \, , \, V_l\, \big) \; = \; \tfrac{1}{2} \,  \sum\nolimits_{\mathrm{cyc}(jkl)} \, \langle\, \rho^{r}_{A_{V_j}^\mm} (v_k) \, , \, v_l\,\rangle     \label{MetricPartsD}   \linebr 
\tau_{j}^{\mm, r} \; &:= \;  \sum\nolimits_k \, g\big(\, T^{(\nabla^\mm)^r}(V_j , V_k) \, , \, V_k \, \big) \; = \; \divergence_g(V_j)  \: + \:  \sum\nolimits_{k} \, \langle\, \rho^{r}_{A_{V_k}^\mm} (v_k) \, , \, v_j\,\rangle   \nonumber \ ,
\end{align}
for $r=0, 1, 2$.
\end{theorem}
\begin{remark}
In \eqref{MetricPartsD}, the metric connections $(\nabla^\mm)^r$ on $TK$ are the triality rotations of $\nabla^\mm$, as in \cite{Bap5}. They are not the connections on $S^+$ of remark \ref{ClarificationThreeMetricConnections1}. So $(\nabla^\mm)^0 = \nabla^\mm$ as a connection on $TK$, and $\tau^{\mm, r}$ is the trace torsion of $(\nabla^\mm)^r$. The representations $\rho^r$ are given by \eqref{rho1} and $A_{V_j}^\mm$ is given by \eqref{EndomorphismConnection}. According to \cite{Bap5}, the connection $(\nabla^\mm)^r$ on $TK$ is determined by the representation $\rho^{r}$, whereas its spinorial lift to $S^+$ is determined by the representation $\rho^{r+1}$, with indices taken modulo 3.
\end{remark}
\begin{remark}
Expressions \eqref{DecompositionssD} show that the torsion and non-metricity of $\nabla$ feed into the same gamma-degrees of the operators $\sD_r$. In this sense, the $\sD_r$ only perceive certain combinations of torsion and non-metricity, and do not distinguish the two tensors individually. This should be compared with the complex Dirac-type operators $\sD^\CC_r$ of \eqref{DecompositionsComplexsD}, for which the torsion and non-metricity of $\nabla$ feed into different gamma-degrees.
\end{remark}

\subsection{The 3-form $H^Q$}
\label{SubsectionBeta}

The coefficients $H^Q_{ijk}$ in \eqref{ExplicitHQ3Form} define a natural 3-form $H^Q= H^Q(g, \nabla)$ on the manifold $K$ by declaring that $H^Q(V_i, V_j, V_k) := H^Q_{ijk}$ for all indices $i< j< k$. Just as the Weyl 1-form, this 3-form is entirely determined by the non-metricity of $\nabla$. The Dirac operator $\sD_2^\nabla$ perceives non-metricity only through $H^Q$ and the Weyl form, not through the full tensor $Q$. 

Although $H^Q$ only depends on $g$ and $\nabla$, its construction relies on the Okubo product and the identifications $TK \simeq S^\pm$. So $H^Q$ does not exist on general Riemannian manifolds with an affine connection. It is very much a triality-related object. The next result specifies how the different components of non-metricity contribute to $H^Q$.
\begin{proposition}
\label{PropDecompositionHQ}
For distinct $i, j, k$, the coefficients of the 3-form $H^Q$ can be written as
\begin{align}
\label{DecompositionHQ}
H^Q_{ijk}\; = \; &-\, \frac{a}{70} \, \sum\nolimits_{\mathrm{cyc}(ijk)}  \sum\nolimits_l \,  \langle \, v_i \ok [ v_j , v_k ] \, , \, v_l \, \rangle \; ( \wf - 8 \, \swf)(V_l)  \linebr 
&+\,  \frac{1}{16} \,  \sum\nolimits_{l,m, n} \,  \big\langle  \,   (v_k \ok v_l) \ok v_j  \,  , \,    (v_m \ok v_n ) \ok v_i \,  \big\rangle \; \mathring{Q}(V_m, V_l, V_n) \ ,  \nonumber 
\end{align}
where $\wf$ and $\swf$ are the two traces of the non-metricity tensor and $\mathring{Q}$ is its traceless part, as in decomposition \eqref{QDecompositionFormula}.
\end{proposition}
\begin{proof}
From expression \eqref{AlternativeExplicitHQ3Form} it is clear that the correspondence $\cQ_2 \mapsto H^Q$ is linear. So one can compute separately the contributions to $H^Q$ coming from the different terms in decomposition \eqref{ExplicitcQ} of the operator $\cQ_2$. These contributions are determined by the formulas in proposition \ref{CoefficientsForBasicEndomorphisms}. The contribution of the first term in \eqref{ExplicitcQ} vanishes due to formula \eqref{CoefficientsBasicEndomorphism1} with $z = 2 \,\swf^\sharp - 9\, \wf^\sharp$. The contribution of the second term in \eqref{ExplicitcQ} is determined by formula \eqref{CoefficientsBasicEndomorphism2} with $z =  \wf^\sharp - 8 \, \swf^\sharp$. The contribution of the third term in \eqref{ExplicitcQ}, the traceless non-metricity term, comes from the general formula \eqref{ExplicitHQ3Form} with no additional simplifications.
\end{proof}

\begin{corollary}
For every metric $g$, affine connection $\nabla$, and function $f$ on $K$,
\begin{equation}
H^Q(e^{2f} g, \nabla) \, = \, e^{2f}\, H^Q(g, \nabla) \ .
\end{equation}
In particular, when $\nabla$ is compatible with some rescaling of $g$, the 3-form $H^Q(g, \nabla)$ vanishes.
\end{corollary}
\begin{proof}
Let $g' = e^{2f} g$ denote the rescaled metric. The non-metricities of the pairs $(g', \nabla)$ and $(g, \nabla)$ are related by $Q' = \nabla g' = e^{2f} (2\, \dd f \otimes g + Q)$. The orthonormal trivializations of $TK$ associated to a basis $\{v_j \}$ of $\su(3)$, as in \eqref{DefinitionVj}, are related by $V_j' = e^{-f} V_j$. Hence it follows from definitions \eqref{WeylFormsDefinition} and \eqref{QDecompositionFormula} of $\wf$, $\swf$ and $\mathring{Q}$ that
\begin{equation}
\wf' \:= \: 2\, \dd f  + \wf \qquad \qquad  \swf' \:= \: \tfrac{1}{4}\, \dd f  + \swf  \qquad \qquad \mathring{Q}' =  e^{2f}\,  \mathring{Q} \ .
\end{equation}
Then using \eqref{DecompositionHQ} we obtain that
\[
H^{Q'} (V_i', V_j', V_k' )\: =\: H^{Q'}_{ijk} \: =  \:e^{- f}\, H^Q (V_i, V_j, V_k ) \:= \: e^{2f}\, H^Q(V_i', V_j', V_k' )  \ .  \qedhere
\]
\end{proof}

One may wonder whether the 3-forms $H^Q (g, \nabla)$ defined by affine connections have any special properties independent of $\nabla$, such as being closed or co-closed. The answer is negative, as every 3-form is the $H^Q$ of some affine connection on $(K, g)$.
\begin{proposition}
For a fixed metric $g$ on $K$, the correspondence $Q \mapsto H^Q$ between non-metricity tensors and 3-forms determined by \eqref{ExplicitHQ3Form} is surjective.
\end{proposition}
\begin{proof}
Let $\eta$ be an arbitrary 3-form on $(K, g)$. We will define a non-metricity tensor $Q^\eta$ in $\Gamma (T^\ast K  \otimes \mathrm{Sym}^2 (T^\ast K))$ such that $H^{Q^\eta} = \eta$. As usual, let $\{v_j \}$ be a $\langle , \rangle$-orthonormal basis of $\su(3)$ and let $\{V_j \}$ be the associated $g$-orthonormal frame of $TK$, as in \eqref{DefinitionVj}. Regarding Weyl spinors as maps $K \rightarrow \su (3)$, the vectors $v_j$ define constant spinors in $S^+$, which have an action of $n$-forms through Clifford multiplication. Define $Q^\eta$ by
$$
Q^\eta (V_i, V_j, V_k)\;  := \;   \tfrac{2}{5} \big\langle ( V^\flat_i \wedge \eta) \cdot v_j \, , \, v_k \big\rangle   \ .
$$
Since Clifford multiplication by real 4-forms, such as $V^\flat_i \wedge \eta$, is symmetric with respect to the spinor inner product on $S^+$, the quantities $Q_\eta (V_i, V_j, V_k)$ are symmetric in the last two indices, and hence define a proper non-metricity tensor. The corresponding operator $\cQ^\eta_2: \Gamma (S^+) \rightarrow \Gamma (S^-)$, as calculated from expression \eqref{ExplicitcQ3} and the definition of $Q^\eta$, is
\begin{align}
\cQ^\eta_2\, \psi^+ \; &= \;  -\: \tfrac{1}{2}\, \sum\nolimits_{j,k, l}  \langle v_k, \psi^+ \rangle \, \tfrac{2}{5} \big\langle ( V_j \wedge \eta) \cdot v_k \, , \, v_l \big\rangle  \:  v_j \ok v_l    \nonumber \linebr
&= \;  -\: \tfrac{1}{5}\, \sum\nolimits_{j,k}  \langle v_k, \psi^+ \rangle   \:  v_j \ok \big[ ( V_j \wedge \eta) \cdot v_k  \big]   \nonumber \linebr
&= \;  -\: \tfrac{1}{5}\, \sum\nolimits_{j,k}  \langle v_k, \psi^+ \rangle   \:  V_j \cdot  ( V_j \wedge \eta) \cdot v_k    \nonumber \linebr
&= \;   \sum\nolimits_{k}  \langle v_k, \psi^+ \rangle   \:    \eta \cdot v_k    \; = \; \eta \cdot \psi^+  \nonumber \ .
\end{align}
This calculation used formula \eqref{TraditionalCliffordMultiplication} for Clifford multiplication on $S^+$ and the general identity $\sum_j V_j \cdot  ( V_j \wedge \eta) \cdot \psi = (3-8) \eta \cdot \psi$ presented in lemma C.1 of \cite{ABK}. Now, for a 3-form, the adjoint of the operator $\eta \cdot$ taking $\Gamma (S^+) \rightarrow \Gamma (S^-)$ is also $\eta \cdot$ taking $\Gamma (S^-) \rightarrow \Gamma (S^+)$. Hence also $(\cQ^\eta_2)^\ast = \eta \cdot$ and $\sQ^\eta_2 \psi = \eta\cdot \psi$. The uniqueness of decomposition \eqref{ExplicitsQ2} then implies that $H^{Q^\eta} = \eta$.
\end{proof}

Thus, demanding special properties of the 3-form $H^Q$, such as it being closed or co-closed, is imposing genuine constraints on the affine connection $\nabla$.

\section{The complex Hermitian theory}
\label{SectionComplexTheory}

For a non-metric connection $\nabla$ on $TK$, the connections $\nabla^r$ induced on $S^+$ are not compatible with the inner product of spinors. This compatibility can be restored by complexifying the spinor bundle, extending the real inner product to a complex Hermitian one, and using the natural correspondence between $\mathrm{End}(\mathbb{R}^8)$ and  $\mathfrak{u}(\mathbb{C}^8)$. Then $\nabla$ induces three complex unitary connections $\nabla^r_{\CC}$ on $S_\CC^+$. This section carries out that construction and computes the resulting Dirac-type operators and their Hermitian adjoints.

\subsection{Okubo product and Hermitian inner product on $\mathfrak{sl}(3, \mathbb C)$}
\label{SubsectionComplexification}

Consider the complexified vector space $\su(3)_{\mathbb C} = \su(3) \otimes_{\mathbb R} \mathbb{C} = \mathfrak{sl}(3, \mathbb C)$. The Lie bracket $[ u, v]$, the anti-commutator $i \{ u, v\}_0$, and the Okubo product $u \ok v$ can be extended to operations on $\mathfrak{sl}(3, \mathbb C)$ by \emph{complex-bilinearity}. The bi-invariant inner product $\langle u, v \rangle$ on $\su(3)$ can be extended to a Hermitian inner product $\langle u, v \rangle_\CC$ on $\mathfrak{sl}(3, \mathbb C)$ by
\[
\langle u, v \rangle_\CC  \; := \;   2 \, a^2 \, {\mathrm {Tr}} (u^\dag v)  \; = \; \langle u_R, v_R \rangle + \langle u_I, v_I \rangle \; +\; i \, (\,  \langle u_R, v_I \rangle - \langle u_I, v_R \rangle\, ) \ ,
\]
where we have written $u = u_R + i u_I$, with $u_R, u_I \in \su(3)$. The Ad-invariance relation \eqref{AdInvariantOkubo} of the Okubo product still holds for matrices in $\mathfrak{sl}(3, \mathbb C)$. The orthogonality and adjunction relations in \eqref{OrthogonalityOkubo} and \eqref{AdjunctionOkubo} only hold partially. It is clear that we still have
\begin{align}
\label{HermitianAdjunctionOkubo}
\langle u \ok \psi , \chi \rangle_\CC \; &= \; \langle \psi , \chi \ok u \rangle_\CC \ , \qquad\qquad \langle \psi \ok u , \chi \rangle_\CC \; = \; \langle \psi , u \ok \chi \rangle_\CC \ , \linebr
\langle u \ok \psi , u \ok \psi \rangle_\CC\; &= \; \langle u , u \rangle \, \langle \psi , \psi \rangle_\CC
\end{align}
for every $u \in \su(3)$ and all $\psi, \chi \in \mathfrak{sl}(3,\mathbb C)$.  The Clifford-like relations \eqref{CliffordOkubo} of the Okubo product still hold if we keep $u,v \in \su(3)$ while letting $\psi \in \mathfrak{sl}(3,\mathbb C)$.

There is always a natural, one-to-one correspondence between the endomorphisms of a vector space with an inner product, on the one hand, and the skew-Hermitian endomorphisms of the complexified space equipped with the Hermitian extension of that product, on the other hand. In our case, that correspondence reads
\begin{equation}
\label{CorrepondenceRealToUnitary}
\mathrm{End}(\su(3)) \longrightarrow \mathfrak{u}\big(\mathfrak{sl}(3, \mathbb C), \langle , \rangle_\CC \big) \qquad \quad A = A^\mm + A^s\: \longmapsto\: A^\mm + i A^s \ . 
\end{equation}
Here $A^\mm$ and $A^s$ are the skew-adjoint and self-adjoint components of $A$, respectively, with respect to the real product $\langle , \rangle$ on $\su(3)$, as before.

\begin{definition}
\label{DefinitionRhoC}
For any $A = A^\mm + A^s$ in $\mathrm{End}(\su(3))$, compose \eqref{CorrepondenceRealToUnitary} with the $\mathbb C$-linear extension of the $\rho^r$ in \eqref{rho3}--\eqref{rho2} to define
$\mathbb C$-linear maps $(\rho_\CC^r)_A: \mathfrak{sl}(3,\mathbb C) \rightarrow \mathfrak{sl}(3,\mathbb C)$ by
\begin{equation}
(\rho_\CC^r)_A \; := \; \rho^r_{A^{\mm}} \; + \; i \, \rho^r_{A^{s}} \ , \qquad\ \  r = 0, 1, 2 \ .
\end{equation}
\end{definition}
Then it follows directly from \eqref{rhosimplified} that each $(\rho_\CC^r)_A$ is anti-Hermitian with respect to $\langle , \rangle_\CC$ and can be written as
\begin{align}
(\rho_\CC^r)_A \; &= \; \rho^r_{A^{\mm}} \, - \, \tfrac{i}{4}\, \mathrm{Tr}(A^s)\, \mathrm{Id}  \ \ \qquad r = 1, 2    \label{ExplicitRhoC}    \linebr
(\rho_\CC^0)_A \; &= \; A^{\mm} \, + \, i\, A^{s} \ . \nonumber
\end{align}
After these algebraic preliminaries, we proceed to define the complex unitary connections on $S^+$ induced by the non-metric connection $\nabla$ on $TK$.

\subsection{Three unitary connections on $S^+_\CC$}

The complexification of two chiral spinor bundles in \eqref{DefinitionSpinorBundles} is of course: 
\begin{align}
\label{DefinitionComplexSpinorBundles}
S_\CC^+ &:= K \times \mathfrak{sl}(3, \mathbb C)  \linebr
S_\CC^- &:= K \times \mathfrak{sl}(3, \mathbb C) \ . \nonumber
\end{align} 
Sections of $S_\CC^\pm$ can be viewed as maps $K \rightarrow \mathfrak{sl}(3, \mathbb C)$. The Hermitian inner product on the fibres of $S_\CC^\pm$ is taken to be the Ad-invariant product $\langle , \rangle_\CC$ on $\mathfrak{sl}(3, \mathbb C)$. Given a real vector $v \in \su(3)$ and Weyl spinors $\psi^\pm \in \mathfrak{sl}(3, \mathbb C)$, we can still define Clifford multiplication by \eqref{TraditionalCliffordMultiplication} and $\CC$-linearity on the spinor side. From \eqref{CliffordProperties}, we still get $v \cdot v \cdot  \psi^\pm = \ -\, g(v, v) \,  \psi^\pm$ and hence a Clifford module structure on $S_\CC= S^+_\CC \oplus S^-_\CC$.

Let $\{ v_j\}$ be an oriented basis of $\su (3)$ that is $\langle , \rangle$-orthonormal. Let $v_j^\LL$ denote the extension of $v_j$ as a left-invariant vector field on $K$. The vector fields $V_j =  \alpha (v_j^\LL)$ form a $g$-orthonormal trivialization of $TK$, as in \eqref{DefinitionVj}, and are identified with the maps $K \rightarrow \su(3)$ with constant value $v_j$. Regarding Weyl spinors as maps $K \rightarrow \mathfrak{sl}(3, \mathbb C)$, rule \eqref{TraditionalCliffordMultiplication} combined with \eqref{HermitianAdjunctionOkubo} says that
\begin{equation}
\langle V_j  \cdot \psi^+ , \psi^- \rangle_\CC \; = \; \langle v_j \ok \psi^+ , \psi^- \rangle_\CC \; = \; \langle  \psi^+ , \psi^- \ok v_j  \rangle_\CC \; =\;  -\, \langle \psi^+ ,   V_j  \cdot \psi^- \rangle_\CC \ .
\end{equation}
So the gamma matrices $\gamma_j$ representing the action $V_j \cdot$ on spinors remain anti-Hermitian for $\langle , \rangle_\CC$, as they were skew-adjoint for $\langle , \rangle$.

There are two natural ways to extend the connections $\nabla^r$ on $S^\pm$ defined in \eqref{CondensedConnections} to the complexified bundles $S_\CC^\pm$. The first is by simple $\CC$-linearity, and we denote those extensions by the same symbol $\nabla^r$. Such extended connections commute with the conjugations of complex spinors, as we will see later, so they remain real operators. The complex endomorphisms $\rho^r_\CC$ constructed above provide a second way to extend the $\nabla^r$ to $S_\CC^\pm$, which now produces genuinely complex unitary connections.
\begin{definition}
Regarding vector fields as maps $K \rightarrow \su(3)$ and complex Weyl spinors as maps $K \rightarrow \mathfrak{sl}(3, \mathbb C)$, define three complex connections $\nabla^r_\CC$  on $S_\CC^\pm$ by 
\begin{align}
\label{CondensedUnitaryConnections}
(\nabla^r_\CC)_Y \, \psi^+  \; &:= \;  \partial_Y \psi^+ \; +\;  (\rho_\CC^{r+1})_{A_Y} (\psi^+)    \linebr
(\nabla^r_\CC)_Y \, \psi^-  \; &:= \;  \partial_Y \psi^- \; +\;  (\rho_\CC^{r+2})_{A_Y} (\psi^-)     \ ,
\end{align}
where the $\rho_\CC^r$ come from \eqref{ExplicitRhoC}, the map $A_Y: K \rightarrow \mathrm{End}( \su(3))$ comes from \eqref{EndomorphismConnection}, and the indices $r=0, 1, 2$ are taken modulo 3.
\end{definition}
Since the $\mathbb C$-linear maps $(\rho_\CC^r)_{A_Y}: \mathfrak{sl}(3,\mathbb C) \rightarrow \mathfrak{sl}(3,\mathbb C)$ are anti-Hermitian with respect to $\langle, \rangle_\CC$, as observed before, the connections $\nabla^r_\CC$ are unitary on $S_\CC^\pm$. In other words, for every vector field $X$ and all complex Weyl spinors $\psi_1$ and $\psi_2$,
\begin{equation}
\label{UnitarityComplexConnections}
 \big\langle (\nabla_\CC^r)_X \psi_1\, ,\, \psi_2 \big\rangle_\CC \; + \; \big\langle \psi_1 \, , \, (\nabla_\CC^r)_X \psi_2 \big\rangle_\CC \; = \; \partial_X \langle \psi_1 , \psi_2 \rangle_\CC   \ .\end{equation}

\begin{remark}
The passage from the real connections $\nabla^r$ to the unitary connections $\nabla^r_\CC$ through the correspondence 
$A^\mm+A^s\mapsto A^\mm+iA^s$ of \eqref{CorrepondenceRealToUnitary} has a direct historical antecedent. 
For $r=0,1$, proposition \ref{PropMetricNonCompatibility} says that $\nabla^r$ is a Weyl connection on $S^+$, and the norm of a $\nabla^r$-parallel spinor along a curve $\gamma$ is rescaled by $\exp(-\int_\gamma\wf)$. In contrast, the unitary connection $\nabla^r_\CC=(\nabla^\mm)^r+i\,\wf$ multiplies the spinor by the phase $\exp(-i\int_\gamma\wf)$, while theorem \ref{TheorDecompositionsComplexsD} shows that the Weyl form enters the operators $\sD^\CC_{r}$ through $\gamma_j(\partial_{V_j}+i\,\wf_j)$, so as an electromagnetic potential with field strength $d\wf$. This is the passage from Weyl's 1918 scale theory of electromagnetism to his 1929  $\mathrm{U}(1)$-theory \cite{Weyl1918, London1927, Weyl1929, ORS}. For our $r=2$ case, the same substitution acts on the whole non-metricity $Q$, which is no longer scalar, and produces a non-abelian, $\mathfrak u(8)$-valued version of the theory.
\end{remark}

\subsection{Three complex Dirac operators on $S_\CC$}

We have established that an arbitrary affine connection $\nabla$ on $(TK, g)$ determines three unitary connections $\nabla_\CC^r$ on the complexified chiral spinor bundles $S_\CC^\pm$. 
As usual, after contraction through Clifford multiplication, these connections determine three linear, first-order differential operators: 
\begin{equation}
\label{DefinitionComplexDr}
\cD^\CC_r: \Gamma(S_\CC^+) \rightarrow \Gamma(S_\CC^-) \qquad \qquad  \cD^\CC_r \, \psi^+ \: := \: \sum\nolimits_j V_j \cdot (\nabla_\CC^r)_{V_j} \psi^+ \ ,
\end{equation}
where $\{ V_j\}$ denotes any $g$-orthonormal trivialization of $TK$. The three operators share the same principal symbol, given by Clifford multiplication, hence all three are elliptic. Through self-adjoint completion, we can use them to define Dirac-type operators on the full spinor bundle $S_\CC$ by
\[
\sD^\CC_r \; := \; \begin{bmatrix} 0 & (\cD^\CC_r)^\dag \\ \cD^\CC_r & 0 \end{bmatrix}   .
\]
The analog of proposition \ref{PropDecompositionsDr} and theorem \ref{TheorDecompositionssD} in the complex Hermitian case is then:
\begin{proposition}
\label{PropDecompositionsComplexDr}
The Dirac-type operators $\cD^\CC_r$ can be decomposed as
\begin{align}
\label{DecompositionsComplexDr}
\cD^\CC_r \,\psi^+ \; = \; (\cD_r^{\mm}\: + \:  i\,  {\mathcal Q}_r) \, \psi^+    \qquad \qquad  
(\cD^\CC_r)^\dag \, \psi^- \; = \;  \big[ (\cD_r^{\mm})^\dag \: - \: i\,  {\mathcal Q}_r^\ast \big]\, \psi^-  \ ,
\end{align}
where $\cD_r^{\mm}$ is the Dirac operator of the metric connection $(\nabla^\mm)^r$, and the real algebraic operators $\cQ_r: \Gamma(S_\CC^+) \rightarrow \Gamma(S_\CC^-)$ act by $
\CC$-linear extension of their expressions \eqref{ExplicitcQ} and \eqref{ExplicitcQConj} in the real case. Hence the self-adjoint operator $\sD^\CC_r$ can be decomposed as 
\begin{equation}
\label{TwoPartsComplexDr}
\sD^\CC_r \; = \; \sD_r^\mm  \; +  \; i\, \sQ_r \, \Gamma_S \ ,
\end{equation}
where $\Gamma_S$ is the chiral operator and the $\sQ_r$ are given by the $\CC$-linear extension of \eqref{ExplicitsQ}.
\end{proposition}
\begin{theorem}
\label{TheorDecompositionsComplexsD}
The three self-adjoint Dirac-type operators on the complex spinor bundle $S_\CC$ induced by the affine connection $\nabla$ on $TK$ can be written as
\begin{align}
\sD^\CC_r \psi \: &= \: \sum_j  \gamma_j \, \big( \partial_{V_j}  \, +  \, \tfrac{1}{2}\, (\divergence_g V_j) \, +  \, i \wf_j \,  \big)\psi \: + \: \sum_{j < k < l}   H^{\mm, r}_{jkl}  \, \gamma_{j} \gamma_{k} \gamma_{l}\,  \psi \: - \: \tfrac{1}{2}\,  \sum_{j}  \, \tau^{\mm, r}_j   \, \gamma_j \, \Gamma_S \, \psi   \nonumber \linebr
\sD^\CC_2 \psi \: &= \:  \sum_j  \gamma_j \, \big( \partial_{V_j}  \, +  \, \tfrac{1}{2}\, (\divergence_g V_j)\,  -  \, \tfrac{i}{2}\, \wf_j \,  \big)\psi \: +\: \sum_{j < k < l}   H^{\mm, 2}_{jkl}  \, \gamma_{j} \gamma_{k} \gamma_{l}\,  \psi  \nonumber \\  
&\quad \ +\: \sum_{j < k < l} i\,  H^Q_{jkl} \, \gamma_{j} \gamma_{k} \gamma_{l}\, \Gamma_S \,   \psi  \: - \: \tfrac{1}{2}\, \sum_{j} \,  \tau^{\mm, 2}_j   \, \gamma_j \, \Gamma_S \, \psi  \ .   \label{DecompositionsComplexsD}
\end{align} 
for $r=0,1$. The real coefficients $\wf_j$ and $H^Q_{jkl}$ come from the non-metricity of $\nabla$ and are given in proposition \ref{DecompositionssQ}. The real coefficients $\tau^{\mm, r}_j$ and $H^{\mm, r}_{jkl}$ come from the metric part of $\nabla$ and are given in theorem \ref{TheorDecompositionssD}.
\end{theorem}
So $\sD^\CC_2$ has terms with products of all odd numbers of distinct gamma matrices. The operators $\sD^\CC_0$ and $\sD^\CC_1$, in contrast, do not have terms of degree five. Observe also how the torsion and non-metricity of $\nabla$ contribute to the complex operators $\sD^\CC_r$ in different gamma matrix-degrees. In the case of the real operators $\sD_r$ given in \eqref{DecompositionssD}, torsion and non-metricity both contribute in the same degrees, namely three and seven.

\section{The Dirac operators under spinor conjugations}
\label{SectionSpinorConjugations}

\subsection{Spinor conjugations on $S_\CC^\pm$}

Since $K = \SU(3)$ is Riemannian of dimension $8$, the complex spinor bundle $S_\CC$ has two conjugate-linear automorphisms, denoted $j_\pm$. For $\sigma= \pm$, they satisfy  \cite[sec. 4]{Bap4}
\begin{align}
\label{CPConjugationsSU3}
j_\sigma \, j_\sigma \, &= \, 1 \ , &
j_\sigma (V \cdot \psi) \, &= \, \sigma \, V \cdot j_\sigma(\psi) \ , \\
j_\sigma \, \Gamma_S \, &= \, \Gamma_S \, j_\sigma \ , &
j_- \, &= \, \zeta \, \Gamma_S \, j_+ \ , \nonumber
\end{align}
for some phase $\zeta$. So both $j_\pm$ are real structures that preserve the chiral bundles $S^\pm_\CC$.
Here $\Gamma_S$ is the chiral operator satisfying $\Gamma_S \psi^\pm = \pm \psi^\pm$. We choose the orientation of $K$ so that $\Gamma_S = \gamma_1 \cdots \gamma_8$  in an oriented orthonormal frame, as in \cite{Bap4}. This is the opposite of the orientation determined by the Gell-Mann ordering of the basis $\{v_j\}$ in \cite{Bap5}.

\begin{lemma}
\label{LemmaConjugationsOkuboModel}
Under the identification of $S_\CC^\pm$ with $K \times \mathfrak{sl}(3,\CC)$ provided in \eqref{DefinitionComplexSpinorBundles}, the conjugations $j_\pm$ can be chosen to operate on matrices $\psi^\pm \in \mathfrak{sl}(3,\CC)$ as
\begin{equation}
j_+ \psi^\pm \, = \,  - (\psi^\pm )^\dag   \qquad \qquad j_-  \psi^\pm \, = \,   \mp (\psi^\pm )^\dag \ ,   \label{ExplicitSpinorConjugations}
\end{equation}
up to phases that we fix to be 1. In particular, the real chiral bundles $S^\pm \subset S^\pm_\CC$ corresponding to matrices $\su(3) \subset \mathfrak{sl}(3,\CC)$ are fixed by $j_+$.
\end{lemma}
\begin{proof}
The transformations $j_\pm$ defined by \eqref{ExplicitSpinorConjugations} are conjugate-linear automorphisms of $S_\CC^\pm$ that square to the identity. Using formula \eqref{TraditionalCliffordMultiplication} for Clifford multiplication and definition \eqref{DefinitionOkuboProduct} of the Okubo product, one verifies that $j_\pm (V \cdot \psi^\pm) = \pm V \cdot ( j_\pm \,\psi^\pm)$. For example, for the vector fields $\{V_j\}$ in the trivialization \eqref{DefinitionVj}, we explicitly calculate
\begin{align}
j_\pm (V_j \cdot \psi^+) \: &= \: \mp ( v_j \ok \psi^+)^\dag \: =\: \pm v_j^\dag \ok (\psi^+)^\dag   \nonumber \linebr
&= \: \mp v_j \ok (\psi^+)^\dag \: = \: \pm v_j \ok ( j_\pm \,\psi^+)  \: =\:  \pm V_j \cdot ( j_\pm \,\psi^+)  \nonumber \ .
\end{align}
The Levi-Civita connection of $g$ lifts to a real connection on $S$ given by $\nabla^g_X \psi = \partial_X \psi + \tfrac{1}{2} \sum_{k<l} g(\nabla^g_X V_k, V_l)\,  V_k \cdot V_l \cdot \psi$. So the previous commutation relation with Clifford multiplication clearly implies that $j_\pm (\nabla^g_X \psi ) = \nabla^g_X (j_\pm \psi)$. Thus, proposition 4.1 in \cite{Bap4} implies that the transformations \eqref{ExplicitSpinorConjugations} are the spinor conjugations on $S_\CC^\pm$, up to a constant phase.
\end{proof}

Now extend the connections $\nabla^r$ of \eqref{CondensedConnections} and the Dirac operators $\sD_r$ of \eqref{TwoPartssD} from the bundle $S^\pm$ to the complexification $S^\pm_\CC$ by $\CC$-linearity. Denote these extensions by the same symbols. Then we have:
\begin{lemma}
\label{LemmaConjugationRealConnectionsDirac}
For every affine connection $\nabla$ on $TK$, the connections and real Dirac operators induced on $S_\CC$ satisfy 
\[
 j_\sigma (\nabla^r_X \psi) \; = \; \nabla^r_X  ( j_\sigma \psi )  \qquad \qquad j_\sigma ( \sD_r\,\psi) \; = \; \sigma \; \sD_r ( j_\sigma \psi )\ ,
\]
for every $\sigma = \pm 1$ and every $r = 0, 1, 2$. 
\end{lemma}
\begin{proof}
The real connections $\nabla^r$ of \eqref{CondensedConnections} have the form $\nabla^r_X = \partial_X + \rho^{r+1}_{A_X}$. Regarding chiral spinors as maps $K \rightarrow \mathfrak{sl}(3,\CC)$, it is clear that the directional derivatives $\partial_X$ commute with the conjugations \eqref{ExplicitSpinorConjugations}. Take a basis $\{\psi^\pm_l \}$ of $\su(3)$, which is also a complex basis of $\mathfrak{sl}(3,\CC)$. The matrix elements of the endomorphisms $\rho^{r+1}_{A_X}$ in this basis are real, so  
\[
j_\sigma \circ \rho^{r+1}_{A_X} (\psi^\pm_l)\,  = \, \sum\nolimits_k \, [\rho^{r+1}_{A_X}]^k_l \,  j_\sigma (\psi^\pm_k) \,  = \, \pm \sum\nolimits_k  \, [\rho^{r+1}_{A_X}]^k_l \,  \psi^\pm_k \,= \, \pm \rho^{r+1}_{A_X} (\psi^\pm_l) \,= \, \rho^{r+1}_{A_X}  \circ j_\sigma (\psi^\pm_l) \ .
\]
This is true for all basis elements, and both $j_\sigma \circ \rho^{r+1}_{A_X}$ and $\rho^{r+1}_{A_X}  \circ j_\sigma$ are conjugate-linear. So they coincide as endomorphisms of $ \mathfrak{sl}(3,\CC)$, and hence $j_\sigma \circ \nabla^r_X  =  \nabla^r_X \circ j_\sigma$. For the second identity, theorem \ref{TheorDecompositionssD} says that the Dirac operator $\sD_r$ can be written as a combination with real coefficients of products of odd numbers of distinct gamma matrices. So the property $j_\pm (V \cdot \psi^\pm) = \pm V \cdot ( j_\pm \,\psi^\pm)$, established above, implies that $j_\sigma \circ \sD_r  = \sigma  \sD_r \circ j_\sigma$.
\end{proof}

\subsection{The dual connection on $TK$}

On a Riemannian manifold $(K,g)$, every affine connection $\nabla$ on $TK$ has a $g$-dual connection $\nabla^\ast$ in the sense of information geometry \cite{AmariNagaoka}. It is defined by 
\[
\partial_X \, g(Y, Z) \; = \; g(\nabla_X Y, Z) \: + \: g(Y, \nabla^\ast_X Z)
\]
for all vector fields $X, Y, Z$ on $K$. Decomposing $\nabla$ as in \eqref{MetricDecompositionConnection}, its $g$-dual is just
\[
\nabla^\ast_X Y \, = \, \nabla^\mm_X Y \, + \, \frac{1}{2}\, \sum\nolimits_k Q(X, Y, V_k)\, V_k \ .
\]
So $\nabla$ and $\nabla^\ast$ only differ by the sign of non-metricity. Hence $\nabla =\nabla^\ast$ if and only if $\nabla$ is metric. Using \eqref{RelationTorsionNonMetricity}, we also get that the torsions satisfy $T^{\nabla} + T^{\nabla^\ast} = 2\, T^{\nabla^\mm}$.

\begin{proposition}
\label{PropSpinorConnectionDuality}
The induced connections $\nabla^r$ and $(\nabla^\ast)^r$ on $S^\pm$ satisfy
\begin{equation}
\label{SpinorConnectionDuality}
 \langle \nabla^r_X \psi_1 , \psi_2 \rangle \; + \; \langle \psi_1 , (\nabla^\ast)^r_X \psi_2 \rangle \; = \; \partial_X \langle \psi_1 , \psi_2 \rangle \ 
\end{equation}
for all vector fields $X$ and all spinors $\psi_1, \psi_2 \in \Gamma(S^\pm)$. 
\end{proposition}
Thus, the $g$-dual connection $\nabla^\ast$ on $TK$ induces connections on $S^\pm$ that are $\langle,  \rangle$-dual to the three connections $\nabla^r$ induced by $\nabla$. It also follows directly from decomposition \eqref{TwoPartssD} of the real Dirac operators $\sD_r$ that, for $r=0, 1, 2$,
\begin{equation}
\sD_r^\nabla\, + \, \sD_r^{\nabla^\ast} \; = \; 2\, \sD_r^{\nabla^\mm} \ .
\end{equation}

\subsection{Conjugating the complex Dirac operators on $S_\CC$}

\begin{proposition}
\label{PropConjugationDuality}
For every affine connection $\nabla$ on $(TK, g)$, the complex connections and Dirac operators induced by $\nabla$ and $\nabla^\ast$ on $S_\CC$ satisfy
\begin{align}
j_\sigma \circ (\nabla^r_\CC)_X \; &= \; \big((\nabla^\ast)^r_\CC\big)_X \circ j_\sigma  \label{CommutationConjugationConnection}  \linebr
j_\sigma \circ (\sD^\CC_r)^\nabla \; &= \; \sigma \; (\sD^\CC_r)^{\nabla^\ast} \circ j_\sigma   \label{CommutationConjugationDirac} 
\end{align}
for $\sigma = \pm$ and every vector field $X$. In particular, the self-adjoint operators $(\sD^\CC_r)^\nabla$ and $(\sD^\CC_r)^{\nabla^\ast}$ are isospectral, including multiplicities.
\end{proposition}
\begin{proof}
Consider definition \eqref{CondensedUnitaryConnections} of the complex connections $\nabla^r_\CC$. Regarding chiral spinors as maps $K \rightarrow \mathfrak{sl}(3,\CC)$, it is clear that the directional derivatives $\partial_X$ commute with the conjugations \eqref{ExplicitSpinorConjugations}. Moreover, the complex endomorphisms that define the connections split as $(\rho_\CC^{r+1})_{A_X}  := \rho^{r+1}_{A_X^{\mm}}  +  i \, \rho^{r+1}_{A_X^{s}}$, as in definition \ref{DefinitionRhoC}, and the two transformations $\rho^{r+1}_{A_X^{\mm}}$ and $\rho^{r+1}_{A_X^{s}}$ have real matrix elements in a basis $\{ v_j\}$ of $\su(3) \subset \mathfrak{sl}(3,\CC)$. Thus, just as in the proof of lemma \ref{LemmaConjugationRealConnectionsDirac}, it follows that both $\rho^{r+1}_{A_X^{\mm}}$ and $\rho^{r+1}_{A_X^{s}}$ commute with $j_\sigma$. But $j_\sigma$ is conjugate-linear, so 
\[
j_\sigma \circ (\rho^{r+1}_\CC)_{A_X}  \; = \;  (\rho^{r+1}_{A_X^\mm} - i\, \rho^{r+1}_{A_X^s}) \circ j_\sigma   \; = \;  (\rho^{r+1}_{A_X^\mm} + i\, \rho^{r+1}_{- A_X^s}) \circ j_\sigma  \ ,
\]
and $A_X^\mm - A_X^s$ is the map \eqref{EndomorphismConnection} induced by the connection $\nabla^\ast$. This proves the first identity.

The second identity can be read from theorem \ref{TheorDecompositionsComplexsD}. It says that $\sD^\CC_r$ can be written as a combination of products of odd numbers of distinct gamma matrices. The coefficients of these combinations are real for the terms induced by the metric part $\nabla^\mm$, and are purely imaginary for the terms linear in $\wf$ and $H^Q$, which come from non-metricity. So complex conjugation of those coefficients is equivalent to changing the sign of non-metricity, i.e. it is equivalent to passing from $\nabla$ to $\nabla^\ast$. The overall sign $\sigma$ on the right-hand side of \eqref{CommutationConjugationDirac} comes from the rule $j_\pm (V \cdot \psi^\pm) = \pm V \cdot ( j_\pm \,\psi^\pm)$, established earlier, and the fact that the number of gamma matrices is odd.

The last assertion in the proposition follows from \eqref{CommutationConjugationDirac} for $\sigma = +$. Since $(\sD^\CC_r)^\nabla$ is formally self-adjoint, it has real eigenvalues. Thus, if $\psi_\lambda$ is an eigenspinor of $(\sD^\CC_r)^\nabla$, from \eqref{CommutationConjugationDirac} we get that $j_+ ( \psi_\lambda)$ is an eigenspinor $(\sD^\CC_r)^{\nabla^\ast}$ with the same eigenvalue. But $j_+$ is invertible, since its square is the identity, hence the two operators are isospectral. 
\end{proof}

Thus, for a general non-metric connection $\nabla$, the spinor conjugations $j_\sigma$ no longer commute or anticommute with $(\sD^\CC_r)^\nabla$. Instead, they intertwine $(\sD^\CC_r)^\nabla$ with the corresponding operator of the dual connection $\nabla^\ast$. In the case of metric connections we have $\nabla^\ast = \nabla$, so we do recover a clean commutation relation. Note, however, that this simplification is not exclusively for metric connections. There are certain non-metric connections such that $(\sD^\CC_r)^\nabla = (\sD^\CC_r)^{\nabla^\ast}$ as operators on $S_\CC$, even though $\nabla \neq \nabla^\ast$. In fact, from decomposition \eqref{TwoPartsComplexDr} we have  
\begin{equation}
(\sD^\CC_r)^\nabla \, =\; \sD^\mm_r \: + \: i\, \sQ_r^\nabla\, \Gamma_S \qquad \qquad  (\sD^\CC_r)^{\nabla^\ast} \, = \; \sD^\mm_r \: - \: i \, \sQ_r^{\nabla}\,  \Gamma_S \ ,
\end{equation}
since $\nabla^\mm = (\nabla^\ast)^\mm$ while $Q_r^{\nabla} = - Q_r^{\nabla^\ast}$. Hence $(\sD^\CC_r)^\nabla = (\sD^\CC_r)^{\nabla^\ast}$  if and only if $\sQ_r = 0$. But products of distinct gamma matrices are linearly independent, so from proposition \ref{DecompositionssQ} we get that $\sQ_r$ vanishes exactly when the Weyl form $\wf$ vanishes, in the cases $r = 0, 1$; and when both $\wf$ and the 3-form $H^Q$ vanish, in the case $r = 2$. So we get:
\begin{corollary}
The complex self-adjoint Dirac operators induced by an affine connection $\nabla$ on $TK$ are real operators on $S_\CC$, in the sense that
\begin{equation}
(\sD^\CC_r)^\nabla \; = \; (\sD^\CC_r)^{\nabla^\ast}  \; = \; j_+ \circ (\sD^\CC_r)^\nabla  \circ (j_+)^{-1} \ ,
\end{equation}
if and only if the Weyl form $\wf$ vanishes, for $r = 0, 1$; and if and only if both $\wf$ and the 3-form $H^Q$ vanish, for $r = 2$. In this case $j_- \circ (\sD^\CC_r)^\nabla  \circ (j_-)^{-1} = - (\sD^\CC_r)^\nabla$, so the same operators are purely imaginary with respect to the conjugation $j_-$ on $S$.
\end{corollary}

\section{Bi-invariant non-metric connections}
\label{SectionBiInvariantConnections}

In this section and the next we study the simplest non-trivial case of the constructions in this paper: the metric on $K$ is bi-invariant and the affine connection $\nabla$ on $TK$ is also bi-invariant. We will see that the six Dirac-type operators $\sD_r$ and $\sD^\CC_r$ then all belong to a single family of operators $\sD^{p, q}$ parametrized by two real numbers $p$ and $q$. In section \ref{SubsectionSpectraBiInvariant} the spectrum of $\sD^{p, q}$ is computed exactly, using only Casimir eigenvalues.

Throughout these two sections $g = \langle\, , \rangle$. So the automorphism $\alpha$ of \eqref{DefinitionAlpha} is the identity and the $g$-orthonormal trivialization \eqref{DefinitionVj} is $V_j = v_j^\LL$, where $\{v_j\}$ is a $\langle , \rangle$-orthonormal basis of $\su(3)$. As usual, vector fields and Weyl spinors are regarded as maps $K \rightarrow \su(3)$, and complex Weyl spinors as maps $K \rightarrow \mathfrak{sl}(3, \CC)$.

\subsection{Bi-invariant connections and Dirac operators}
\label{SubsectionBiInvariantConnections}

Define a two-parameter family of bi-invariant connections on $TK$ by the rule
\begin{equation}
\label{DefinitionFamilyBiinvariantConnections}
\nabla^{s,t}_{u^\LL} \, v^\LL \ :=\  \big( s[u, v]  \; + \; t \, i\{ u, v\}_0  \big)^\LL  \ ,
\end{equation}
where $s, t \in \mathbb{R}$ \cite{Laquer}. Since left-invariant vector fields trivialize $TK$, the action of the connection on arbitrary vector fields is fully determined by this formula. The metric part of $\nabla^{s,t}$, as in \eqref{MetricDecompositionConnection}, is the Cartan-Schouten connection determined by $(\nabla^{s, t})^\mm_{u^\LL} \,  v^\LL = s\, [u, v]^\LL$. The torsion and non-metricity $\nabla^{s,t}$ are determined by 
\begin{equation}
\label{TorsionNonMetricityBiInvariant}
T(u^\LL, v^\LL) = (2s - 1)\, [u, v]^\LL \qquad \qquad Q (w^\LL, u^\LL, v^\LL)\; = \; -\,  2\, t\, \langle i\{u , v \}_0 , w \rangle \ .
\end{equation}
So $\nabla^{s,t}$ is torsion-free if and only if $s = \frac{1}{2}$.  The dual connection in the sense of information geometry has the opposite sign of non-metricity, as discussed in section \ref{SectionSpinorConjugations}, hence $(\nabla^{s,t})^\ast = \nabla^{s,-t}$. The non-metricity tensor can also be written in terms of Okubo products as 
\begin{equation}
\label{NonMetricityBiInvariant2}
Q (w^\LL, u^\LL, v^\LL) = - \frac{t}{\sqrt{3} a} \langle u \ok v + v \ok u , \, w \rangle \ ,
\end{equation}
which is clearly symmetric in $u, v$. The adjunction relations \eqref{AdjunctionOkubo} then imply that $Q$ is also symmetric in $v, w$, and hence it is totally symmetric. Its two traces therefore coincide, and are proportional to $\langle \sum_j v_j \ok v_j , w \rangle $, which vanishes by identity \eqref{OkuboIdentity1}. So both traces of $Q$ vanish, that is $\wf = \swf = 0$, and $Q = \mathring{Q}$ in decomposition \eqref{QDecompositionFormula}. Since $Q$ is totally symmetric, \eqref{RelationTorsionNonMetricity} says that the torsions of $\nabla^{s, t}$ and $(\nabla^{s, t})^\mm$ coincide. The trace of torsion $\tau$ vanishes because $[v_j, v_j] = 0$ in \eqref{TorsionNonMetricityBiInvariant}.

Now we will describe the three real and the three  complex self-adjoint Dirac operators induced by the connection $\nabla^{s,t}$, as given in \eqref{DecompositionssD} and \eqref{DecompositionsComplexsD}. 
 Let $H_0$ denote the bi-invariant Cartan 3-form on $K$ determined by 
\[
H_0 (u^\LL, v^\LL, w^\LL) \; := \;   \langle\, [u, v]  , w\, \rangle \ ,
\]
for $u, v, w \in \su(3)$. As usual, the Clifford action of a $k$-form $F$ on spinors is defined by 
\[
F \cdot \psi \ := \ \sum_{j_1 < \cdots < j_k} \, F(V_{j_1}, \ldots, V_{j_k} ) \: \gamma_{j_1} \cdots \gamma_{j_k} \: \psi  \ ,
\]
where $\{  V_j \}$ is a $g$-orthonormal trivialization of $TK$. In our case, we can take $V_j = v_j^\LL$, where $\{  v_j \}$ is a $\langle, \rangle$-orthonormal basis of $\su (3)$. Then we have:
\begin{lemma}
\label{ActionCartan3FormSpinors}
The Cartan 3-form $H_0$ acts on spinors by the two equivalent formulas: 
\begin{equation}
H_0 \cdot  \psi  \: = \: \sum_{j < k < l}  \langle\, [v_j, v_k]  , v_l\, \rangle  \: \gamma_j  \gamma_k  \gamma_l \, \psi  \qquad \qquad H_0 \cdot   \begin{bmatrix} \psi^+ \\ \psi^- \end{bmatrix} \: = \: -\, \frac{2}{a}  \, \begin{bmatrix} \psi^- \\ \psi^+ \end{bmatrix} \ .  \label{ExpressionActionCartan3FormSpinors}
\end{equation}
\end{lemma}
The ludicrous simplification provided by the second identity is proved in appendix \ref{AppendixBiInvariantConnections}. The reason we present this calculation is that all the self-adjoint Dirac operators associated to the connection $\nabla^{s,t}$ belong to the following family.
\begin{definition}
For parameters $p,q \in \mathbb{R}$, define the self-adjoint Dirac operator
\begin{equation}
\label{DefinitionFamilyBiinvariantDiracOperators}
\sD^{p, q} \, \psi  \ := \  \sum\nolimits _j \gamma_j \,  \partial_{v_j^\LL} \psi  \: + \: p \, H_0 \cdot  \psi \: + \: i\, q \, H_0 \cdot \Gamma_S\, \psi \ .
\end{equation}
\end{definition}
\begin{proposition}
\label{PropInducedBiinvariantDiracOperators}
The three real and the three complex self-adjoint Dirac operators induced by the connection $\nabla^{s,t}$, as given in \eqref{DecompositionssD} and \eqref{DecompositionsComplexsD}, simplify to
\begin{align}
\sD_0 \: &= \: \sD_1 \: = \:  \sD^{p, 0}   &  \sD_2 \: &= \: \sD^{p +q  , \, 0}     \label{InducedBiinvariantDiracOperators}  \linebr
\sD_0^\CC \; &= \: \sD_1^\CC \: = \:  \sD^{p, 0}  & \sD_2^\CC \: &= \: \sD^{p, q}  \nonumber
\end{align}
for the parameter values $(p,q) = \big(\frac{3}{2}\, s \, , \, - \frac{5}{2 \sqrt{3}}\, t \big)$ in formula \eqref{DefinitionFamilyBiinvariantDiracOperators}.
\end{proposition}
This proposition is proved in appendix \ref{AppendixBiInvariantConnections}.

\subsection{Peter-Weyl decompositions of the space of spinors}
\label{SubsectionPeterWeyl}

Regard complex Weyl spinors as maps $\psi: K \rightarrow \mathfrak{sl}(3, \CC)$. They have standard left actions of the group $\SU(3)$ by left and right translations, $(\ell_h \psi)(x) = \psi(h^{-1} x)$ and $(r_h \psi)(x) = \psi(xh)$. The two actions commute. The Peter-Weyl theorem gives a Hilbert space decomposition \cite{BD}
\begin{equation}
\label{PeterWeylMaps}
L^2 (K,  \mathfrak{sl}(3, \CC)) \ \simeq \ \widehat{\bigoplus}_\pi \ V^\ast_\pi \otimes  V_\pi \otimes \mathfrak{sl}(3, \CC)  \ .
\end{equation}
Here $\pi$ ranges over all irreducible representations $V_\pi$ of $\SU(3)$. A vector $\xi \otimes \eta \otimes v$ in the summand $V^\ast_\pi \otimes V_\pi \otimes \mathfrak{sl}(3, \CC) $ is identified with the map $x \mapsto \xi [ \pi(x) \eta]\, v$. Since the flow of left-invariant vector fields are right translations on the group, and vice-versa, the directional derivatives act as $\partial_{u^\LL} ( \xi [ \pi(x) \eta] ) =  \xi[ \pi(x)\, \pi(u)\, \eta]$ and $\partial_{u^\RR} ( \xi [ \pi(x) \eta] ) =  \xi[ \pi(u)\, \pi(x)\, \eta]$ for any $u \in \su(3)$. Under the identifications in \eqref{PeterWeylMaps}, this is equivalent to
\begin{equation}
\label{DirectionalDerivativesPeterWeyl}
 \partial_{u^\LL} ( \xi \otimes \eta ) =  \xi \otimes (\pi(u)\, \eta) \qquad \qquad \ \ \partial_{u^\RR} ( \xi \otimes \eta ) = -\, (\pi^\ast(u)\, \xi) \otimes \eta  \ ,
\end{equation}
where $\pi^\ast$ is the representation dual to $\pi$. According to \cite[cor.~7.4]{Bap5}, when we regard complex Weyl spinors as maps $\psi: K \rightarrow \mathfrak{sl}(3, \CC)$, the Kosmann-Lichnerowicz derivatives \cite{Kosmann, Lich} along left- and right-invariant Killing vector fields act by
\begin{equation}
\label{KLDerivativesInvariant}
\cL_{u^\LL} \psi^\pm \; = \; \partial_{u^\LL} \psi^\pm \: + \: [u , \psi^\pm]  \qquad \qquad  \ \ \cL_{u^\RR} \psi^\pm \; = \; \partial_{u^\RR} \psi^\pm \ .
\end{equation}
Thus, under the identifications in \eqref{PeterWeylMaps}, they act as 
\begin{align}
\label{KLDerivativesInvariantPeterWeyl}
\cL_{u^\LL} (\xi \otimes \eta \otimes v) \; &= \; \xi \otimes (\pi(u)\, \eta) \otimes v \: + \: \xi \otimes \eta \otimes [u , v]  \qquad \qquad  \nonumber \linebr 
\cL_{u^\RR} (\xi \otimes \eta \otimes v) \; &= \; - \, (\pi^\ast(u)\, \xi) \otimes \eta \otimes v \ .
\end{align}
The action of $\cL_{u^\LL}$ on each Peter-Weyl summand integrates to the group action $1\otimes \pi \otimes \mathrm{Ad}_\CC$ of  $\SU(3)$ on that summand. The combined actions of $\cL_{u^\LL}$ and $\cL_{u^\RR}$ integrate to the action $(g', g) \mapsto \pi^\ast_{g'} \otimes \pi_g \otimes \mathrm{(Ad}_\CC)_g$ of the group $ \SU(3) \times \SU(3)$ on that same summand.

Decomposing each $\pi \otimes \mathrm{Ad}_\CC$ into a sum of $\SU(3)$-irreducibles $W_{\pi, \mu}$ with multiplicity $m_{\pi, \mu}$, we define the $\mu$-isotypic components
\begin{equation}
\label{DefinitionEpimu}
E^\pm_{\pi, \mu} \; := \; \bigoplus\nolimits_{1}^{m_{\pi, \mu}} \ V^\ast_\pi \otimes W_{\pi, \mu} \; \subset \; L^2 (K, S^\pm_\CC) \qquad \qquad E_{\pi,\mu} \; := \; E^+_{\pi,\mu} \oplus E^-_{\pi,\mu} \ .
\end{equation}
So the action $1\otimes \pi \otimes \mathrm{Ad}_\CC$ of the group $\SU(3)$ on each space $E^\pm_{\pi, \mu}$ of Weyl spinors is a sum of $(\dim \pi) \cdot m_{\pi, \mu}$ copies of the same finite-dimensional irreducible $W_{\pi, \mu}$. We also have:
\begin{equation}
\label{PeterWeylMaps2}
L^2 (K,  S^\pm_\CC) \ \simeq\ \widehat{\bigoplus}_{\pi, \mu} \ E^\pm_{\pi, \mu}  \qquad  \ \ \qquad  L^2 (K,  S_\CC) \ \simeq\ \widehat{\bigoplus}_{\pi, \mu} \ E_{\pi, \mu} \ .
\end{equation}
Now consider the operators on spinors 
\begin{equation}
\Delta_\partial \, \psi \ :=\  -\, \sum\nolimits_j \, \partial_{v^\LL_j}  \partial_{v^\LL_j}\, \psi   \qquad \ \ \qquad  \Delta_{\cL} \, \psi \ :=\  -\, \sum\nolimits_j \, \cL_{v^\LL_j} \cL_{v^\LL_j} \, \psi \ .   \label{Laplacians}
\end{equation}
Since the action of $\cL_{u^\LL}$ on spinors is the infinitesimal version of the group action $1\otimes \pi \otimes \mathrm{Ad}_\CC$, it is clear that $\Delta_{\cL}$ acts on each subspace $W_{\pi, \mu}$ through $- \sum_j \mu (v_j) \, \mu (v_j)$, the Casimir of the $\mu$-representation. Defining the normalized Casimir scalar 
\[
(\mathrm{Cas}_\mu) \: \mathrm{Id} \: :=\:  - a^2\, \sum\nolimits_j \mu (v_j) \, \mu (v_j)  \ ,
\]
we have that $\Delta_{\cL}$ acts on each  $W_{\pi, \mu}$, and hence on their sum $E^\pm_{\pi, \mu}$, through multiplication by $\frac{1}{a^2} \mathrm{Cas}_\mu \in \mathbb{R}$.
Similarly, since each $E^\pm_{\pi, \mu}$ is inside the space $V^\ast_\pi \otimes  V_\pi \otimes \mathfrak{sl}(3, \CC)$ where $ \partial_{v^\LL_j}$ acts by \eqref{DirectionalDerivativesPeterWeyl}, it is clear that $\Delta_{\partial}$ acts on each $E^\pm_{\pi, \mu}$ through scalar multiplication by the Casimir of the $\pi$-representation, $\frac{1}{a^2} \mathrm{Cas}_\pi$. Thus:
\begin{lemma}
\label{ActionLaplaciansEPiMu}
The operators $\Delta_\partial$ and $\Delta_{\cL}$ preserve the spaces of Weyl spinors $E^\pm_{\pi, \mu}$, where they act through scalar multiplication by $\frac{1}{a^2} \mathrm{Cas}_\pi$ and $\frac{1}{a^2} \mathrm{Cas}_\mu$, respectively. For the irreducible representation $\pi = V_{(k,l)}$ with highest weight $(k, l)$, the complex dimension of $V_{(k,l)}$ and the value of the normalized Casimir are given by the standard formulas
\begin{equation}
\label{CasimirSU3}
\mathrm{Cas}_{(k,l)} \; = \; \tfrac{1}{3}\, ( k^2 + l^2 + k l + 3k + 3l ) \qquad \quad \dim V_{(k,l)} \; = \; \tfrac{1}{2}\, (k+1)(l+1)(k+l+2) \ .
\end{equation}
\end{lemma}
\begin{proof}
The Casimir is proportional to the integer $k^2 + l^2 + kl + 3k + 3l$ with a constant of proportionality independent of the representation \cite[lemma~5.3]{LaiTeh}. So that constant can be extracted by calculating in the adjoint representation. From \cite[eq.~(A.7)]{Bap5}, we know that $\sum_j [v_j, [ v_j , u]] = - \frac{3}{a^2}\, u$ with our normalizations. Hence $\mathrm{Cas}_{\mathrm{ad}} = \mathrm{Cas}_{(1,1)} = 3 = \frac{1}{3} \, 9$, and the constant is $\frac{1}{3}$. The dimension of $V_{(k,l)}$ is stated in \cite[eq.~(15)]{LaiTeh}, for example. 
\end{proof}
Note that $\mathrm{Cas}_{\pi^\ast} = \mathrm{Cas}_\pi$, since $V_{(k,l)}^\ast = V_{(l,k)}$.

\subsection{Spectra of the Dirac operators}
\label{SubsectionSpectraBiInvariant}

By proposition \ref{PropInducedBiinvariantDiracOperators}, the spectra of all six operators $\sD_r$ and $\sD^\CC_r$ induced by the bi-invariant, non-metric connections $\nabla^{s,t}$ are spectra of members of the family $\sD^{p,q}$. Here we will compute the spectrum of $\sD^{p,q}$ on $L^2(K, S_\CC)$ for every $(p, q) \in \mathbb{R}^2$. We follow the strategy of \cite{LaiTeh}, based on the Peter--Weyl theorem and on Casimir eigenvalues, now with two parameters instead of one.

Let $\pi$ be an irreducible complex representation of $\SU(3)$ and let $\mu$ be an irreducible component of $\pi \otimes \mathrm{ad}_\CC$.  Define the constants
\begin{align}
p_{\pi, \mu} \: &:= \: \tfrac{1}{4}\, \big( \mathrm{Cas}_\pi  \: - \:  \mathrm{Cas}_\mu  \: + \:  3 \big)    \label{DefinitionpPiMu}     \linebr
q_{\pi, \mu} \: &:= \:   \tfrac{1}{4} \, \sqrt{ - (\mathrm{Cas}_\pi  -   \mathrm{Cas}_\mu) ^2  \: + \:  2\, (\mathrm{Cas}_\pi  +  \mathrm{Cas}_\mu)  \: + \: 3 } \ .   \label{DefinitionqPiMu}
\end{align}
In lemma \ref{LemmaXYIdentities2} we show that the argument of the square root is non-negative, so $q_{\pi, \mu}$ is a real number. Moreover, one can directly check the general identity
\begin{equation}
\label{Identitypq}
(p_{\pi,\mu}-\tfrac{1}{2})^2 \:+ \: q_{\pi,\mu}^2 \; = \; \tfrac{1}{4} \, (\mathrm{Cas}_\pi + 1 ) \ .
\end{equation} 
Therefore, for a fixed representation $\pi$, the different irreducible components $\mu$ in $\pi \otimes \mathrm{Ad}_\CC$ define constants $p_{\pi,\mu}$ and $q_{\pi,\mu}$ lying on the circle centred at $(\tfrac{1}{2},0)$ with radius $\tfrac{1}{2}  \sqrt{\mathrm{Cas}_\pi + 1}$.
In passing, note that the centre of the circle corresponds to the parameter values $(s, t) = ( \tfrac{1}{3}, 0 )$, by proposition \ref{PropInducedBiinvariantDiracOperators}. These are the parameters of the bi-invariant connection $\nabla^{\frac{1}{3} , 0}_{u^\LL} v^\LL = \tfrac{1}{3} [u,v]^\LL$ that produces Kostant's cubic Dirac operator \cite{Kostant, Agricola}.

\begin{theorem}
\label{TheorDecompositionEpimu}
Let $\pi$ be an irreducible complex representation of $\SU(3)$ and let $\mu$ be an irreducible component of $\pi \otimes \mathrm{ad}_\CC$. The space of spinors $E_{\pi, \mu}$ can be decomposed as a sum
\[
E_{\pi, \mu} \: =\: U^{+, +}_{\pi, \mu}  \oplus  U^{-, +}_{\pi, \mu} \oplus  U^{+, -}_{\pi, \mu} \oplus U^{-, -}_{\pi, \mu}
\]
of four subspaces such that $\sD^{p, q}$ acts on $U_{\pi, \mu}^{\pm, \varepsilon}$ through scalar multiplication by 
\begin{equation}
\label{EigenvaluesBiinvariantDirac}
\lambda_{\pi, \mu}^{\pm, \varepsilon} (p,q) \; := \; \pm \, \tfrac{2}{a} \,\sqrt{(p - p_{\pi, \mu})^2 + (q + \varepsilon \, q_{\pi, \mu})^2 } \ ,
\end{equation}
with $\varepsilon = \pm$. Some subspaces may be zero, but their complex dimensions always satisfy
\begin{align}
\dim U_{\pi, \mu}^{\pm, \varepsilon} \, + \, \dim U_{\pi, \mu}^{\pm, - \varepsilon} \: = \: \tfrac{1}{2} \, \dim E_{\pi, \mu}  \qquad \qquad  \dim U_{\pi, \mu}^{\pm, \varepsilon} \: = \: \dim U_{\pi, \mu}^{\mp, \varepsilon} \ ,    \label{DimensionIdentitiesUPiMU}
 \end{align}
with the chiral operator $\Gamma_S$ mapping $U_{\pi, \mu}^{\pm, \varepsilon}$ isomorphically onto $U_{\pi, \mu}^{\mp, \varepsilon}$. For self-conjugate pairs, $(\pi, \mu) = (\pi^\ast, \mu^\ast)$, the four subspaces can be chosen to have equal dimensions. 
\end{theorem}
\begin{remark}
As noted in the proof of the theorem, the sum spaces $U_{\pi, \mu}^\varepsilon = U^{+, \varepsilon}_{\pi, \mu}  \oplus  U^{-, \varepsilon}_{\pi, \mu}$ are independent of the values of the parameters $p, q$, for both $\varepsilon = \pm$ (lemma \ref{LemmaDPreservesUeps}). The individual subspaces $U^{\pm, \varepsilon}_{\pi, \mu}$ do depend on $p, q$, even though their dimension does not. Their individual dimension is simply $\dim U^{\pm, \varepsilon}_{\pi, \mu} = \tfrac{1}{2} \, \dim U_{\pi, \mu}^\varepsilon$,  by \eqref{DimensionIdentitiesUPiMU}.
\end{remark}

According to \eqref{PeterWeylMaps2}, the space of spinors $L^2(K, S_\CC)$ is a direct sum of the representation spaces $E_{\pi, \mu}$. So letting $\pi$ range over all the irreducible representations of $\SU(3)$, theorem \ref{TheorDecompositionEpimu} gives us the full spectrum of $\sD^{p, q}$ in $L^2(K, S_\CC)$. Defining the non-negative integers $r_{\pi, \mu}^{\pm, \varepsilon} := \dim U_{\pi, \mu}^{\pm, \varepsilon}$, which are $p,q$ independent, the spectrum has the following description. 

\begin{corollary}
\label{SpectrumBiinvariantDirac}
Let $\pi$ range over the irreducible complex representations of $\SU(3)$, let $\mu$ range over the distinct irreducible summands of $\pi \otimes \mathrm{ad}_\CC$, and let $\varepsilon = \pm$. The spectrum of $\sD^{p,q}$ on $L^2(K, S_\CC)$ consists of the real numbers $\lambda_{\pi, \mu}^{\pm, \varepsilon} (p,q)$ of \eqref{EigenvaluesBiinvariantDirac}. Each of these (not necessarily distinct) numbers has an attached integer $r_{\pi, \mu}^{\pm, \varepsilon} \geq 0$ such that the total multiplicity of any eigenvalue of $\sD^{p,q}$ is the sum of the integers attached to the numbers $\lambda_{\pi, \mu}^{\pm, \varepsilon}$ equal to that eigenvalue. These integers are independent of $p$ and $q$ and satisfy 
\begin{equation}
\label{MultiplicitiesEigenvalues}
r_{\pi, \mu}^{\pm, \varepsilon} \, +\, r_{\pi, \mu}^{\pm, - \varepsilon} \: = \: \dim E^+_{\pi, \mu} \: = \: (\dim \pi) (\dim \mu) \, m_{\pi, \mu}  \qquad \qquad  r_{\pi, \mu}^{\pm, \varepsilon} \: = \: r_{\pi, \mu}^{\mp, \varepsilon} \ ,
\end{equation}
where the positive integers $m_{\pi, \mu}$  are defined in \eqref{DefinitionEpimu}. Conjugate representations give the same four numbers, $\lambda_{\pi, \mu}^{\pm, \varepsilon} = \lambda_{\pi^\ast, \mu^\ast}^{\pm, \varepsilon}$, and the respective integers satisfy $r_{\pi^\ast, \mu^\ast}^{\pm, \varepsilon} \, =\, r_{\pi, \mu}^{\pm, - \varepsilon}$.
\end{corollary}

\begin{remark}
\label{RemarkGeometrySpectrum}
The spectrum of $\sD^{p,q}$ has a simple geometric description. Its eigenvalues are $\pm \frac{2}{a}$ times the distances in the plane from the parameter point $(p, q)$ to the points of the fixed set $\Lambda := \{ (p_{\pi,\mu} , \mp q_{\pi,\mu} ) \}$ determined by the representations Casimirs, with multiplicities. In particular, $\sD^{p,q}$ has zero modes precisely when $(p, q) \in \Lambda$.
\end{remark}
\begin{remark}
The theorem determines all the multiplicities in the spectrum of $\sD^{p,q}$. For a self-conjugate pair $(\pi, \mu) = (\pi^\ast, \mu^\ast)$, it says that $r_{\pi, \mu}^{\pm, \varepsilon} = r_{\pi^\ast, \mu^\ast}^{\pm, \varepsilon} = r_{\pi, \mu}^{\pm, - \varepsilon}$, hence identity \eqref{MultiplicitiesEigenvalues} implies that $r_{\pi, \mu}^{\pm, \varepsilon} = \tfrac{1}{2} \dim E^+_{\pi, \mu}$. When $(\pi, \mu) \neq (\pi^\ast, \mu^\ast)$ the theorem does not fix the integers $r_{\pi, \mu}^{\pm, \varepsilon}$ and $r_{\pi , \mu}^{\pm, - \varepsilon}$ separately, but only their sum matters for the spectrum.  This is because conjugate representations produce the same number $\lambda_{\pi, \mu}^{\pm, \varepsilon} = \lambda_{\pi^\ast, \mu^\ast}^{\pm, \varepsilon}$, and their joint contribution to the multiplicity is $r_{\pi, \mu}^{\pm, \varepsilon} \, +\, r_{\pi^\ast, \mu^\ast}^{\pm,\varepsilon} = r_{\pi, \mu}^{\pm, \varepsilon} \, +\, r_{\pi, \mu}^{\pm, - \varepsilon} = \dim E^+_{\pi, \mu}$, by \eqref{MultiplicitiesEigenvalues}.
\end{remark}

\begin{remark}
The rule to add up multiplicities is an important part of the result. For example, when $\lambda_{\pi, \mu}^{\pm,\varepsilon} = 0$, the two numbers $\lambda_{\pi, \mu}^{+,\varepsilon}$ and $\lambda_{\pi, \mu}^{-,\varepsilon}$ coincide, so both multiplicities $r_{\pi, \mu}^{+,\varepsilon}$ and $r_{\pi, \mu}^{- ,\varepsilon}$ add to the kernel of $\sD^{p,q}$. When $q_{\pi, \mu} = 0$, the numbers $\lambda_{\pi, \mu}^{\pm,\varepsilon}$ and $\lambda_{\pi, \mu}^{\pm, - \varepsilon}$ coincide, so both integers $r_{\pi, \mu}^{\pm,\varepsilon}$ and $r_{\pi, \mu}^{\pm, -\varepsilon}$ add to the multiplicity of that eigenvalue. For the parameter value $q = 0$, the numbers $\lambda_{\pi, \mu}^{ \pm, +}$ and $\lambda_{\pi, \mu}^{\pm, -}$ also coincide for every pair $(\pi, \mu)$. This last case is relevant for the operators $\sD_0 = \sD_1 = \sD_0^\CC = \sD_1^\CC = \sD^{p,0}$ and $\sD_2 = \sD^{p+q,0}$ of proposition \ref{PropInducedBiinvariantDiracOperators}.
\end{remark}

\begin{remark}
As observed after \eqref{Identitypq}, the values $(p, q) = (\frac{1}{2}, 0)$ are the parameters for Kostant's cubic Dirac operator. Choosing those values in \eqref{EigenvaluesBiinvariantDirac} and comparing with identity \eqref{Identitypq}, we conclude the spectrum of the cubic operator in each space $E_{\pi, \mu}$ is simply $\pm \tfrac{1}{a}  \sqrt{\mathrm{Cas}_\pi + 1}$, and in particular is independent of the representation $\mu$.
\end{remark}

To make the spectrum theorem fully explicit, we need the decomposition of the representations $\pi \otimes \mathrm{ad}_\CC$ into irreducible summands.

\begin{proposition}
\label{PropRepresentationsTensorDecomposition}
Let $\pi = V_{(k,l)}$, with $k,l \geq 0$. The irreducible summands $\mu$ of $\pi \otimes \mathrm{ad}_\CC$ and their multiplicities $m_{\pi,\mu}$ are listed below \cite[lem.~5.4]{LaiTeh}, together  with the respective values of $p_{\pi,\mu}$ and $q_{\pi,\mu}$.
\begin{center}
\renewcommand{\arraystretch}{1.45}
\begin{tabular}{c|c|c|c|c}
summand $\mu$ & appears when & $m_{\pi,\mu}$ & $ 4\, p_{\pi,\mu}$ & $ 4\, \sqrt{3} \,  q_{\pi,\mu}$ \\ \hline
$V_{(k+1,\, l+1)}$ & always & $1$ & $-(k+l)$ & $|k - l|$ \\ \hline
$V_{(k-1,\, l-1)}$ & $k, l \geq 1$ & $1$ & $k + l + 4$ & $ |k - l|$ \\ \hline
$V_{(k-1,\, l+2)}$ & $k \geq 1$ & $1$ & $1 - l$ & $2k + l + 3$ \\ \hline
$V_{(k+2,\, l-1)}$ & $l \geq 1$ & $1$ & $1 - k$ & $k + 2l + 3$ \\ \hline
$V_{(k-2,\, l+1)}$ & $k \geq 2$ & $1$ & $k + 3$ & $k + 2l + 3$ \\ \hline
$V_{(k+1,\, l-2)}$ & $l \geq 2$ & $1$ & $l + 3$ & $2k + l + 3$ \\ \hline
\multirow{2}{*}[-0.8ex]{$V_{(k,\, l)}$} & {\footnotesize \renewcommand{\arraystretch}{1.1}\begin{tabular}{@{}c@{}} \rule{0pt}{2.6ex}$k = 0 < l$ \ or \\ $l = 0 < k$ \end{tabular}} & $1$ & $3$ & $\sqrt{9 + 12 \,\mathrm{Cas}_\pi}$ \\ \cline{2-5}
 & $k, l \geq 1$ & $2$ & $3$ & $\sqrt{9 + 12 \, \mathrm{Cas}_\pi}$
\end{tabular}
\end{center}
\end{proposition}
\begin{proof}
The values in the first three columns are given in \cite[lem.~5.4]{LaiTeh}, citing \cite{OReilly}. The values of  $p_{\pi,\mu}$ and $q_{\pi,\mu}$ follow from direct computations using their definitions \eqref{DefinitionpPiMu} and \eqref{DefinitionqPiMu}, as well as formula \eqref{CasimirSU3} for the Casimir of $V_{(k,l)}$. 
\end{proof}

\begin{corollary}
\label{CorPermutationRepresentations}
Let $\pi$ and $\mu$ be irreducible representations of $\SU(3)$. Then $\mu$ appears in $\pi \otimes \mathrm{ad}_\CC$ if and only if $\pi$ appears in $\mu \otimes \mathrm{ad}_\CC$. Moreover, in this case they appear with the same multiplicities and we have $p_{\mu,\pi}  =  \frac{3}{2} - p_{\pi,\mu}$ and $q_{\mu,\pi}  =  q_{\pi,\mu}$.
\end{corollary}
\begin{proof}
We have to verify that $V_{(k + k' , l + l' )}$ appears in the table of proposition \ref{PropRepresentationsTensorDecomposition} if and only if $V_{(k,l)}$ appears in the analogous table constructed after the substitution $(k, l) \mapsto (k + k', l + l')$. This can be done by a direct check, choosing the different values $k', l' \in \{0, \pm 1, \pm 2 \}$ that arise in the table of proposition \ref{PropRepresentationsTensorDecomposition}. The table comparisons also show that the multiplicities coincide in the corresponding entries of the two tables. The relation $p_{\mu,\pi}  =  \frac{3}{2} - p_{\pi,\mu}$ follows directly from definition \eqref{DefinitionpPiMu}, while the invariance $q_{\pi,\mu} = q_{\mu,\pi} $ is manifest in \eqref{DefinitionqPiMu}.
\end{proof}

The next proposition shows that, by looking at the spectrum, one can decide whether the operator $\sD^{p,q}$ is the Dirac operator $\sD^\CC_2$ of a non-metric connection on $TK$, at least generically. In other words, it is generically possible to ``hear'' non-metricity.
\begin{proposition}
\label{PropHearingNonMetricity}
When $q= 0$, every eigenvalue of $\sD^{p,q}$ has even multiplicity. In contrast, when $q\neq 0$, the four numbers
\begin{equation}
\xi_{\pm, \varepsilon} \; := \;  \pm \tfrac{2}{a}\, \sqrt{ \big(p - \tfrac{3}{4}\big)^2 + \big(q + \varepsilon \, \tfrac{5}{4\sqrt{3}}\big)^2 }  \ , \qquad \qquad \varepsilon = \pm \ , \label{Mult9Eigenvalues}
\end{equation}
are eigenvalues of $\sD^{p,q}$ with multiplicity $9$ for generic parameters $(p,q)$. 
\end{proposition}
The proposition is proved in appendix \ref{ProofsForSpectrumTheorem}. The proof shows that the eigenvalues  \eqref{Mult9Eigenvalues} come from spinors in the spaces $E_{\pi, \mu}$ and $E_{\pi^\ast, \mu^\ast}$ for the pair $(\pi, \mu) = (V_{(0,1)} , \, V_{(0,1)})$.

\begin{remark}
By the table of proposition \ref{PropRepresentationsTensorDecomposition}, $q_{\pi,\mu} = 0$ only when $\pi = V_{(k,k)}$ and $\mu = V_{(k\pm1, k\pm1)}$. So an operator $\sD^{p,0}$ can only have zero modes in spaces $E_{\pi,\mu}$ with self-conjugate $\pi$. In particular, spinors with $\pi = V_{(1,0)}$ or $V_{(0,1)}$ are never zero modes of the real operators $\sD_r$, nor of any operator induced by a bi-invariant metric connection. Such zero modes require $q \neq 0$, for example using the complex operator $\sD^\CC_2$ of a non-metric connection.
\end{remark}

\subsection{Symmetries of the spectra}
\label{SymmetriesSpectrum}

The spectra of the bi-invariant Dirac operators $\sD^{p, q}$, as described in corollary \ref{SpectrumBiinvariantDirac}, have at least three general symmetries. In this short section we describe them.

\begin{proposition}
\label{PropSymmetriesSpectra}
The spectra of $\sD^{p, q}$, including multiplicities, satisfy:
\begin{align}
\mathrm{Spec}\: \sD^{p, q} \: &=\: - \, \mathrm{Spec}\: \sD^{p, q} \qquad  \qquad \mathrm{Spec}\: \sD^{p, q} \: =\: \mathrm{Spec}\: \sD^{p, -q} \linebr
\mathrm{Spec}\: \sD^{p, q} \: &= \: \mathrm{Spec}\: \sD^{\frac{3}{2}-p \, , \, q} \ . \nonumber
\end{align}
These symmetries also hold within subsectors of the spectra. Consider the representation spaces $E_{\pi,\mu}$, the conjugate-representation spaces $E_{\pi^\ast,\mu^\ast}$, and their sum $F_{\pi,\mu} := E_{\pi,\mu} + E_{\pi^\ast,\mu^\ast}$, which equals $E_{\pi,\mu}$ for self-conjugate pairs. Then
\begin{align}
\mathrm{Spec}\, \big(\sD^{p, q} \, |_{E_{\pi, \mu}} \big) \; &= \; - \, \mathrm{Spec}\, \big(\sD^{p, q} \, |_{E_{\pi, \mu}} \big) \label{SymmetrySign} \linebr
\mathrm{Spec}\, \big(\sD^{p, q} \, |_{E_{\pi, \mu}} \big) \; &= \; \mathrm{Spec}\, \big(\sD^{p, -q} \, |_{E_{\pi^\ast, \mu^\ast}} \big) \label{SymmetryConjugation} \linebr
\mathrm{Spec}\, \big(\sD^{p, q} \, |_{F_{\pi, \mu}} \big) \; &= \; \mathrm{Spec}\, \big(\sD^{\frac{3}{2}-p \, , \, q} \, |_{F_{\mu, \pi}} \big) \ , \label{Symmetry32}
\end{align}
where the last identity uses the permutation of representations described in corollary \ref{CorPermutationRepresentations}.
\end{proposition}
The proposition is proved in appendix \ref{ProofsForSpectrumTheorem}. Here we note natural geometric interpretations of the spectral symmetries. 

The first symmetry is due to the anti-commutation of $\sD^{p, q}$ with the chiral operator $\Gamma_S$. If $\psi$ is a $\sD^{p, q}$-eigenspinor, then so is $\Gamma_S \psi$, but with the opposite eigenvalue. The invertible map $\Gamma_S$ implements the symmetry on the space of spinors.

 The second symmetry derives from the transformation \eqref{CommutationConjugationDirac} of the Dirac operator $\sD^{p, q}$ under the spinor conjugation $j_+$. If $\psi$ is a $\sD^{p, q}$-eigenspinor transforming in the representation $(\pi, \mu)$, then the conjugate $j_+ \psi$ is an $\sD^{p, -q}$-eigenspinor transforming in the representation $(\pi^\ast, \mu^\ast)$. For $q\neq 0$, this is a symmetry between the spectra of {\it different} Dirac operators. Thus, in a Kaluza-Klein model with internal space $\SU(3)$, having a particular non-metric connection as the vacuum configuration will naturally break the conjugation symmetry of the model, if we use the complex Hermitian lift of affine connections to the spinor bundle. With a metric connection as the vacuum, breaking the conjugation symmetry is less natural in dimension 8  \cite{Bap4}.
 
 To interpret the third symmetry, recall from proposition \ref{PropInducedBiinvariantDiracOperators} that the parameter change $p \rightarrow \frac{3}{2}-p$ in the Dirac operator $\sD_2^\CC = \sD^{p,q}$ is equivalent to the parameter change $s \rightarrow 1-s$ in the underlying connection, which by \eqref{TorsionNonMetricityBiInvariant} is just a change of sign of the torsion tensor. So the third symmetry says that the Dirac operators $\sD_2^\CC$ coming from bi-invariant connections with opposite torsion and identical non-metricity have the same spectra. This generalizes the case of vanishing non-metricity in \cite{LaiTeh}.

\section{Application: Standard Model representations on $\sD^{p,q}$-eigenspaces}
\label{ApplicationSM}

This section contains a short application of the previous results in the paper.
Consider the bi-invariant Dirac operators $\sD^{p,q}$ on the manifold $K=\SU(3)$ equipped with a bi-invariant metric. The connected component of the isometry group of the metric is 
\[
G := (\SU(3) \times \SU(3)  ) / \mathbb{Z}_3 \ .
\]
The $G$-action on the manifold lifts to the spinor bundle $S$, as one can integrate the infinitesimal action of $\su(3) \oplus \su(3)$ determined by the Kosmann-Lichnerowicz derivatives $\cL_{u^\LL}$ and $\cL_{u^\RR}$ of spinors.
The lifted action on $S$ preserves chirality and commutes with the bi-invariant operators $\sD^{p,q}$, since the Kosmann-Lichnerowicz derivatives have those two properties. In particular, the $G$-action on spinors preserves the $\sD^{p,q}$-eigenspaces.

The purpose of this section is to investigate whether the Standard Model representations appear inside the $\sD^{p,q}$-eigenspaces when we restrict the $G$-action to the subgroup
\[ 
G_{\mathrm{SM}} := (\SU(3) \times \SU(2) \times \mathrm{U}(1) ) / \mathbb{Z}_6  \qquad \subset  \ G \  .
\]
This subgroup appears naturally in Kaluza-Klein models with internal space $K=\SU(3)$. This is because the bi-invariant metrics on $K$ are unstable saddle points of the Einstein-Hilbert
action under a particular TT-deformation of the metric, which reduces the energy and breaks the isometry group from $G$ to $G_{\mathrm{SM}}$ \cite{Bap1, Jensen}.
 
As described in section \ref{SubsectionPeterWeyl}, Weyl spinors on $K$ can be regarded as maps $\psi^\pm: K \rightarrow \mathfrak{sl}(3, \CC)$, and the space of such maps has a Peter-Weyl decomposition $L^2 (K,  \mathfrak{sl}(3, \CC)) \ \simeq \ \widehat{\bigoplus}_\pi \ V^\ast_\pi \otimes  V_\pi \otimes \mathfrak{sl}(3, \CC)$. Here $\pi$ ranges over all irreducible representations $V_\pi$ of $\SU(3)$. The group $(\SU(3) \times \SU(3)  ) / \mathbb{Z}_3$ acts on each summand of this decomposition by  $(g', g) \mapsto \pi^\ast_{g'} \otimes \pi_g \otimes \mathrm{(Ad}_\CC)_g$. The action of the second $\SU(3)$ on each summand of the decomposition is not irreducible, in general. Thus, after determining the $\SU(3)$-irreducibles $\mu$ found in $\pi \otimes \mathrm{Ad}_\CC$, we can further decompose the initial summand $V^\ast_\pi \otimes  V_\pi \otimes \mathfrak{sl}(3, \CC)$ as a sum of subspaces of the form $V^\ast_\pi \otimes W_{\pi, \mu}$, each such subspace being equipped with the irreducible $\pi^\ast \otimes \mu$ action of $G$ and appearing with multiplicity $m_{\pi, \mu}$ inside the initial summand.
Thus, we can consider the spaces of Weyl spinors $E^\pm_{\pi, \mu} =  \bigoplus_{1}^{m_{\pi, \mu}}V^\ast_\pi \otimes W_{\pi, \mu}$ that transform according to $\pi^\ast \otimes \mu$ inside the initial summand, and then consider the space of Dirac spinors $E_{\pi, \mu} = E^+_{\pi, \mu} \oplus E^-_{\pi, \mu}$ in the full spinor bundle that transform according to $\pi^\ast \otimes \mu$. Finally, theorem \ref{TheorDecompositionEpimu}
says that these $E_{\pi, \mu}$ contain at most four distinct eigenvalues of $\sD^{p, q}$, which are determined by constants $p_{\pi, \mu}$ and $q_{\pi, \mu}$ coming from the Casimirs of the representations.

In the Standard Model, the colour $\SU(3)$ acts in the trivial representation for leptons and in the fundamental or its conjugate for quarks. So we should look at the spaces of spinors with $\pi$ equal to $\mathbf{1}$, $\mathbf{3}$ and $\bar{\mathbf{3}}$. The table of proposition \ref{PropRepresentationsTensorDecomposition} gives the representations $\mu$ coming from each $\pi$. The multiplicities $m_{\pi, \mu}$ turn out to be always 1 for our relevant $\pi$, and so $E^\pm_{\pi, \mu} =  V^\ast_\pi \otimes W_{\pi, \mu}$ are the $G$-irreducible spaces of Weyl spinors. Under the action of the subgroup $G_{\mathrm{SM}}$, these spaces further branch as a sum of $G_{\mathrm{SM}}$-irreducibles given in the last column of the table below. In that column, a summand $(\mathbf{m},\mathbf{n})_{r}$ indicates the $\mathbf{m}$-representation of the colour $\SU(3)$, the $\mathbf{n}$-representation of the isospin $\SU(2)$, and the weight $r=6Y$ representation of the hypercharge $\mathrm{U}(1)$. Unlike the rest of the paper, here we use the traditional notation of the $\SU(3)$ irreducibles in physics. So our previous $V_{(0, 0)}$ is now $\mathbf{1}$, and similarly $V_{(1, 0)} = \mathbf{3}$, $V_{(0, 1)} = \bar{\mathbf{3}}$, $V_{(1, 1)} = \mathbf{8}$, $V_{(2, 0)} = \mathbf{6}$ and $V_{(2, 1)} = \mathbf{15}$. 

\begin{center}
\newcommand{\SMrep}[1]{{\setlength{\fboxsep}{1.2pt}\colorbox{gray!20}{$#1$}}}
\newcommand{\repcell}[1]{{\small\renewcommand{\arraystretch}{1.2}\begin{tabular}{@{}c@{}} \rule{0pt}{2.6ex}#1 \end{tabular}}}
\renewcommand{\arraystretch}{1.45}
\begin{tabular}{c|c|c|c|c}
\multicolumn{5}{c}{Representations on the $G$-irreducible spinor spaces $E^\pm_{\pi, \mu} = V^\ast_\pi \otimes W_{\pi, \mu} $} \\ \hline
$\pi$ & $G$-irrep $(\pi^\ast, \mu)$& $p_{\pi,\mu}$ & $q_{\pi,\mu}$ & $G_{\mathrm{SM}}$ rep \\ \hline
$\mathbf{1}$ & \repcell{$(\mathbf{1}, \mathbf{8})$} & $0$ & $0$ & \repcell{$(\mathbf{1},\mathbf{3})_0 \oplus \SMrep{(\mathbf{1},\mathbf{2})_{3}} \oplus \SMrep{(\mathbf{1},\mathbf{2})_{-3}} \oplus \SMrep{(\mathbf{1},\mathbf{1})_0}$} \\ \hline
\multirow{3}{*}[-1.2ex]{$\bar{\mathbf{3}}$} & \repcell{$(\mathbf{3}, \overline{\mathbf{15}})$} & $-\frac{1}{4}$ & $\frac{1}{4\sqrt{3}}$ & \repcell{$(\mathbf{3},\mathbf{4})_{1} \oplus (\mathbf{3},\mathbf{3})_{4} \oplus (\mathbf{3},\mathbf{3})_{-2}$ \\ $\oplus \, \SMrep{(\mathbf{3},\mathbf{2})_{1}} \oplus (\mathbf{3},\mathbf{2})_{-5} \oplus \SMrep{(\mathbf{3},\mathbf{1})_{-2}}$} \\ \cline{2-5}
 & \repcell{$(\mathbf{3}, \mathbf{6})$} & $\frac{1}{4}$ & $\frac{5}{4\sqrt{3}}$ & \repcell{$(\mathbf{3},\mathbf{3})_{-2} \oplus \SMrep{(\mathbf{3},\mathbf{2})_{1}} \oplus \SMrep{(\mathbf{3},\mathbf{1})_{4}}$} \\ \cline{2-5}
 & \repcell{$(\mathbf{3}, \bar{\mathbf{3}})$} & $\frac{3}{4}$ & $\frac{5}{4\sqrt{3}}$ & \repcell{$\SMrep{(\mathbf{3},\mathbf{2})_{1}} \oplus \SMrep{(\mathbf{3},\mathbf{1})_{-2}}$}
 \\ \hline
 $\mathbf{3}$ & \multicolumn{4}{c}{Conjugate all representations and change the sign of hypercharge} \\ \hline
\end{tabular}
\end{center}

In the last column, the summands that correspond to Standard Model fermionic representations are highlighted in grey. We recognize that the table contains spinors with all the observed quark and lepton representations, except the representations of the right-handed electron and its antiparticle \cite{BaezHuerta}. It also contains spinors in exotic representations, which would correspond to not yet observed fermions. The standard escape to this contradiction is to observe that when the metric on $K=\SU(3)$ is deformed away from the bi-invariant one, and the isometry group is broken from $G$ to $G_{\mathrm{SM}}$, then the Dirac operator for internal spinors is also no longer a bi-invariant operator. For the new deformed operator, the eigenvalues of the spinors in the different $G_{\mathrm{SM}}$-representations should diverge from each other. So there is a possibility that the spinors in the exotic representations acquire a much larger eigenvalue than the other spinors, which in Kaluza-Klein means that the corresponding fermions become much heavier, and that would explain why they have not been observed.

Note also that if we want the leptons with $(\pi ,\mu) = ( \mathbf{1} ,\mathbf{8} )$ to be massless before the symmetry breaking $G \rightarrow G_{\mathrm{SM}}$, we should choose the bi-invariant Dirac operator with parameters $(p, q) = (p_{\mathbf{1}, \mathbf{8}}, q_{\mathbf{1}, \mathbf{8}}) = (0, 0)$. In other words, according to \eqref{DefinitionFamilyBiinvariantDiracOperators}, we should choose $\sD^{0, 0} = \sum_j \gamma_j \, \partial_{v_j^\LL}$. This is the Dirac operator of the Cartan-Schouten connection $\nabla^{(-)}$, for which left-invariant vector fields are parallel. According to proposition \ref{PropInducedBiinvariantDiracOperators}, it is also the real operator $\sD_2 = \sD^{p+q,0}$ of every connection $\nabla^{s,t}$ with $p + q = 0$, i.e. with $s = 5t/(3\sqrt3)$, which includes a torsion-free non-metric connection. The operator $\sD^{0, 0}$ will be deformed in the process of symmetry breaking and its eigenvalues will then change.

The fact that the representation of the right-handed electron is missing from the table above, however, is worrisome. No metric or operator deformation that preserves the $G_{\mathrm{SM}}$-symmetry will make it appear. One possible solution to this problem is to suppose that fermions are not modelled by internal spinors on $S$, but instead should be modelled by internal twisted spinors, i.e. by sections of a twisted version of the spinor bundle $S$. One of the most natural twists is by the tangent bundle. So fermions would be modelled by sections of the internal bundle $S \otimes TK$. This is a possibility already considered in \cite{Witten83}, for example, when discussing Rarita–Schwinger fields. For our internal space $K=\SU(3)$ with a bi-invariant metric, this would mean that the spinor spaces $V^\ast_\pi \otimes W_{\pi, \mu}$ would now become $V^\ast_\pi \otimes W_{\pi, \mu} \otimes \mathbf{8}$ with the $G$-action $(g', g) \mapsto \pi^\ast_{g'} \otimes \mu_g \otimes \mathrm{Ad}_g$. This is because, in the left-invariant frame of $TK$, the isometries generated by left-invariant vector fields act on the trivialization vectors through the adjoint representation. Using $S \otimes TK$-twisted spinors, we then get the second table:
\begin{center}
\newcommand{\SMrep}[1]{{\setlength{\fboxsep}{1.2pt}\colorbox{gray!20}{$#1$}}}
\newcommand{\cellstack}[1]{{\renewcommand{\arraystretch}{1.15}\begin{tabular}{@{}c@{}} \rule{0pt}{2.6ex}#1 \end{tabular}}}
\newcommand{\repcell}[1]{{\footnotesize\renewcommand{\arraystretch}{1.2}\begin{tabular}{@{}c@{}} \rule{0pt}{2.6ex}#1 \end{tabular}}}
\renewcommand{\arraystretch}{1.45}
\begin{tabular}{c|c|c|c|c}
\multicolumn{5}{c}{Representations on the twisted spinor spaces $E^\pm_{\pi, \mu} \otimes \mathbf{8}$} \\ \hline
$\pi$ & \cellstack{$G$-rep on \\[-.1cm] {\small{$V^\ast_\pi \otimes W_{\pi, \mu} \otimes \mathbf{8}$}}} & $p_{\pi,\mu}$ & $q_{\pi,\mu}$ & $G_{\mathrm{SM}}$ rep \\ \hline
$\mathbf{1}$ &
\repcell{$(\mathbf{1}, \mathbf{27}) \oplus (\mathbf{1}, \mathbf{10})$ \\ $\oplus \, (\mathbf{1}, \overline{\mathbf{10}}) \oplus 2\,(\mathbf{1}, \mathbf{8})$ \\ $\oplus \, (\mathbf{1}, \mathbf{1})$}
& $0$ & $0$ &
\repcell{$(\mathbf{1},\mathbf{5})_0 \oplus 2\,(\mathbf{1},\mathbf{4})_{3} \oplus 2\,(\mathbf{1},\mathbf{4})_{-3} \oplus (\mathbf{1},\mathbf{3})_{6}$ \\
$\oplus \, 5\,(\mathbf{1},\mathbf{3})_{0} \oplus (\mathbf{1},\mathbf{3})_{-6} \oplus \SMrep{4\,(\mathbf{1},\mathbf{2})_{3}} \oplus \SMrep{4\,(\mathbf{1},\mathbf{2})_{-3}}$ \\
$\oplus \, \SMrep{(\mathbf{1},\mathbf{1})_{6}} \oplus \SMrep{4\,(\mathbf{1},\mathbf{1})_{0}} \oplus \SMrep{(\mathbf{1},\mathbf{1})_{-6}}$}
\\ \hline
\multirow{3}{*}[-6ex]{$\bar{\mathbf{3}}$} &
\repcell{$(\mathbf{3}, \overline{\mathbf{42}}) \oplus (\mathbf{3}, \mathbf{24})$ \\ $\oplus \, (\mathbf{3}, \overline{\mathbf{15}}{}') \oplus 2\,(\mathbf{3}, \overline{\mathbf{15}})$ \\ $\oplus \, (\mathbf{3}, \mathbf{6}) \oplus (\mathbf{3}, \bar{\mathbf{3}})$}
& $-\frac{1}{4}$ & $\frac{1}{4\sqrt{3}}$ &
\repcell{$(\mathbf{3},\mathbf{6})_{1} \oplus 2\,(\mathbf{3},\mathbf{5})_{4} \oplus 2\,(\mathbf{3},\mathbf{5})_{-2} \oplus (\mathbf{3},\mathbf{4})_{7}$ \\
$\oplus \, 5\,(\mathbf{3},\mathbf{4})_{1} \oplus 2\,(\mathbf{3},\mathbf{4})_{-5} \oplus 4\,(\mathbf{3},\mathbf{3})_{4} \oplus 6\,(\mathbf{3},\mathbf{3})_{-2}$ \\
$\oplus \, (\mathbf{3},\mathbf{3})_{-8} \oplus (\mathbf{3},\mathbf{2})_{7} \oplus \SMrep{6\,(\mathbf{3},\mathbf{2})_{1}} \oplus 4\,(\mathbf{3},\mathbf{2})_{-5}$ \\
$\oplus \, \SMrep{2\,(\mathbf{3},\mathbf{1})_{4}} \oplus \SMrep{4\,(\mathbf{3},\mathbf{1})_{-2}} \oplus (\mathbf{3},\mathbf{1})_{-8}$}
\\ \cline{2-5}
 &
\repcell{$(\mathbf{3}, \mathbf{24}) \oplus (\mathbf{3}, \overline{\mathbf{15}})$ \\ $\oplus \, (\mathbf{3}, \mathbf{6}) \oplus (\mathbf{3}, \bar{\mathbf{3}})$}
& $\frac{1}{4}$ & $\frac{5}{4\sqrt{3}}$ &
\repcell{$(\mathbf{3},\mathbf{5})_{-2} \oplus 2\,(\mathbf{3},\mathbf{4})_{1} \oplus (\mathbf{3},\mathbf{4})_{-5} \oplus 2\,(\mathbf{3},\mathbf{3})_{4}$ \\
$\oplus \, 3\,(\mathbf{3},\mathbf{3})_{-2} \oplus (\mathbf{3},\mathbf{2})_{7} \oplus \SMrep{4\,(\mathbf{3},\mathbf{2})_{1}} \oplus (\mathbf{3},\mathbf{2})_{-5}$ \\
$\oplus \, \SMrep{2\,(\mathbf{3},\mathbf{1})_{4}} \oplus \SMrep{2\,(\mathbf{3},\mathbf{1})_{-2}}$}
\\ \cline{2-5}
 &
\repcell{$(\mathbf{3}, \overline{\mathbf{15}}) \oplus (\mathbf{3}, \mathbf{6})$ \\ $\oplus \, (\mathbf{3}, \bar{\mathbf{3}})$}
& $\frac{3}{4}$ & $\frac{5}{4\sqrt{3}}$ &
\repcell{$(\mathbf{3},\mathbf{4})_{1} \oplus (\mathbf{3},\mathbf{3})_{4} \oplus 2\,(\mathbf{3},\mathbf{3})_{-2} \oplus \SMrep{3\,(\mathbf{3},\mathbf{2})_{1}}$ \\
$\oplus \, (\mathbf{3},\mathbf{2})_{-5} \oplus \SMrep{(\mathbf{3},\mathbf{1})_{4}} \oplus \SMrep{2\,(\mathbf{3},\mathbf{1})_{-2}}$}
\\ \hline
$\mathbf{3}$ & \multicolumn{4}{c}{Conjugate all representations and change the sign of hypercharge} \\ \hline
\end{tabular}
\end{center}

This table now contains all the quark and lepton representations in the Standard Model, including the right-handed electron and its antiparticle. So it would be interesting to further investigate the $TK$-twist.

The initial connection $\nabla$ on $TK$ also allows us to naturally twist the Dirac operators on $S$, in order to make them act on sections of $S \otimes TK$. If we choose the connection $\nabla^{(-)}$ on $TK$, as suggested before, then the twist of the bi-invariant $\sD^{0, 0}$ is just the trivial extension $\sD^{0, 0} \otimes 1$, when seen in left-invariant frames. This is the internal operator whose eigenvalues determine the mass of fermions, and that would be deformed in the process of symmetry breaking $G \rightarrow G_{\mathrm{SM}}$.

Observe also that the twisted bundle splits as $S \otimes TK \simeq S \oplus S^{3/2}$ \cite{HommaSemm}. Here $S^{3/2}$ is the kernel of Clifford multiplication $S \otimes TK \rightarrow S$. Clifford multiplication commutes with the lifted isometries, so this splitting is $G$-equivariant. Hence the representations of $G$ and $G_{\mathrm{SM}}$ on the sections of $S^{3/2}$ can be obtained by subtracting all the entries of the first table above from those of the second. In particular, the 3/2-spinors also carry all the quark and lepton representations of the Standard Model. The right-handed electron must be in $S^{3/2}$, since it does not come from $S$. The natural operator on $S^{3/2}$ is the Rarita-Schwinger operator \cite{Witten83, HommaSemm}.

Finally, note that the two spaces of Weyl spinors $E^+_{\pi, \mu}$ and $E^-_{\pi, \mu}$ carry the same $G$-representation, and so do their twisted versions. This agrees with the fact that gauge fields linked to isometries of $K$ have vector-like couplings to fermions \cite{Witten83}. Nevertheless, chiral couplings could still emerge for the $W$ and $Z$ bosons after electroweak symmetry breaking in the internal space, since these gauge bosons become massive and the associated internal vector fields no longer preserve the metric or connection on $TK$ \cite{Bap3}.

\vspace*{1.5cm}

\section*{Acknowledgements}

\vspace*{-.2cm}

Free online AI tools, such as Grok, Claude and Gemini, were used to search the literature and provide feedback on an early version of the manuscript. Later, Claude Opus 5.5 provided assistance on many parts of the text and proofs. All mathematical arguments and reported results were derived or verified by the author, who takes full responsibility for the paper.

\newpage

\addtocontents{toc}{\cftpagenumbersoff{section}} 

\appendix
\appendixpage
\noappendicestocpagenum
\addappheadtotoc

\addtocontents{toc}{\cftpagenumberson{section}}

\section{Additional identities of the Okubo product}
\label{AppendixOkuboIdentities}

\subsection*{Identities from \cite{Bap5}}

\begin{proposition}
Let $\{v_j\}$ be a $\langle , \rangle$-orthonormal basis of $\su(3)$. Then for all $u$ in $\su(3)$,
\begin{align}
\sum\nolimits_j \, v_j \ok v_j \; &= \; 0   \label{OkuboIdentity1}  \linebr
\sum\nolimits_j \, (v_j \ok u ) \ok v_j \; &= \; \sum\nolimits_j \, v_j \ok (u  \ok v_j ) \; = \; 8\,u   \label{OkuboIdentity2}   \linebr
\sum\nolimits_j \, (u \ok v_j ) \ok v_j \; &= \;  \sum\nolimits_j \,  v_j \ok ( v_j \ok u)  \; = \;  2\,u   \label{OkuboIdentity3}   \linebr
\sum\nolimits_j \, [u , v_j ] \ok v_j \; &= \;   \sum\nolimits_j \, v_j \ok [ v_j , u ]    \; = \; - \frac{3}{a} \,u  \ .  \label{OkuboIdentity4}  
\end{align}
\end{proposition}

\vspace{.2cm}

\begin{proposition}
\label{DoubleOkuboIdentities}
The double $\ok$-products can be decomposed as
\begin{align}
(u \ok v) \ok w \: &= \:   2\, a^2\, \big( [[u,w], v]   \, +  \, i \sqrt{3} \, (uvw - wvu )_0   \big) \, +\,  \langle u , w \rangle\, v  \, -\,  \langle u , v \rangle\, w  \, +\,  \langle v , w \rangle\, u  \nonumber  \linebr
u \ok (v \ok w) \: &= \:   2\, a^2\, \big( [[w,u], v]   \, +  \, i \sqrt{3} \, (uvw - wvu )_0   \big) \, +\,  \langle u , w \rangle\, v  \, +\,  \langle u , v \rangle\, w  \, -\,  \langle v , w \rangle\, u    \nonumber  
\end{align}
as matrices in $\su(3)$. The associator of the Okubo product is therefore
\begin{equation}
( u \ok v) \ok w  -   u \ok (v \ok w)   \; = \; 4\, a^2  \, [[u,w], v] \, - \, 2   \langle u , v \rangle  \, w  \, + \,  2   \langle v , w \rangle  \, u  \ .
\end{equation}
\end{proposition}

\vspace{.2cm}

\begin{proposition}
\label{PropositionOkuboIdentities}
Let $\{v_j\}$ be a $\langle , \rangle$-orthonormal basis of $\su(3)$. Then 
\begin{align}
\sum\nolimits_j \, \big([v_j, u] \ok w \big) \ok v_j \; &= \;  \sum\nolimits_j \,   v_j \ok  \big(  w \ok [v_j, u]  \big) \; = \;  4\, [u, w]    \label{ImportantIdentityOkubo1}  \linebr
\sum\nolimits_j    \big(u \ok [w, v_j] \big) \ok v_j  \; &= \;  \sum\nolimits_j  \,  v_j \ok \big([v_j, u]  \ok w \big) \; = \; 4\, [u, w]   \: - \:  \frac{3}{a} \, u \ok w  \label{ImportantIdentityOkubo2} 
\end{align}
for all $u, w$ in $\su(3)$.
\end{proposition}

\subsection*{New identities}
\label{AppendixAdditionalContractionIdentities}

The next identities are new and we prove them here. They will be needed in appendix \ref{GammaMatrixDecompositions} to extract the coefficients of the Dirac operators $\sD_r$ when expanded as sums of products of gamma matrices.

\begin{lemma}
\label{ContractionIdentityS}
Let $\{v_j\}$ be a $\langle , \rangle$-orthonormal basis of $\su(3)$. Then for all $u, w \in \su(3)$,
\begin{equation}
\label{ContractionIdentityS1}
\sum\nolimits_l \, v_l \ok \big( w \ok (v_l \ok u) \big) \; = \;  \sum\nolimits_l \,\big(  (w \ok v_l ) \ok u  \big) \ok  v_l   \; = \; 4a\, [u, w] \ .
\end{equation}
Consequently, for all $u, w, z \in \su(3)$,
\begin{equation}
\label{ContractionIdentityS2}
\sum\nolimits_l \, \big\langle (z \ok v_l) \ok w \, , \, v_l \ok u \big\rangle \; = \; 4a\, \langle [u, w], z \rangle \ .
\end{equation}
\end{lemma}
\begin{proof}
It follows from definition \eqref{DefinitionOkuboProduct} that $v_l \ok u = u \ok v_l + 2a\,[v_l, u]$. Therefore
\begin{equation}
\label{ContractionIdentitySAux}
\sum\nolimits_l v_l \ok \big( w \ok (v_l \ok u) \big) \; = \; \sum\nolimits_l v_l \ok \big( w \ok (u \ok v_l) \big) \; + \; 2a \sum\nolimits_l v_l \ok \big( w \ok [v_l, u] \big) \ .
\end{equation}
The second identity in \eqref{ImportantIdentityOkubo1} says that
\[
\sum\nolimits_l v_l \ok \big( y \ok [v_l, x] \big) \; = \; 4\, [x, y] \ .
\]
For the first sum, applying the second Clifford-like relation in \eqref{CliffordOkubo}, we get
\begin{align*}
\sum\nolimits_l v_l \ok \big( y \ok (x \ok v_l) \big) \; &= \; 2 \sum\nolimits_l \langle y, v_l \rangle \, v_l \ok x \; - \; \sum\nolimits_l v_l \ok \big( v_l \ok (x \ok y) \big) \\
&= \; 2\, y \ok x \; - \; 2\, x \ok y \; = \; -\,4a\, [x, y] \ .
\end{align*}
Here we also used that $\{v_l\}$ is an orthonormal basis, the second identity in \eqref{OkuboIdentity3}, and lastly the definition \eqref{DefinitionOkuboProduct} of the Okubo product. Substituting both results into \eqref{ContractionIdentitySAux} we obtain one of the identities in \eqref{ContractionIdentityS1}. The second identity can proved similarly.

To obtain \eqref{ContractionIdentityS2}, apply twice the adjunction relations in \eqref{AdjunctionOkubo} and write
\[
\big\langle (v_k \ok v_l) \ok v_j \, , \, v_l \ok v_i \big\rangle \; = \; \big\langle v_k \ok v_l \, , \, v_j \ok (v_l \ok v_i) \big\rangle \; = \; \big\langle v_k \, , \, v_l \ok \big( v_j \ok (v_l \ok v_i) \big) \big\rangle \ .
\]
Summing over $l$ and using \eqref{ContractionIdentityS1} produces \eqref{ContractionIdentityS2}.
\end{proof}

\vspace{.3cm}

\begin{lemma}
For any vectors $u, v, w$ in $\su(3)$, the Okubo product satisfies the identity
\begin{equation}
\label{FormulaLemmaOkuboSimpl1}
\sum\nolimits_l \big[\, v_l \, , \,  u \ok \big( ( v \ok v_l ) \ok w \big)\, \big] \, =\,   4\, u \ok  [v, w]  \:+\:  2\, v \ok [ u  , w ]  \: -\:   4\,  w \ok  [v, u] \: +\:  \tfrac{3}{a} \,  w \ok ( v \ok u ) \, .
\end{equation} 
\end{lemma}
\begin{proof}
Using repeatedly the Ad-equivariance \eqref{AdInvariantOkubo} of the Okubo product and the vanishing of $[v_l, v_l]$, the left-hand side of the identity can be expanded as
\begin{equation}
\label{AppendixIdentitiesAuxSum3Terms}
 \sum\nolimits_l \: [ v_l , u ] \ok \big( ( v \ok v_l ) \ok w \big) \; + \; u \ok \Big(
\big( [ v_l , v ] \ok v_l \big) \ok w \; + \; ( v \ok v_l ) \ok [ v_l , w ]  \Big) \ .  
\end{equation}
We deal with these three terms separately. From \eqref{OkuboIdentity4},
\begin{equation}
\sum\nolimits_l \:  u \ok \big( ( [ v_l , v ] \ok v_l ) \ok w \big) \:= \: \frac{3}{a} \: u \ok  (  v  \ok w )  \ .  \label{AppendixIdentitiesAuxTerm1}
\end{equation}
Using that $\{ v_j\}$ is a basis, the Ad-invariance of $\langle , \rangle$, and then using \eqref{ImportantIdentityOkubo2},
\begin{align}
\sum\nolimits_l  \: u \ok \big( ( v \ok v_l ) \ok [ v_l , w ]    \big)  \: &= \:  \sum\nolimits_{l,m}  \, u \ok \big( ( v \ok v_l ) \ok v_m   \big)  \, \langle [ v_l , w ] , v_m \rangle  \nonumber \linebr
&= \:  \sum\nolimits_{m}  \, u \ok \big( ( v \ok [ w  , v_m ] ) \ok v_m   \big)  \nonumber \linebr
&= \:  u \ok \big( 4\, [v, w] - \tfrac{3}{a} \,  v \ok w \big) \ .  \label{AppendixIdentitiesAuxTerm2}
\end{align}
Using the Clifford-like relations \eqref{CliffordOkubo}, that $\{ v_j\}$ is a basis, the Ad-invariance of $\langle , \rangle$, and then using \eqref{ImportantIdentityOkubo2},
\begin{align}
\sum\nolimits_l  [ v_l , u ] \ok \big( ( v \ok v_l ) \ok w \big)  &= \,  \sum\nolimits_l \, 2\,  \langle  [ v_l , u ] , w  \rangle \:   ( v \ok v_l )  \, - \,    w \ok \big( ( v \ok v_l ) \ok  [v_l , u ]   \big) \nonumber   \linebr
&=  \, \sum\nolimits_l  2 \langle  v_l ,  [ u  , w ] \rangle \,   ( v \ok v_l )   -   \sum\nolimits_{l,m}  w \ok \big( ( v \ok v_l ) \ok v_m  \big)    \langle v_m,  [v_l , u ] \rangle  \nonumber \linebr
&= \,  2\, v \ok [ u  , w ]  \, -  \,  \sum\nolimits_{m}  w \ok \big( ( v \ok [ u , v_m] ) \ok v_m  \big)     \nonumber \linebr
&= \, 2\, v \ok [ u  , w ]  \, -  \,   w \ok \big( 4\, [v, u] - \tfrac{3}{a} \,  v \ok u  \big)   \ .  \label{AppendixIdentitiesAuxTerm3}
\end{align}
Substituting \eqref{AppendixIdentitiesAuxTerm1}, \eqref{AppendixIdentitiesAuxTerm2} and \eqref{AppendixIdentitiesAuxTerm3} into the sum \eqref{AppendixIdentitiesAuxSum3Terms} we get the desired identity.
\end{proof}

\vspace{.3cm}

\begin{lemma}
For any vectors $u, v, w$ in $\su(3)$, the Okubo product satisfies the identities
\begin{equation}
\label{AlternatingSumIdentities}
\mathrm{Alt} \, \big[ u \ok (v \ok w) \big] \; = \;  \frac{a^2}{\sqrt{3}}\,  \sum_{\mathrm{cyc}} i\, \big\{ u , [ v , w ] \big\}_0  \; = \;  \frac{a}{3}\,  \sum_{\mathrm{cyc}} \, u \ok [ v , w]
\end{equation}
where the cyclic and normalized alternating sums are taken over permutations of $u, v, w$.
\end{lemma}
\begin{proof}
Using the definition \eqref{DefinitionOkuboProduct} of the Okubo product, expand
\[
\tfrac{1}{a^2} \, u \ok (v \ok w) \, = \,  [u , [v ,  w]] \, +\, i \sqrt{3} \, [ u ,  \{v , w \}_0 ] \, +\,  i \sqrt{3} \,  \{ u ,  [v , w ] \}_0 \, - \,  3\,  \{ u ,  \{ v , w \}_0 \}_0 \  .
\]
The alternating sum $\mathrm{Alt}$ of the first term on the right-hand side vanishes by the Jacobi identity. The alternating sum also vanishes for the second and fourth terms, due to their symmetry in $v \leftrightarrow w$. So we are left with 
\[
\tfrac{1}{a^2} \, \mathrm{Alt} \, \big[ u \ok (v \ok w) \big] \: = \:  i \sqrt{3} \; \mathrm{Alt} \,  \{ u ,  [v , w ] \}_0  \: = \:   i  \sqrt{3} \; \frac{2}{6} \, \sum\nolimits_{\mathrm{cyc}} \,  \{ u ,  [v , w ] \}_0  \ ,
\]
where the last equality can be checked by a direct expansion of the alternating sum. So we obtain the first identity in \eqref{AlternatingSumIdentities}. The last equality  in \eqref{AlternatingSumIdentities} is obtained by applying the definition of the Okubo product in the terms $u \ok [ v , w]$ and using again the Jacobi identity of the Lie bracket.
\end{proof}

\vspace{.3cm}

\begin{corollary}
For any vectors $u, v, w$ in $\su(3)$, the Okubo product satisfies the identity
\begin{equation}
\label{AlternatingSumIdentities2}
\mathrm{Alt} \, \Big( \sum\nolimits_l \big[\, v_l \, , \,  u \ok \big( ( v \ok v_l ) \ok w \big)\, \big]  \Big) \: =\:   \sum\nolimits_{\mathrm{cyc}}  u \ok  [v, w]  \ ,
\end{equation} 
where the cyclic and normalized alternating sums are taken over permutations of $u, v, w$.
\end{corollary}
\begin{proof}
Expanding the normalized alternating sums over $u, v, w$, it is clear that
\begin{equation}
\mathrm{Alt} \, \big(  u \ok  [v, w]   \big)\:=\: - \, \mathrm{Alt} \, \big(   v \ok [ u  , w ]  \big) \: = \:  -\, \mathrm{Alt} \, \big(   w \ok  [v, u]  \big)  \: = \: \frac{2}{6} \:\sum\nolimits_{\mathrm{cyc}}  u \ok  [v, w] 
 \, .    \nonumber
\end{equation} 
Thus, applying the alternating sum to expression  \eqref{FormulaLemmaOkuboSimpl1} and then using \eqref{AlternatingSumIdentities}, we obtain
\begin{align}
\mathrm{Alt} \, \Big( \sum\nolimits_l \big[\, v_l \, , \,  u \ok \big( ( v \ok v_l ) \ok w \big)\, \big]  \Big) \: &=\:   6\, \mathrm{Alt} \, \big(  u \ok  [v, w]   \big) \: +\:  \tfrac{3}{a} \, \mathrm{Alt} \, \big( w \ok ( v \ok u )  \big)     \nonumber  \linebr
 &=\:   2 \: \sum\nolimits_{\mathrm{cyc}}  u \ok  [v, w] \: + \:   \sum\nolimits_{\mathrm{cyc}} \, w \ok [ v , u]    \nonumber  \linebr
 &=\:   \sum\nolimits_{\mathrm{cyc}}  u \ok  [v, w]  \ .  \nonumber \qedhere 
\end{align}
\end{proof}

\section{Gamma matrix decomposition of self-adjoint endomorphisms of $S$}
\label{GammaMatrixDecompositions}

Let $B$ be a vector bundle map $S^+ \rightarrow S^-$ that is linear on the fibres and descends to the identity on $K$. After the identifications \eqref{DefinitionSpinorBundles} of the chiral spinor bundles, it can be regarded as a map $B: K \rightarrow \mathrm{End} (\su (3))$. Since the metrics on $S^\pm$ are the bi-invariant ones, the adjoint of $B$ is identified with the map $B^\ast: K \rightarrow \mathrm{End} (\su (3))$ whose value at any point $x\in K$ is the $\langle ,  \rangle$-adjoint endomorphism of $B_x$. Then
\begin{equation}
\label{AntiDiagonalB}
\sB \; := \; \begin{bmatrix} 0 & B^\ast \\ B & 0 \end{bmatrix} \ 
\end{equation}
is an endomorphism of the spinor bundle $S= S^+ \oplus S^-$ that anti-commutes with the chiral operator and is self-adjoint with respect to the bi-invariant metric on $S$.

\begin{proposition}
\label{PropositionDecompositionB}
The bundle map $\sB: S \rightarrow S$ can be written as a linear combination of products of three and seven gamma matrices as
\begin{equation}
\label{DecompositionBGamma}
\sB \, \psi \: = \: \sum\nolimits_{i < j < k}  H^B_{ijk} \, \gamma_{i} \gamma_{j} \gamma_{k}\,  \psi \: + \:  \sum\nolimits_j   \tau^B_j \,  \gamma_{j} \, \Gamma_S  \, \psi \ ,
\end{equation}
where $\Gamma_S$ denotes the chiral operator satisfying $\Gamma_S \psi^\pm = \pm \psi^\pm$. The coefficients of the combination can be extracted from the endomorphisms $B$ and the Okubo product by 
\begin{align}
\tau^B_j \: &= \:  \frac{1}{8} \,  \sum\nolimits_l \,  \langle \,  v_j , \, v_l \ok (B\, v_l)  \,  \rangle   \label{ExpressionTau}   \linebr
H^B_{ijk} \: &= \:  -\, \frac{1}{8} \,  \sum\nolimits_l \,  \langle  \, v_i \ok [ (v_k \ok v_l) \ok v_j ] , \,   B\, v_l \,  \rangle  \ .  \label{ExpressionHQ}
\end{align}
\end{proposition}
This proposition is proved at the end of the appendix. We now evaluate the coefficients $H^B_{ijk}$ and $\tau^B_j$ for three basic endomorphisms $B_z$ built from a general vector $z \in \su(3)$. These basic endomorphisms appear in the action on spinors of the traces of non-metricity.

\begin{proposition}
\label{CoefficientsForBasicEndomorphisms}
Given a vector $z \in \su(3)$, consider the basic bundle maps $B_z : S^+ \rightarrow S^-$ indicated below. The associated self-adjoint
endomorphisms $\sB_z$ have coefficients $H^{B_z}_{ijk}$ and $\tau^{B_z}_j$ in decomposition \eqref{DecompositionBGamma} given by  
\begin{align}
B_z \psi^+ \, &= \,z \ok \psi^+ \ &\iff \quad &H^{B}_{ijk} \,= \,0 \  &  &\tau^{B} = z \    \label{CoefficientsBasicEndomorphism1} \linebr
B_z \psi^+\, &= \,\psi^+ \ok z \ &\iff  \quad &H^{B}_{ijk} \,=\, - \frac{a}{4} \, \sum\nolimits_{\mathrm{cyc}(ijk)} \langle \, v_i \ok [ v_j , v_k ] , \, z \, \rangle \  & &\tau^{B}\, = \,\frac{1}{4} \, z \     \label{CoefficientsBasicEndomorphism2}  \linebr
B_z \psi^+ \,& =\, [ z , \psi^+ ] \  &\iff  \quad &H^{B}_{ijk}\, =\, \frac{1}{8} \, \sum\nolimits_{\mathrm{cyc}(ijk)} \langle \, v_i \ok [ v_j , v_k ] , \, z \, \rangle  \ & &\tau^{B} \,=\, \frac{3}{8 a} \, z \ .   \label{CoefficientsBasicEndomorphism3}
\end{align}
\end{proposition}
\begin{proof}
The first line follows from the application of \eqref{IdentityContractionLeft} to expression \eqref{ExpressionHQ} for $H^B_{ijk}$, and the application of \eqref{OkuboIdentity2} to expression \eqref{ExpressionTau} for $\tau^B_j$. Similarly, the second line follows from \eqref{IdentityContractionRight} and identity \eqref{OkuboIdentity3}. The third line follows from the first two, the relation
$\psi^+ \ok z = z \ok \psi^+ - 2a\, [z, \psi^+]$, and the fact that expressions \eqref{ExpressionHQ} and \eqref{ExpressionTau} for the coefficients are linear in the endomorphism $B$.
\end{proof}

The identities of the Okubo product used in the previous proof are recorded in the following result.
\begin{proposition}
\label{AdditionalContractionIdentities}
Let $\{ v_j\}$ be a $\langle , \rangle$-orthonormal basis of $\su(3)$ and let $z$ be an arbitrary vector in that space. If $i, j, k$ are three distinct indices, then
\begin{align}
\label{IdentityContractionLeft}
\sum\nolimits_l \, \langle \,  v_i \ok [ ( v_k \ok v_l ) \ok v_j ] , \; z \ok v_l \, \rangle \; &= \; 0
\linebr
\label{IdentityContractionRight}
\sum\nolimits_l \, \langle \,  v_i \ok [ ( v_k \ok v_l ) \ok v_j ] , \; v_l \ok z \, \rangle \; &= \;
2\, a \, \sum\nolimits_{\mathrm{cyc}(ijk)} \langle \, v_i \ok [ v_j , v_k ] , \, z \, \rangle \ .
\end{align}
\end{proposition}

\vspace{.1cm}

\begin{proof}[\bf Proof of identity \eqref{IdentityContractionLeft}]
Take $z= v_m$.
Using the adjunction relations \eqref{AdjunctionOkubo} and then applying four times formula \eqref{TraditionalCliffordMultiplication} for Clifford multiplication $\gamma_k \psi^\pm = V_k \cdot \psi^\pm = \alpha(v_k^\LL)  \cdot \psi^\pm$, with $v_k$ regarded as an element of the chiral subspace $\Delta^+$ of $\Delta  = \su(3) \oplus \su(3)$, we get
\begin{align}
 \langle \,  v_i \ok [ ( v_k \ok v_l ) \ok v_j ] , \; v_m \ok v_l \, \rangle  &=   \big\langle \, \big( v_i \ok [ ( v_k \ok v_l ) \ok v_j ]  \big) \ok v_m , \:  v_l \, \big\rangle  \nonumber  \linebr
 &=   \langle \,   \gamma_m  \gamma_i \gamma_j \gamma_k \, v_l  , \:  v_l \, \rangle  \ . \nonumber
\end{align}
The left-hand side of \eqref{IdentityContractionLeft} is the sum of this expression over the basis $\{v_l \}$ of $\Delta^+ = \su(3)$, which can be recast as a trace sum over a basis of the whole $\Delta$ after chiral projection:
\begin{align}
\sum_{v_l \in \Delta^+}  \langle \,   \gamma_m  \gamma_i \gamma_j \gamma_k \, v_l  , \;  v_l \, \rangle  &=  \mathrm{Tr} \big[ \gamma_m  \gamma_i \gamma_j \gamma_k (\tfrac{ 1 + \Gamma_S}{2} ) \big]   \nonumber \linebr
&=  \tfrac{1}{2} \, \mathrm{Tr} ( \gamma_m  \gamma_i \gamma_j \gamma_k )  \: + \:    \tfrac{1}{2} \, \mathrm{Tr} ( \gamma_m  \gamma_i \gamma_j \gamma_k \Gamma_S ) \ . 
\end{align}
But both terms in the last expression are traces of a positive, even number of different gamma matrices, irrespective of whether the index $m$ coincides or not with any of the distinct $i, j, k$. Hence both terms vanish. This proves identity \eqref{IdentityContractionLeft} for $z= v_m$ and any index $m$, so the identity is valid for a general $z \in \su(3)$.
\end{proof}

\vspace{.3cm}

\begin{proof}[\bf Proof of identity \eqref{IdentityContractionRight}]
From definition \eqref{DefinitionOkuboProduct} of the Okubo product we know that $ z \ok v_l =  2\, a\, [z, v_l ] + v_l \ok z$. So using identity \eqref{IdentityContractionLeft} and the Ad-invariance of $\langle , \rangle$ we have
\begin{align}
\sum\nolimits_l \, \langle \,  v_i \ok [ ( v_k \ok v_l ) \ok v_j ] , \; v_l \ok z \, \rangle \; &= \;  \sum\nolimits_l \, 2\, a\,  \big\langle \,  v_i \ok \big( ( v_k \ok v_l ) \ok v_j \big) , \; [v_l , z] \, \big\rangle   \nonumber  \linebr
&= \; -2\, a\,  \sum\nolimits_l \big\langle  \big[ v_l \, , \  v_i \ok \big( ( v_k \ok v_l ) \ok v_j \big)   \big] \, , z \big\rangle  \ . \label{FormulaLemmaOkuboSimpl2}
\end{align}
We also know that the vectors $v_i$, $v_j$, and $v_k$ are all mutually orthogonal, since the indices $i,j,k$ are distinct. Therefore, it follows from the Clifford-like relations \eqref{CliffordOkubo} that the scalars $ \langle \,  v_i \ok [ ( v_k \ok v_l ) \ok v_j ] , \; v_l \ok z \, \rangle$ are antisymmetric under the permutations $k \leftrightarrow j$ and $ i \leftrightarrow j$, and hence totally antisymmetric in $i, j, k$. This implies that the normalized alternating sums over $i,j,k$ of those scalars leave them invariant. Therefore, using \eqref{FormulaLemmaOkuboSimpl2} and then \eqref{AlternatingSumIdentities2},
\begin{align}
\sum\nolimits_l \, \langle \,  v_i \ok [ ( v_k \ok v_l ) \ok v_j ] , \; v_l \ok z \, \rangle \; &= \;  \mathrm{Alt}_{ijk} \, \sum\nolimits_l \, \langle \,  v_i \ok [ ( v_k \ok v_l ) \ok v_j ] , \; v_l \ok z \, \rangle     \nonumber  \linebr
&= \; -2\, a\;   \mathrm{Alt}_{ijk} \, \sum\nolimits_l  \, \big\langle  \big[ v_l \, , \  v_i \ok \big( ( v_k \ok v_l ) \ok v_j \big)   \big] \, , z \big\rangle \nonumber  \linebr
&= \; -2\, a\;   \sum\nolimits_{\mathrm{cyc}(ijk) } \, \langle    v_i \ok [ v_k ,  v_j ]   \, , \,  z \rangle \ . \nonumber \qedhere
\end{align}
\end{proof}

\vspace{.3cm}

\begin{proof}[\bf Proof of proposition \ref{PropositionDecompositionB}]
Fibrewise, any bundle map $\sB : S \rightarrow S$ can be written uniquely as a linear combination of products of different gamma matrices. Since $\sB$ anticommutes with the chiral operator on $S$, it combines products of an odd number of gamma matrices. We know that $\sB = \sB^\ast$ is $\langle , \rangle$-self-adjoint on each fibre of $S$. Since the gamma matrices are $\langle , \rangle$-anti-self-adjoint in our conventions, they satisfy
\begin{equation}
\label{DecompositionBGammaAux1}
(\gamma_{j_1} \cdots \gamma_{j_n} )^\ast \; = \; (-1)^n \,  \gamma_{j_n} \cdots \gamma_{j_1} \; = \;  (-1)^{n(n+1) /2} \,  \gamma_{j_1} \cdots \gamma_{j_n} 
\end{equation}
whenever the indices $j_m$ are all different. Thus, among the odd values of $0 < n < 8$, only for $n = 3, 7$ are the products $\gamma_{j_1} \cdots \gamma_{j_n} $ self-adjoint. So $\sB$ can be written uniquely as a linear combination of products of three and seven different gamma matrices.

To prove the formulas for the coefficients, recall the well-known fact that the trace of a product of a positive, even number of different gamma matrices is always zero. For example, for four different gamma matrices, the usual properties of the trace and of gamma matrices imply that $\mathrm{Tr}(\gamma_{i} \gamma_{j} \gamma_{k} \gamma_{l}) = \mathrm{Tr}(\gamma_{l} \gamma_{i} \gamma_{j} \gamma_{k}) = - \mathrm{Tr}(\gamma_{i} \gamma_{j} \gamma_{k} \gamma_{l})$, so it must vanish. This general fact and \eqref{DecompositionBGamma} imply that, for all $l$ and for distinct $i, j , k$, 
\begin{equation}
\label{DecompositionBGammaAux2}
\mathrm{Tr}(\gamma_{l} \, \sB) \: = \:   \mathrm{Tr}(\gamma_{i} \gamma_{j} \gamma_{k} \, \sB \,  \Gamma_S) \: = \:  0 \ .
\end{equation}
At the same time, from \eqref{DecompositionBGamma} and the usual properties of gamma matrices, that same general fact also implies that, for all $l$ and for distinct $i, j , k$, 
\begin{align}
\label{DecompositionBGammaAux3}
\mathrm{Tr}(\gamma_{i} \gamma_{j} \gamma_{k} \, \sB ) \: &= \:   \mathrm{Tr}(\gamma_{i} \gamma_{j} \gamma_{k} \,  H^B_{ijk} \, \gamma_{i} \gamma_{j} \gamma_{k})   \: = \: H^B_{ijk} \,  \mathrm{Tr}(I_{\Delta}) \: = \: 16 \, H^B_{ijk}  \linebr
\mathrm{Tr}( \gamma_{l} \,  \sB \, \Gamma_S) \: &= \: \mathrm{Tr}( \gamma_{l}  \sum\nolimits_j \tau^B_j  \gamma_{j}  \Gamma_S \, \Gamma_S)  \: = \: \sum\nolimits_j  \tau^B_j \,  \mathrm{Tr}( \gamma_{l} \gamma_{j} )  \: = \: - 16 \, \tau^B_l \ , \nonumber
\end{align}
where $I_{\Delta}$ is the identity on the 16-dimensional spinor space.
Combining \eqref{DecompositionBGammaAux2} and \eqref{DecompositionBGammaAux3}, 
\begin{align}
8 \, H^B_{ijk} \: &= \: \mathrm{Tr}\big(\gamma_{i} \gamma_{j} \gamma_{k} \, \sB  (\tfrac{1 + \Gamma_S}{2}) \big)  \: = \: \sum_{v_l \in \Delta^+} \langle v_l , \, \gamma_{i}  \gamma_{j} \gamma_{k} \,  \sB v_l \rangle    \label{CoefficientsBeta3}   \nonumber \linebr  
&= \: -\, \sum_{v_l \in \Delta^+} \langle  \, v_i \ok [ (v_k \ok v_l) \ok v_j ] , \,   B \, v_l \,  \rangle  \ .
\end{align}
where the last equality uses formula \eqref{TraditionalCliffordMultiplication} for the Clifford action $\gamma_k \psi^\pm = V_k \cdot \psi^\pm = \alpha(v_k^\LL)  \cdot \psi^\pm$ applied three times, as well as the anti-diagonal formula \eqref{AntiDiagonalB} for the operator $\sB$. Similarly, combining \eqref{DecompositionBGammaAux2} and \eqref{DecompositionBGammaAux3}, we can extract
\begin{align}
8 \, \tau^B_j \: &= \: -\, \mathrm{Tr}\big( \gamma_{j}  \, \sB  (\tfrac{1 + \Gamma_S}{2}) \big)  \: = \: -\, \sum_{v_l \in \Delta^+} \langle v_l , \,   \gamma_{j}  \,  \sB  \, v_l \rangle   \: = \:  \sum_{v_l \in \Delta^+} \langle   \gamma_{j}  \, v_l , \,  \sB  \, v_l \rangle   \nonumber \linebr  
&= \:  \sum_{v_l \in \Delta^+} \langle  \, v_j \ok v_l  , \,   B\, v_l \,  \rangle  \: = \:  \sum_{v_l \in \Delta^+} \langle  \,  v_j  , \, v_l \ok(  B\, v_l) \,  \rangle    \nonumber \ .  \qedhere
\end{align}
\end{proof}

\section{Proofs for section \ref{SectionBiInvariantConnections}}
\label{AppendixBiInvariantConnections}

\subsection{Bi-invariant Dirac operators}

\begin{proof}[\bf Proof of proposition \ref{PropInducedBiinvariantDiracOperators} and lemma \ref{ActionCartan3FormSpinors}]
Consider first the terms with one gamma matrix in \eqref{DecompositionssD} and \eqref{DecompositionsComplexsD}. We have that $V_j = v_j^\LL$ is left-invariant, so on a unimodular Lie group $\divergence_g V_j = 0$. Moreover, the connections $\nabla^{s, t}$ have traceless non-metricity, i.e. $\wf = \swf = 0$. So the terms with one gamma matrix in \eqref{DecompositionssD} and \eqref{DecompositionsComplexsD} reduce to $\sum\nolimits _j \gamma_j \,  \partial_{v_j^\LL} \psi$, which coincides with the terms with one gamma matrix in the Dirac operators \eqref{DefinitionFamilyBiinvariantDiracOperators}.

The metric part of $\nabla^{s, t}$ is the Cartan-Schouten connection $(\nabla^{s, t})^\mm_{u^\LL} v^\LL = s [u,v]^\LL$, whose Dirac operator is \cite[eq.~(5)]{Agricola2}:
\begin{equation}
\sD^\mm \psi \; = \; \sum\nolimits _j \gamma_j \,  \partial_{v_j^\LL} \psi \: + \:  \tfrac{3}{2} \,s\, H_0 \cdot \psi \ .
\end{equation}
This also agrees with \cite[eq.~(1)]{LaiTeh}, which uses the unordered sum in its formula for $H_0 \cdot \psi$. But $\sD^\mm_r = \sD^\mm$ on the Cartan-Schouten line \cite{Bap5}, so
\eqref{TwoPartssD} and  \eqref{TwoPartsComplexDr} say that $\sD^\mm$ coincides with both $\sD_r$  and $\sD_r^\CC$ at vanishing non-metricity, $t=0$. So formulas \eqref{InducedBiinvariantDiracOperators} are correct at $t=q=0$, and it only remains to check that the contributions of non-metricity match.

Since $\nabla^{s, t}$ has traceless non-metricity, i.e. $\wf = \swf = 0$, proposition \ref{DecompositionssQ} says that the operators $\sQ_0$ and $\sQ_1$ both vanish and that $\sQ_2$ only has terms of degree-3 in products of distinct gamma matrices. The coefficients $H^Q_{ijk}$ of those terms are given in \eqref{ExplicitHQ3Form}, which combined with the expression of non-metricity in \eqref{NonMetricityBiInvariant2} yields
\begin{align}
H^Q_{ijk}\:  &= \:   - \frac{t}{16 \sqrt{3} a} \,  \sum\nolimits_{l, n}  \big\langle     (v_k \ok v_l) \ok v_j  \,  , \,    (( v_l \ok v_n + v_n \ok v_l)  \ok v_n ) \ok v_i  \big\rangle  \nonumber  \linebr 
 &= \:   - \frac{t}{16 \sqrt{3}\,  a} \,  \sum\nolimits_{l} \big\langle     (v_k \ok v_l) \ok v_j  \,  , \,    ( 2\, v_l  + 8\, v_l) \ok v_i  \big\rangle   \nonumber  \linebr 
  &= \:   - \frac{5\, t}{2\, \sqrt{3}} \,  \langle [v_i, v_j], v_k \rangle \ .
\end{align}
The first equality uses that $\{v_j \}$ is a $\langle , \rangle$-orthonormal basis of $\su(3)$; the second equality uses identities \eqref{OkuboIdentity2} and  \eqref{OkuboIdentity3};  the third equality comes from identity \eqref{ContractionIdentityS2}. Hence 
\begin{equation}
\sQ_0 \psi \; = \;\sQ_1 \psi \; = \; 0 \qquad \qquad \ \ \sQ_2 \psi \; = \; - \, \frac{5\, t}{2\, \sqrt{3}}\, H_0 \cdot \psi \ .  \label{BiInvariantsQ}
\end{equation}
At the same time, since  $\wf = \swf = 0$, combining expressions \eqref{ExplicitcQ} and \eqref{ExplicitcQConj} for $\cQ_2$ and $\cQ_2^\ast$ with the non-metricity in \eqref{NonMetricityBiInvariant2}, we get
\begin{align}
\cQ_2 \,w \: &= \;   \frac{t}{2\, \sqrt{3} \,a} \, \sum_{k,l}  \: \langle v_k , w \rangle \; (v_k \ok v_l + v_l \ok v_k)   \ok v_l    \nonumber   \linebr 
&= \;   \frac{t}{2\, \sqrt{3} \,a} \, \sum_{l}  \:  (w \ok v_l + v_l \ok w)   \ok v_l  \nonumber   \linebr 
&= \;   \frac{t}{2\, \sqrt{3}\, a} \:  (2\, w + 8\,  w) \; = \;  \frac{5\, t}{\sqrt{3} \, a} \: w \ , 
\end{align}
for any $w \in \su(3)$,  where again we have used identities \eqref{OkuboIdentity2} and  \eqref{OkuboIdentity3}. Similarly,
\begin{align}
\cQ_2^\ast \,w \: &= \;  \frac{t}{2\, \sqrt{3} \,a} \, \sum_{k,l}  \:  \big\langle (v_k \ok v_l + v_l \ok v_k) \ok v_l , w \big\rangle \; v_k \nonumber  \linebr 
 &= \; \frac{t}{2\, \sqrt{3} \,a} \, \sum_{k}  \:  \langle 10\, v_k , w\rangle \; v_k  \; = \;  \frac{5\, t}{\sqrt{3} \, a} \: w \nonumber   \ .
\end{align}
So the operator $\sQ_2$ of \eqref{DefinitionSelfAdjointOperators} also acts as 
\[
\sQ_2  \begin{bmatrix} \psi^+ \\ \psi^- \end{bmatrix} \: = \: \frac{5\, t}{\sqrt{3} \, a} \,  \begin{bmatrix} \psi^- \\ \psi^+ \end{bmatrix} \ .
\]
Comparing this with expression \eqref{BiInvariantsQ} yields lemma \ref{ActionCartan3FormSpinors}.

Finally, when the expressions of the $\sQ_r$ given in \eqref{BiInvariantsQ} are applied to formulas \eqref{TwoPartssD} and \eqref{TwoPartsComplexDr} for $\sD_r$ and $\sD_r^\CC$, we see that the contributions of non-metricity to the latter operators are exactly those in written in  \eqref{InducedBiinvariantDiracOperators}.
\end{proof}

\subsection{Proving the spectrum theorem}
\label{ProofsForSpectrumTheorem}

The proof of theorem \ref{TheorDecompositionEpimu} proceeds in two steps. First we establish the spectrum of the squared operator $(\sD^{p,q})^2$. After that, we obtain the spectrum of $\sD^{p,q}$. This is a common strategy to find the spectra of Dirac operators. At the end of this section, we also give the proof of  proposition \ref{PropSymmetriesSpectra} about spectral symmetries.

\subsubsection{\bf The spectrum of $(\sD^{p,q})^2 $}

We first establish notation. Write
\begin{equation}
X:= \sum\nolimits _j \gamma_j \,  \partial_{v_j^\LL} \qquad \qquad \ \ Y := H_0 \cdot \   \label{DefinitionXY}
\end{equation}
as operators on the space of spinors. Then we have:
\begin{lemma}
The self-adjoint Dirac operators $\sD^{p,q}$ in \eqref{DefinitionFamilyBiinvariantDiracOperators} satisfy 
\begin{equation}
(\sD^{p, q})^2 \: = \: X^2 \: + \: (p^2 + q^2)\, Y^2  \:+ \: p \, (XY+YX) \: + \: iq \, [X, Y] \, \Gamma_S  \ ,   \label{SquareBiinvariantDirac}
\end{equation}
\end{lemma}

\noindent
The operators $X$ and $Y$ can be related to the $\Delta_\partial$ and $ \Delta_{\cL}$ of \eqref{Laplacians} and lemma \ref{ActionLaplaciansEPiMu}.

\begin{lemma}
\label{LemmaXYIdentities}
The two operators on spinors $X$ and $Y$ satisfy
\begin{equation}
\label{ThreeIdentitiesXY}
X^2 \; = \; 2\, \Delta_{\partial} \: - \: \Delta_{\cL} \: + \: \tfrac{3}{a^2} \qquad \quad
X Y \: + \: Y X \; = \; -\, 2 \, \big(\Delta_{\partial} \: - \: \Delta_{\cL} \: + \: \tfrac{3}{a^2} \big) \qquad \quad
Y^2 \; = \; \tfrac{4}{a^2}  \ .
\end{equation}
Hence, on each subspace $E^\pm_{\pi,\mu}$ of Weyl spinors, they act by scalar multiplication by
\begin{equation}
X^2 \: = \:\tfrac{1}{a^2}\, \big( 2\, \mathrm{Cas}_\pi  -  \mathrm{Cas}_\mu  +  3 \big) \qquad \ 
X Y  +  Y X \:= \: -\, \tfrac{2}{a^2}\,  \big( \mathrm{Cas}_\pi  -   \mathrm{Cas}_\mu  +  3 \big) \qquad \ 
Y^2 \: = \: \tfrac{4}{a^2}  \ . \nonumber
\end{equation}
\end{lemma}
\begin{proof}
The identity for $Y^2$ comes from lemma \ref{ActionCartan3FormSpinors}. Note also that the gamma matrices, the operator $Y$ and the adjoint actions $\mathrm{ad}_{v_l}$ are constant in our trivialization, so they all commute with the derivatives $\partial_{V_j}$. Now we establish the intermediate identities
\begin{equation}
\label{IntermediateXYIdentities}
X^2 \; = \; \Delta_\partial \: + \: 2 \sum\nolimits_l \mathrm{ad}_{v_l}\, \partial_{V_l}  \qquad \qquad  XY + YX \; = \; - \, 4 \sum\nolimits_l \mathrm{ad}_{v_l}\, \partial_{V_l} \ .
\end{equation}
For the first one, split $X^2 = \sum_{j, k} \gamma_j \gamma_k\, \partial_{v_j^\LL} \partial_{v_k^\LL}$ into the terms with $j = k$ and those with $j \neq k$. The former give $\Delta_\partial$, by the standard Clifford relations, while the latter give 
\begin{equation}
\tfrac{1}{2} \sum\nolimits_{j , k} \gamma_j \gamma_k \, \big( \partial_{v_j^\LL} \partial_{v_k^\LL} - \partial_{v_k^\LL} \partial_{v_j^\LL} \big)  = \tfrac{1}{2} \sum\nolimits_{j , k} \gamma_j \gamma_k \, \partial_{[v_j , v_k]^\LL}  \ . \nonumber
\end{equation}
But, on $S^+$, the Okubo model \eqref{TraditionalCliffordMultiplication} of Clifford multiplication says that
\begin{align}
\tfrac{1}{2} \sum\nolimits_{j , k} \gamma_j \gamma_k \, \partial_{[v_j , v_k]^\LL} \psi^+  \; &= \;  -  \tfrac{1}{2} \sum\nolimits_{j, k} ( v_j \ok  \partial_{[v_k , v_j]^\LL}  \psi^+ )  \ok v_k  \linebr
&= \;  -  \tfrac{1}{2} \sum\nolimits_{j, k, l} ( v_j \ok  \partial_{v_l^\LL}  \psi^+ )  \ok v_k  \; \langle [v_k , v_j], v_l \rangle  \nonumber   \linebr
&=  \;  \tfrac{1}{2} \sum\nolimits_{k, l} ( [v_k, v_l] \ok   \partial_{v_l^\LL}  \psi^+ )  \ok v_k  \; =\;    2 \sum\nolimits_{l}  [ v_l ,   \partial_{v_l^\LL}  \psi^+ ]  \ ,  \nonumber   
\end{align}
where the third equality uses the $\mathrm{ad}$-invariance of $\langle , \rangle$ and the last equality uses identity \eqref{ImportantIdentityOkubo1}. This establishes the formula for $X^2$ in \eqref{IntermediateXYIdentities} on the chiral bundle $S^+$. A similar calculation show that it also holds on $S^-$.

Moreover, using the simple formula in lemma \ref{ActionCartan3FormSpinors} for the action of $Y$ and again the Okubo model \eqref{TraditionalCliffordMultiplication} of Clifford multiplication, we obtain
\begin{align}
(XY + YX) \psi^+\: =\: -\tfrac{2}{a}  \sum\nolimits_j - (\partial_{v_j^\LL }\psi^+) \ok v_j  + v_j \ok  \partial_{v_j^\LL }\psi^+  \:= \: -4 \, \sum\nolimits_{j}  [ v_j ,   \partial_{v_j^\LL}  \psi^+ ]  \ ,  \nonumber
\end{align}
as desired. A similar calculation yields the same result on $S^-$, so we also get the formula for $XY + YX$ in \eqref{IntermediateXYIdentities}.

Finally, note that these identities \eqref{IntermediateXYIdentities} imply lemma \ref{LemmaXYIdentities} once we prove that
\[
2 \sum\nolimits_{j} \:  [ v_j ,   \partial_{v_j^\LL}  \psi^+ ]  \; = \;  \Delta_{\partial} \: - \: \Delta_{\cL} \: + \: \tfrac{3}{a^2} \ .
\] 
This equality holds because, by \eqref{KLDerivativesInvariant}, $\cL_{v_j^\LL} = \partial_{v_j^\LL} + \mathrm{ad}_{v_j}$ with commuting summands. So 
$$
- \Delta_{\cL} \: = \: \sum\nolimits_j \cL_{v_j^\LL}^2 \; =\; \sum\nolimits_j (\partial_{v_j^\LL}^2 \:+\: 2 \, \mathrm{ad}_{v_j} \partial_{v_j^\LL} \:+ \: \mathrm{ad}_{v_j}^2 )\; = \; - \Delta_{\partial} \:+\: 2 \sum\nolimits_j \mathrm{ad}_{v_j} \partial_{v_j^\LL} \: - \: \tfrac{3}{a^2} \ , 
$$
where we have used the definitions of $\Delta_{\cL}$ and $\Delta_{\partial}$, and the Casimir $\sum_j \mathrm{ad}_{v_j}^2 = -\frac{3}{a^2}$ from \cite[eq.~(A.7)]{Bap5}.
\end{proof}

\noindent
Among the different operators appearing in $(\sD^{p,q})^2$ in expression \eqref{SquareBiinvariantDirac}, only $i[X,Y]$ still needs an explicit description. That is the point of the next lemma.

\begin{lemma}
\label{LemmaXYIdentities2}
The operator $i[X,Y]$ is formally self-adjoint and preserves the subspaces $E^\pm_{\pi,\mu}$ of Weyl spinors. Its eigenvalues in those subspaces are in the set $\{ \pm \tfrac{8}{a^2}\, q_{\pi, \mu} \}$ defined by \eqref{DefinitionqPiMu}. Denoting by $n_{\pi,\mu}^{\pm, \varepsilon}$ the multiplicity of the eigenvalue $\varepsilon\, \tfrac{8}{a^2}\, q_{\pi, \mu}$ inside $E^\pm_{\pi,\mu}$, with $\varepsilon = \pm$, we have that $n_{\pi,\mu}^{\pm, \varepsilon} =  n_{\pi,\mu}^{\mp, -\varepsilon}$. Moreover, the conjugate representation spaces $E^\pm_{\pi^\ast,\mu^\ast}$ have eigenspaces of $i[X,Y]$ with $q_{\pi^\ast,\mu^\ast} = q_{\pi, \mu}$ and $n_{\pi^\ast,\mu^\ast}^{\pm, \varepsilon} = n_{\pi,\mu}^{\pm, - \varepsilon}$.
\end{lemma}
\begin{proof}
The operator $X = \sum\nolimits _j \gamma_j \,  \partial_{v_j^\LL}$ is the Dirac operator of a connection with traceless torsion, so it is formally self-adjoint \cite{FS79, Agricola, Bap5}. It anti-commutes with $\Gamma_S$ and, by \eqref{DirectionalDerivativesPeterWeyl}, clearly preserves the spaces $E_{\pi,\mu}$ of spinors. The operator $Y = H_0 \cdot $ is a sum of products of three distinct gamma matrices, hence it is self-adjoint. It also anti-commutes with $\Gamma_S$ and, by lemma \ref{ActionCartan3FormSpinors}, preserves the spaces $E_{\pi,\mu}$. Thus $i[X,Y]$ must be a formally self-adjoint operator that preserves the $E_{\pi,\mu}$ and commutes with $\Gamma_S$. Hence it has real eigenvalues and actually preserves the subspaces $E^\pm_{\pi,\mu}$ of Weyl spinors. 

Now, lemma \ref{LemmaXYIdentities} says that the operators $X^2$, $Y^2$ and $XY+YX$ act on the subspaces $E^\pm_{\pi,\mu}$ by scalar multiplication. In particular, they commute with each other and with $X$ and $Y$. So we have the identities
\[
[X,Y]^2 \: = \:  XYXY \:- \: 2\,X^2Y^2 \:+  \:YXYX  \: = \: (XY+YX)^2 \:- \: 4\, X^2 \, Y^2 \ .
\]
On each subspace $E^\pm_{\pi,\mu}$, the formulas of lemma \ref{LemmaXYIdentities} then imply that
\begin{equation}
(i[X,Y])^2 \: = \:  -\tfrac{4}{a^4} \, \big( \mathrm{Cas}_\pi  -   \mathrm{Cas}_\mu  +  3 \big)^2 \:+ \: \tfrac{16}{a^4}\, \big( 2\, \mathrm{Cas}_\pi  -  \mathrm{Cas}_\mu  +  3 \big)  \: = \:   \tfrac{64}{a^4}\, q_{\pi, \mu}^2 \ ,
\end{equation}
where the last equality uses the definition \eqref{DefinitionqPiMu} of the constant $q_{\pi, \mu}$. But the operator $i[X,Y]$ has real eigenvalues, as observed previously, so $q_{\pi, \mu}^2$ must be real and non-negative, and hence so is its square root $q_{\pi, \mu}$ in \eqref{DefinitionqPiMu}. This shows that the eigenvalues of $i[X,Y]$ on each subspace $E^\pm_{\pi,\mu}$ belong to the set of real numbers $\{ \pm \tfrac{8}{a^2}\, q_{\pi, \mu} \}$. The multiplicity of $ \varepsilon\, \tfrac{8}{a^2}\, q_{\pi, \mu}$ inside $E^\pm_{\pi,\mu}$ is the same as the multiplicity of $ - \varepsilon\, \tfrac{8}{a^2}\, q_{\pi, \mu}$ inside $E^\mp_{\pi,\mu}$ because $i[X,Y]$ anti-commutes with the operator $Y$ of \eqref{ExpressionActionCartan3FormSpinors}, which exchanges chiralities. In fact, using that $Y^2$ is a scalar, we have
\begin{equation}
[X, Y] Y \: =\: X Y^2 - YXY\: =\: Y^2 X  - YXY\: =\: - Y [X, Y] \ .    \label{AntiCommutationXYX}
\end{equation}
We still have to prove the assertions about the conjugate representations. Consider the conjugation automorphism $j_+$ of the spinor bundle, as described in section \ref{SectionSpinorConjugations}. It commutes with the real Dirac operators of metric connections, by lemma \ref{LemmaConjugationRealConnectionsDirac}, so it commutes with $X$. It commutes with Clifford multiplication, by  \eqref{CPConjugationsSU3}, so it commutes with $Y$. Since $j_+$ is also conjugate-linear, we conclude that it anti-commutes with $i[X,Y]$. 

From the explicit expression \eqref{ExplicitSpinorConjugations}, it is also clear that $j_+$ conjugates all the representations of $\SU(3)$, so it maps the subspace $E_{\pi,\mu}$ to $E_{\pi^\ast,\mu^\ast}$. Hence we must have $q_{\pi, \mu} = q_{\pi^\ast,\mu^\ast}$ and the eigenspinors of $i[X,Y]$ in $E_{\pi,\mu}$ with eigenvalue $\pm \tfrac{8}{a^2}\,  q_{\pi, \mu}$ are mapped by $j_+$ to eigenspinors of the same operator in $E_{\pi^\ast,\mu^\ast}$ with opposite eigenvalue $\mp  \tfrac{8}{a^2}\,  q_{\pi, \mu}$. Since $j_+$ is invertible, the multiplicities are preserved in this exchange, i.e. $n_{\pi^\ast,\mu^\ast}^{\pm, \varepsilon} = n_{\pi,\mu}^{\pm,  - \varepsilon}$.
\end{proof}

\noindent
Bringing the preceding lemmas together, we now have better understanding of the action of $(\sD^{p,q})^2$ on the spaces $E_{\pi, \mu}$.

\begin{proposition}
\label{RestrictedActionSquaredBiinvariantDirac}
Let $E^{\pm, \varepsilon}_{\pi, \mu}$ denote the subspace of $E^\pm_{\pi, \mu}$ in which the operator $i [X, Y]$ acts as scalar multiplication by $\varepsilon \, \frac{8}{a^2}\, q_{\pi, \mu}$. Then, for any Weyl spinor $\psi^\pm$ in $E^{\pm, \varepsilon}_{\pi, \mu}$, we have
\[
(\sD^{p, q})^2 \, \psi^\pm \; = \;  \frac{4}{a^2} \, \big[ \, (p -  p_{\pi, \mu} )^2 \: + \:  (q \pm  \varepsilon \, q_{\pi, \mu} )^2  \,\big] \, \psi^\pm \ .
\]
\end{proposition}
\begin{proof}
Combining expression \eqref{SquareBiinvariantDirac} for the square of $\sD^{p, q}$ with the results of lemmas \ref{LemmaXYIdentities} and \ref{LemmaXYIdentities2}, and using definitions \eqref{DefinitionpPiMu} of the constants $p_{\pi, \mu}$ and $q_{\pi, \mu}$, we calculate
 \begin{align}
(\sD^{p, q})^2  \: &= \:  \tfrac{1}{a^2}\, \mathrm{Cas}_\pi  \, +  \, \tfrac{4}{a^2}\, p_{\pi, \mu}  \,+ \,  \tfrac{4}{a^2} (p^2 + q^2)\, - \,\tfrac{8}{a^2}\, p \, p_{\pi, \mu}\, \pm \,\varepsilon \, \tfrac{8}{a^2}\, q\,  q_{\pi, \mu}  \nonumber \linebr
&=  \: \tfrac{4}{a^2} (p -  p_{\pi, \mu} )^2 \, +\,  \tfrac{4}{a^2} (q \pm \varepsilon \, q_{\pi, \mu} )^2 \, +\, \tfrac{1}{a^2}\, \mathrm{Cas}_\pi \, + \, \tfrac{4}{a^2}\,( p_{\pi, \mu} - p_{\pi, \mu}^2 -  q^2_{\pi, \mu} )  \nonumber \linebr
&=  \: \tfrac{4}{a^2} (p -  p_{\pi, \mu} )^2  \,+\,  \tfrac{4}{a^2} (q \pm \varepsilon \, q_{\pi, \mu} )^2  \ .
\end{align}
The first equality also uses that $\Gamma_S \, \psi^\pm = \pm \psi^\pm$, while the last equality follows from identity \eqref{Identitypq}. This construction using the eigenspaces $E^{\pm, \varepsilon}_{\pi, \mu}$ of $i[X,Y]$ yields all the eigenspinors of $(\sD^{p, q})^2$ because the chiral subspaces $E^\pm_{\pi, \mu}$ are the direct sum of the two $E^{\pm, \varepsilon}_{\pi, \mu}$ for $\varepsilon = \pm$, when $q_{\pi, \mu} \neq 0$, while $E^{\pm, +}_{\pi, \mu} = E^{\pm, -}_{\pi, \mu} = E^\pm_{\pi, \mu}$ when $q_{\pi, \mu} = 0$.
\end{proof}

\vspace{.3cm}

\begin{corollary}
\label{EigenspacesSquareBiinvariantDirac}
When $q_{\pi, \mu} \neq 0$, the space of spinors $E_{\pi, \mu}$ decomposes as a sum 
\[
E_{\pi, \mu} = U^{+}_{\pi, \mu} \oplus U^{-}_{\pi, \mu} 
\]
of two eigenspaces of $(\sD^{p, q})^2$ with respective eigenvalues $\frac{4}{a^2} \, [  (p -  p_{\pi, \mu} )^2  +   (q \pm   q_{\pi, \mu} )^2   ]$. These eigenspaces are preserved by the chirality operator $\Gamma_S$, independent of $p,q$, but one may be zero. With the notation in lemmas \ref{LemmaXYIdentities2} and \ref{RestrictedActionSquaredBiinvariantDirac}, we have that $U^\pm_{\pi, \mu} := E^{+, \pm}_{\pi, \mu} \oplus E^{-, \mp}_{\pi, \mu}$ has dimension $2\, n^{+,\pm}_{\pi,\mu}$. When $q_{\pi, \mu} = 0$, the full $E_{\pi, \mu}$ is an eigenspace of $(\sD^{p, q})^2$ with associated eigenvalue $\frac{4}{a^2} \, [ \, (p -  p_{\pi, \mu} )^2  +  q^2   \, ]$.
\end{corollary}
\begin{proof}
The assertions follow directly from proposition \ref{RestrictedActionSquaredBiinvariantDirac}. Observe only that, due to the identities of multiplicities in lemma \ref{LemmaXYIdentities2}, the dimension of each eigenspace $U^\pm_{\pi, \mu} := E^{+, \pm}_{\pi, \mu} \oplus E^{-, \mp}_{\pi, \mu}$ is $ n_{\pi, \mu}^{+, \pm} + n_{\pi, \mu}^{-, \mp} = 2\,  n_{\pi, \mu}^{+, \pm}$.
\end{proof}

\subsubsection{\bf The spectrum of $\sD^{p,q}$}

Having described the spectrum of $(\sD^{p,q})^2$, the next step is describing the spectrum of  $\sD^{p,q}$. For that we can use the relations between those two spectra for general Dirac operators (lemma \ref{LemmaGradedDecomposition}). But first we have to understand in detail what subspaces of $E_{\pi, \mu}$ are preserved and exchanged by the operator $\sD^{p,q}$.

\begin{lemma}
\label{LemmaDPreservesUeps}
With the notation of lemma \ref{RestrictedActionSquaredBiinvariantDirac}, the two subspaces of $E_{\pi, \mu}$ defined by
\[
U^\varepsilon_{\pi, \mu} \: := \: E^{+, \varepsilon}_{\pi, \mu} \oplus E^{-,  -\varepsilon}_{\pi, \mu} \ , \qquad \qquad  \varepsilon = \pm  \ , 
\]
are the eigenspaces with eigenvalue $\varepsilon \frac{8}{a^2} \, q_{\pi,\mu}$ of the operator $i [X, Y] \Gamma_S$ restricted to $E_{\pi, \mu}$. The operator $\sD^{p,q}$ preserves the $U^\varepsilon_{\pi, \mu}$ and maps $E^{\pm,\varepsilon}_{\pi,\mu}$ into $E^{\mp,-\varepsilon}_{\pi,\mu}$.  All these subspaces are independent of the parameters $p,q$.
\end{lemma}
\begin{remark}
 Lemma \ref{LemmaXYIdentities2} guarantees that the eigenvalues of $i [X, Y] \Gamma_S$ restricted to $E_{\pi, \mu}$ are in the subset $\{ \pm \frac{8}{a^2}\, q_{\pi,\mu} \}$, but it does not guarantee that the two values are attained. If $q_{\pi, \mu} \neq 0$ and only one eigenvalue exists, then one of the spaces $U^\varepsilon_{\pi, \mu}$ will be zero, while the other will coincide with the whole $E_{\pi, \mu}$. 
\end{remark}
\begin{proof}
By lemma \ref{LemmaXYIdentities2}, $i[X,Y]$ is self-adjoint on $E^\pm_{\pi,\mu}$ with eigenvalues in $\{ \pm \frac{8}{a^2}\, q_{\pi,\mu} \}$, so $E^\pm_{\pi,\mu} = E^{\pm,+}_{\pi,\mu} \oplus E^{\pm,-}_{\pi,\mu}$ when $q_{\pi,\mu} \neq 0$. Since $\Gamma_S$ acts on $E^{\pm,\varepsilon}_{\pi,\mu}$ as $\pm 1$, the operator $i[X,Y]\, \Gamma_S$ acts on both $E^{+,\varepsilon}_{\pi,\mu}$ and $E^{-,-\varepsilon}_{\pi,\mu}$ as multiplication by $\varepsilon\, \frac{8}{a^2}\, q_{\pi,\mu}$. This proves the first statement. When $q_{\pi,\mu} = 0$, both spaces $U^\varepsilon_{\pi, \mu}$ are $E_{\pi,\mu}$ by convention, and $i[X,Y]$ vanishes there.

For the second statement, recall from the proof of lemma \ref{LemmaXYIdentities2} that $\sD^{p, q}$ preserves $E_{\pi,\mu}$ and maps $E^\pm_{\pi,\mu}$ into $E^\mp_{\pi,\mu}$, because it anti-commutes with $\Gamma_S$.  In particular, when $q_{\pi,\mu} = 0$, we have $E^{\pm,\varepsilon}_{\pi,\mu} = E^\pm_{\pi,\mu}$ and $U^\varepsilon_{\pi,\mu} = E_{\pi,\mu}$ by convention, and there is nothing more to prove. So now we assume that $q_{\pi,\mu} \neq 0$.

Recall that $\sD^{p,q} = X + pY + iq\, Y\Gamma_S$. In \eqref{AntiCommutationXYX} we have observed that $Y$ anti-commutes with $i[X,Y]$, because $Y^2$ acts as a scalar in $E_{\pi,\mu}$. But lemma \ref{LemmaXYIdentities} says that $X^2$ also acts as a scalar in $E_{\pi,\mu}$, so a similar argument shows that $X$ anti-commutes with $i[X,Y]$. Moreover, $\Gamma_S$ anti-commutes with both $X$ and $Y$, so it commutes with $i[X,Y]$, and hence $Y\Gamma_S$ anti-commutes with $i[X,Y]$. Thus, the whole $\sD^{p, q}$ anti-commutes with $i[X,Y]$ on $E_{\pi,\mu}$. But $\sD^{p, q}$ also anti-commutes with $\Gamma_S$, and hence we conclude that $\sD^{p, q}$ commutes with $i[X,Y] \Gamma_S$ on $E_{\pi,\mu}$. This implies that $\sD^{p, q}$ preserves the eigenspaces $U^\varepsilon_{\pi, \mu}$ of $i[X,Y] \Gamma_S$. Since $\sD^{p, q}$ also exchanges chiralities, it must map the two chiral components $E^{+,\varepsilon}_{\pi,\mu}$ and $E^{-, -\varepsilon}_{\pi,\mu}$ of those eigenspaces into each other.
\end{proof}

\noindent
Now we can apply the  general relations between the eigenspaces of $(\sD^{p,q})^2$ and  $\sD^{p,q}$.

\begin{lemma}
\label{LemmaGradedDecomposition}
Let $V$ be a finite-dimensional space of spinors preserved by $\sD$ and the chiral operator $\Gamma_S$. Let $\{\nu_k \geq 0\}$ be the distinct eigenvalues of $\sD^2$ in $V$. Then there is an orthogonal decomposition
\begin{equation}
V \;=\; \bigoplus\nolimits_k \, U^+_k \oplus  U^-_k \ , \label{DecompositionVEigenspinors}
\end{equation}
such that $\sD$ acts on $U^\pm_k$ through scalar multiplication by $\pm \sqrt{\nu_k}$. The subspaces $U^+_k$ with positive eigenvalue are mapped isomorphically by $\Gamma_S$ onto the respective $U^-_k$. When the two chiral components of the kernel of $\sD^2$ have the same (positive) dimension, also the subspace $U^+_{k_0}$ with zero eigenvalue can be chosen to map isomorphically onto $U^-_{k_0}$ by $\Gamma_S$.
\end{lemma}
\begin{proof}
Since $\sD$ preserves $V$, is formally self-adjoint and anti-commutes with $\Gamma_S$, the usual arguments about Dirac operators in even dimension \cite{Bourguignon, LM} say that $V$ can be decomposed as a finite, orthogonal sum of the form
\[
V = \bigoplus\nolimits_{k=-j}^{j} V_k \ ,
\]
where the $V_k$ are $\sD$-eigenspaces associated with distinct eigenvalues $\lambda_k$, which satisfy $ \lambda_{k} > 0$ for $k>0$, and $\lambda_{-k} = - \lambda_{k}$, and $\dim V_{-k} = \dim V_k$. Moreover, $\Gamma_S$ preserves $V_0$ and maps $V_k$ isomorphically onto $V_{-k}$ for $k>0$. Since $V_k$ is then also an eigenspace of $\sD^2$ with eigenvalue $\lambda_k^2$, it is enough to define $U_k^\pm :=  V_{\pm k}$ for $1\leq k \leq j$, and $U_0^+ := V_0$, and $U_0^- := \{0 \}$ to obtain the desired decomposition \eqref{DecompositionVEigenspinors}. 

Now decompose $V_0 = V_0^+ \oplus V_0^-$ into its chiral components. When these two components have the same dimension, it is possible to choose orthogonal bases $\{\varphi^\pm_l \}$ of $V_0^\pm$ with the same number of elements. Then the spans of the spinors $\{ \tfrac{1}{\sqrt{2}}( \varphi^+_l + \varphi^-_l ) \}$ and $\{ \tfrac{1}{\sqrt{2}}( \varphi^+_l - \varphi^-_l ) \}$ define two subspaces $U^+_0$ and $U^-_0$ of $V_0$ that are mapped isomorphically by $\Gamma_S$ and satisfy $V_0 = U^+_0 \oplus U^-_0$, as desired. This choice of subspaces $U^\pm_0$ is not canonical.
\end{proof}

\noindent
Next is a short, technical lemma that will be needed in the final proof of the spectra theorem \ref{TheorDecompositionEpimu}.

\begin{lemma}
\label{LemmaSelfConjugatePairs}
Let $(\pi, \mu) = (\pi^\ast, \mu^\ast)$ be a self conjugate pair of irreducible representations of $\SU(3)$. Then $\pi = V_{(j,j)}$ and $\mu = V_{(l,l)}$ for some integers $ j, l \geq 0$ and the constant $q_{\pi,\mu}$ in \eqref{DefinitionqPiMu} satisfies 
\[
q_{\pi,\mu} \: =\: 0 \qquad \Longleftrightarrow \qquad j \: =\: l \pm 1 \ .
\]
If this condition is satisfied and $\mu$ is an irreducible component of $\pi \otimes \mathrm{ad}_\CC$, as in \eqref{DefinitionEpimu}, the dimension of the corresponding space of spinors $E_{\pi,\mu}$ is a positive multiple of $16$.
\end{lemma}
\begin{proof}
Since $V_{(k,l)}^\ast = V_{(l,k)}$, the self-conjugate irreducible representations of $\SU(3)$ are the $V_{(k,k)}$. So we have that $\pi = V_{(j,j)}$ and $\mu = V_{(l,l)}$ for some integers $l, j \geq 0$. In this case formulas \eqref{CasimirSU3} specialize to $\mathrm{Cas}_{(l,l)} = (l+1)^2 - 1$ and $\dim V_{(l,l)} = (l+1)^3$. Then the expression for $q_{\pi,\mu}^2$ coming from definition \eqref{DefinitionqPiMu} can be factorized as
\[
16\, q_{\pi,\mu}^2 \; = \; [ 1 - (j- l)^2 ] \, [ (j + l +2)^2 - 1] \ .
\]
The second factor is strictly positive, hence $q_{\pi,\mu} = 0$ if and only if $l = j \pm 1$.

Now suppose that $q_{\pi,\mu} = 0$. Definition \eqref{DefinitionEpimu} implies that $\dim E^\pm_{\pi,\mu}$ is equal to the positive integer $(\dim \pi)(\dim \mu)\, m_{\pi,\mu}$. Hence
\[
\dim E_{\pi,\mu} \; = \; 2\, (j+1)^3 (l+1)^3\, m_{\pi,\mu} \ .
\]
But the condition $l = j \pm 1$ guarantees that either $j+1$ or $l+1$ is an even number, and so its cube is divisible by $8$. Therefore, $\dim E_{\pi,\mu}$ is a multiple of $16$.
\end{proof}

\noindent
And finally we can conclude the proof of the spectra theorem of $\sD^{p,q}$.

\begin{proof}[\bf Proof of theorem \ref{TheorDecompositionEpimu}]
Abbreviate $\sD := \sD^{p,q}$. The proof applies lemma \ref{LemmaGradedDecomposition} to subspaces of $E_{\pi,\mu}$ on which, by corollary \ref{EigenspacesSquareBiinvariantDirac}, $\sD^2$ acts as a single scalar.

Suppose first that $q_{\pi,\mu} \neq 0$, and fix $\varepsilon = \pm$. The space $U^{\varepsilon}_{\pi,\mu} = E^{+,\varepsilon}_{\pi,\mu} \oplus E^{-,-\varepsilon}_{\pi,\mu}$ is preserved by $\Gamma_S$ and also by $\sD$, from lemma \ref{LemmaDPreservesUeps}. Its chiral components have the same dimension $n^{+,\varepsilon}_{\pi,\mu} = n^{-,-\varepsilon}_{\pi,\mu}$, by lemma \ref{LemmaXYIdentities2}, so we have $\dim U^{\varepsilon}_{\pi,\mu} = 2 \, n^{+,\varepsilon}_{\pi,\mu}$. By corollary \ref{EigenspacesSquareBiinvariantDirac}, $\sD^2$ acts on it as multiplication by $(\lambda^{+,\varepsilon}_{\pi,\mu})^2$.
Therefore lemma \ref{LemmaGradedDecomposition} applies to $V = U^{\varepsilon}_{\pi,\mu}$, including in the case $\lambda^{+,\varepsilon}_{\pi,\mu} = 0$. It gives an orthogonal decomposition
\[
U^{\varepsilon}_{\pi,\mu} \; = \; U^{+,\varepsilon}_{\pi,\mu} \oplus U^{-,\varepsilon}_{\pi,\mu}
\]
such that $\sD$ acts on $U^{\pm,\varepsilon}_{\pi,\mu}$ as multiplication by $\lambda^{\pm,\varepsilon}_{\pi,\mu}$ and $\Gamma_S$ maps $U^{\pm,\varepsilon}_{\pi,\mu}$ isomorphically onto $U^{\mp,\varepsilon}_{\pi,\mu}$. If $U^{\varepsilon}_{\pi,\mu} = 0$, both summands are zero. Since $E_{\pi,\mu} = U^+_{\pi,\mu} \oplus U^-_{\pi,\mu}$ by the corollary, we obtain the decomposition of $E_{\pi,\mu}$ into four subspaces. Because $\Gamma_S$ exchanges $U^{+,\varepsilon}_{\pi,\mu}$ and $U^{-,\varepsilon}_{\pi,\mu}$, each of them has dimension $\dim U^{\pm,\varepsilon}_{\pi,\mu} = \tfrac{1}{2} \dim U^{\varepsilon}_{\pi,\mu} = n^{+,\varepsilon}_{\pi,\mu}$. But then
\[
\dim U_{\pi, \mu}^{\pm, \varepsilon} \, + \, \dim U_{\pi, \mu}^{\pm, - \varepsilon} \; = \; n^{+,+}_{\pi,\mu} + n^{+,-}_{\pi,\mu} \; = \; \dim E^+_{\pi,\mu} \; = \; \tfrac{1}{2} \dim E_{\pi,\mu} \ ,
\]
where the second equality uses that $n^{+,\pm}_{\pi,\mu} = \dim E^{+, \pm}_{\pi,\mu}$, by the definitions in lemmas \ref{LemmaXYIdentities2} and \ref{RestrictedActionSquaredBiinvariantDirac}.
Finally, for a self-conjugate pair we have $n^{+,\varepsilon}_{\pi,\mu} = n^{+,\varepsilon}_{\pi^\ast,\mu^\ast}$, but also $n^{+,\varepsilon}_{\pi^\ast,\mu^\ast} = n^{+,-\varepsilon}_{\pi,\mu}$ by lemma \ref{LemmaXYIdentities2}. Hence $n^{+,\varepsilon}_{\pi,\mu} = n^{+,-\varepsilon}_{\pi,\mu}$, and the four subspaces have equal dimensions. This finishes the proof in the case $q_{\pi,\mu} \neq 0$.

Suppose now that $q_{\pi,\mu} = 0$. Then the eigenvalues satisfy $\lambda^{\pm,+}_{\pi,\mu} = \lambda^{\pm,-}_{\pi,\mu}$, and by corollary  \ref{EigenspacesSquareBiinvariantDirac} the square $\sD^2$ acts on all of $E_{\pi,\mu}$ as multiplication by $(\lambda^{+,+}_{\pi,\mu})^2$. The chiral components $E^\pm_{\pi,\mu}$ have the same dimension, by \eqref{DefinitionEpimu}. So lemma \ref{LemmaGradedDecomposition} applied to $V = E_{\pi,\mu}$ gives an orthogonal decomposition $E_{\pi,\mu} = U^+ \oplus U^-$ such that $\sD$ acts on $U^\pm$ as $\lambda^{\pm,+}_{\pi,\mu}$ and $\Gamma_S$ maps $U^\pm$ isomorphically onto $U^\mp$. In particular we have $\dim U^\pm = \tfrac{1}{2} \dim E_{\pi,\mu}$. Now choose an arbitrary decomposition $U^+ = U^{+,+}_{\pi,\mu} \oplus U^{+,-}_{\pi,\mu}$ and define $U^{-,\varepsilon}_{\pi,\mu} := \Gamma_S\, U^{+,\varepsilon}_{\pi,\mu} \subset U^-$. Since $\Gamma_S$ is invertible, these four subspaces have all the stated properties, with $\dim U_{\pi, \mu}^{\pm, +} + \dim U_{\pi, \mu}^{\pm, -} = \dim U^\pm = \tfrac{1}{2} \dim E_{\pi,\mu}$.

Finally, for a self-conjugate pair with $q_{\pi,\mu} = 0$, it remains to show that $\dim E^+_{\pi,\mu} = \dim U^+$ is even, so that we can take $\dim U^{+,+}_{\pi,\mu} = \dim U^{+,-}_{\pi,\mu}$ in the arbitrary decomposition described above. This follows from lemma \ref{LemmaSelfConjugatePairs}, which guarantees that $\dim E^+_{\pi,\mu} =  \tfrac{1}{2} \dim E_{\pi,\mu}$ is a positive multiple of 8.
\end{proof}

\subsubsection{\bf Hearing non-metricity}

\begin{proof}[\bf Proof of proposition \ref{PropHearingNonMetricity}]
When $q= 0$ the numbers $\lambda_{\pi, \mu}^{\pm, \varepsilon}$ and $\lambda_{\pi, \mu}^{\pm, - \varepsilon}$  coincide, by \eqref{EigenvaluesBiinvariantDirac}. So their attached integers contribute to the multiplicity of the same eigenvalue with $r_{\pi, \mu}^{\pm, \varepsilon} + r_{\pi, \mu}^{\pm, - \varepsilon} = \dim E^+_{\pi, \mu}$, by \eqref{MultiplicitiesEigenvalues}. 

When additionally $(\pi , \mu) \neq (\pi^\ast, \mu^\ast)$ as representations, the two spaces $E_{\pi^\ast, \mu^\ast} \neq E_{\pi, \mu}$ appear in the Peter-Weyl sum and contribute to the spectrum. But corollary \ref{SpectrumBiinvariantDirac} says that conjugates contribute to the same eigenvalues with integers
\[
r_{\pi^\ast, \mu^\ast}^{\pm, \varepsilon} + r_{\pi^\ast, \mu^\ast}^{\pm, - \varepsilon} = r_{\pi, \mu}^{\pm,  -\varepsilon} + r_{\pi, \mu}^{\pm, \varepsilon} = \dim E^+_{\pi, \mu} \ .
\]
So the joint contribution of the two pairs $(\pi , \mu)$ and $(\pi^\ast, \mu^\ast)$ to the multiplicity of each of the eigenvalues $\lambda_{\pi, \mu}^{+,+}$ and $\lambda_{\pi, \mu}^{-,+}$ amounts to $2 \, \dim E^+_{\pi, \mu}$, which is even.

When instead $(\pi , \mu) = (\pi^\ast, \mu^\ast)$ as representations, only the single space $E_{\pi, \mu}$ appears in the Peter-Weyl sum. But theorem \ref{TheorDecompositionEpimu} then says that the four numbers $r_{\pi, \mu}^{\pm, \varepsilon} = \dim U_{\pi, \mu}^{\pm, \varepsilon} $ are all equal. In particular the contribution $ r_{\pi, \mu}^{\pm,  \varepsilon} + r_{\pi, \mu}^{\pm, - \varepsilon}$ to the eigenvalue $\lambda_{\pi, \mu}^{\pm, \varepsilon} = \lambda_{\pi, \mu}^{\pm, - \varepsilon}$ is also an even number.

This shows that, when $q= 0$, the different contributions to the multiplicity of an eigenvalue of $\sD^{p,q}$ always come as even numbers, and hence the total multiplicity of each eigenvalue must be even.

Now let $q \neq 0$. By the table of proposition \ref{PropRepresentationsTensorDecomposition}, the value $4 p_{\pi,\mu} = 3$ occurs only in the last two rows. In that case $4\sqrt{3}\, q_{\pi,\mu} = \sqrt{9 + 12 \, \mathrm{Cas}_\pi} = 5$ forces the value $\mathrm{Cas}_\pi = \frac{4}{3}$, which only occurs when $(k,l)$ equals $(0, 1)$ or $(1,0)$, by formula \eqref{CasimirSU3}. Thus, the representation pairs $(V_{(1,0)}, V_{(1,0)})$ and $(V_{(0,1)}, V_{(0,1)})$ are the only $(\pi,\mu)$ such that $E_{\pi, \mu}$ appears in the Peter-Weyl sum and $(p_{\pi,\mu}, q_{\pi,\mu}) =  (\tfrac{3}{4},  \tfrac{5}{4\sqrt{3}} )$. Moreover, for these two conjugate pairs we have $m_{\pi,\mu} =1$, by the table of proposition \ref{PropRepresentationsTensorDecomposition}, and also $\dim \pi = \dim \mu = 3$. So corollary \ref{SpectrumBiinvariantDirac} says that their joint contribution to the multiplicity of the eigenvalues \eqref{Mult9Eigenvalues} is
\[
r_{\pi, \mu}^{\pm, \varepsilon} \, +\, r_{\pi^\ast, \mu^\ast}^{\pm,  \varepsilon} \: = \: r_{\pi, \mu}^{\pm, \varepsilon} \, +\, r_{\pi, \mu}^{\pm, - \varepsilon} \: = \: 9 \ .
\]
Now we need to prove that, generically, no other pairs $(\pi',\mu')$ contribute to the same eigenvalues \eqref{Mult9Eigenvalues}. We prove for the eigenvalue $\xi_{+, -}$, the other cases are similar. Let $d_{p,q} = \tfrac{a}{2} |\xi_{+, -}|$ denote the distance in the plane from $(p,q)$ to the point $(\tfrac{3}{4}, \tfrac{5}{4\sqrt{3}} )$. Any pair $(\pi',\mu')$ that contributes to the same eigenvalue $\xi_{+,-}$ and is different from the previous two pairs must have a $(p_{\pi',\mu'},   \pm q_{\pi',\mu'}) \neq (\tfrac{3}{4},   \tfrac{5}{4\sqrt{3}} )$ lying on the circle of radius $d_{p,q}$ centred at $(p,q)$ passing through $(\tfrac{3}{4}, \tfrac{5}{4\sqrt{3}} )$. As the parameter point $(p,q)$ is changed, these circles sweep the entire space of circles on the plane passing through $(\tfrac{3}{4},  \tfrac{5}{4\sqrt{3}} )$. For generic values of $(p,q)$, these circles do not pass through any other points $(p_{\pi',\mu'}, \pm  q_{\pi',\mu'}) \neq (\tfrac{3}{4},   \tfrac{5}{4\sqrt{3}} )$ on the plane because only a finite set of such representation points exists in any bounded region. This holds due to identity \eqref{Identitypq} and the fact that $\mathrm{Cas}_{\pi'}$ is less than any given bound only for a finite number of representations $\pi'$, by \eqref{CasimirSU3}.
\end{proof}

\subsubsection{\bf Spectral symmetries}

\begin{proof}[\bf Proof of proposition \ref{PropSymmetriesSpectra}]
 By corollary \ref{SpectrumBiinvariantDirac}, the spectrum of $\sD^{p,q}$ on $E_{\pi,\mu}$ consists of the four numbers $\lambda^{\pm,\varepsilon}_{\pi,\mu}(p,q)$, with the multiplicities $r^{\pm,\varepsilon}_{\pi,\mu}$, which do not depend on $(p,q)$. When some of these numbers coincide, their multiplicities are added.
Identity \eqref{SymmetrySign} holds because $\lambda^{-,\varepsilon}_{\pi,\mu} = - \lambda^{+,\varepsilon}_{\pi,\mu}$ and $r^{-,\varepsilon}_{\pi,\mu} = r^{+,\varepsilon}_{\pi,\mu}$, by \eqref{MultiplicitiesEigenvalues}.
For \eqref{SymmetryConjugation}, recall that $\mathrm{Cas}_{\pi^\ast} = \mathrm{Cas}_\pi$ for all $\pi$, so that $p_{\pi^\ast,\mu^\ast} = p_{\pi,\mu}$ and $q_{\pi^\ast,\mu^\ast} = q_{\pi,\mu}$. Then it is clear from formula \eqref{EigenvaluesBiinvariantDirac} for the eigenvalues that 
\[
\lambda^{\pm,\varepsilon}_{\pi^\ast,\mu^\ast}(p,-q) \; = \; \lambda^{\pm,\varepsilon}_{\pi,\mu}(p,-q) \; = \; \lambda^{\pm,-\varepsilon}_{\pi,\mu}(p,q) \ .
\]
By corollary \ref{SpectrumBiinvariantDirac}, the multiplicity of the left-hand side in the spectrum of $\sD^{p,-q}|_{E_{\pi^\ast,\mu^\ast}}$ is $r^{\pm,\varepsilon}_{\pi^\ast,\mu^\ast} = r^{\pm,-\varepsilon}_{\pi,\mu}$. This is the multiplicity of the right-hand side in the spectrum of $\sD^{p,q}|_{E_{\pi,\mu}}$. So the two restrictions have the same four numbers with the same multiplicities.

For \eqref{Symmetry32}, recall that corollary  \ref{SpectrumBiinvariantDirac} says that in general $\lambda^{\pm,\varepsilon}_{\pi,\mu}(p, q) = \lambda^{\pm,\varepsilon}_{\pi^\ast,\mu^\ast}(p, q)$, with the multiplicities of these coincident eigenvalues in $E_{\pi, \mu} + E_{\pi^\ast, \mu^\ast}$ satisfying
\begin{equation}
r_{\pi, \mu}^{\pm, \varepsilon} \, +\, r_{\pi^\ast, \mu^\ast}^{\pm, \varepsilon} \: = \: (\dim \pi) (\dim \mu) \, m_{\pi, \mu}  \ .
\end{equation}
This is true for any $p, q$ and any representations, so we also have that $\lambda^{\pm,\varepsilon}_{\mu, \pi}(\tfrac{3}{2} - p, q) = \lambda^{\pm,\varepsilon}_{\mu^\ast,\pi^\ast}(\tfrac{3}{2} - p, q)$ in the space $E_{\mu, \pi} + E_{\mu^\ast, \pi^\ast}$ with 
\begin{equation}
r_{\mu, \pi}^{\pm, \varepsilon} \, +\, r_{\mu^\ast, \pi^\ast}^{\pm, \varepsilon} \: = \: (\dim \pi) (\dim \mu) \, m_{\mu, \pi}  \ .
\end{equation}
But corollary \ref{CorPermutationRepresentations} says that the permutation $(\pi,\mu) \mapsto (\mu,\pi)$ has the property $m_{\mu,\pi} = m_{\pi,\mu}$, while the relations $p_{\mu,\pi} = \frac{3}{2} - p_{\pi,\mu}$ and $q_{\mu,\pi} = q_{\pi,\mu}$ established there give
\[
\big( \tfrac{3}{2} - p - p_{\mu,\pi} \big)^2 + \big( q + \varepsilon\, q_{\mu,\pi} \big)^2 \; = \; \big( p - p_{\pi,\mu} \big)^2 + \big( q + \varepsilon\, q_{\pi,\mu} \big)^2 \ ,
\]
or equivalently $\lambda^{\pm,\varepsilon}_{\mu,\pi}(\tfrac{3}{2} - p, q) = \lambda^{\pm,\varepsilon}_{\pi,\mu}(p,q)$. So we get that
\begin{equation}
\label{SumMultiplicitiesAux1}
r_{\pi, \mu}^{\pm, \varepsilon} \, +\, r_{\pi^\ast, \mu^\ast}^{\pm, \varepsilon} \: = \: r_{\mu, \pi}^{\pm, \varepsilon} \, +\, r_{\mu^\ast, \pi^\ast}^{\pm, \varepsilon} \ ,
\end{equation}
and the eigenvalue $\lambda^{\pm,\varepsilon}_{\pi,\mu}(p, q)$ has the same total multiplicity in the space $E_{\pi, \mu} + E_{\pi^\ast, \mu^\ast}$
as the eigenvalue $\lambda^{\pm,\varepsilon}_{\mu, \pi}(\tfrac{3}{2} - p, q)$ has in the space $E_{\mu, \pi} + E_{\mu^\ast, \pi^\ast}$. This is true even if $(\pi,\mu)$ is self-conjugate, because in that case so is $(\mu, \pi)$, the two spaces in each sum coincide, and the total multiplicities of $\lambda^{\pm,\varepsilon}_{\pi,\mu}(p, q)$ in $E_{\pi, \mu}$ and of $\lambda^{\pm,\varepsilon}_{\mu, \pi}(\tfrac{3}{2} - p, q)$ in  $E_{\mu, \pi}$ are both equal to half of the corresponding side of \eqref{SumMultiplicitiesAux1}, and hence coincide. This establishes \eqref{Symmetry32}.

The global identities of spectra on the whole $L^2(K, S_\CC)$ follow from sectorial ones, by decomposition \eqref{PeterWeylMaps2}.
\end{proof}

\newpage


\renewcommand{\baselinestretch}{1.2}\normalsize

\phantomsection       

\addcontentsline{toc}{section}{References}

\renewcommand\doitext{doi:}

\vspace{1cm}

\end{document}